\documentclass[12pt]{article}
\usepackage{amssymb}
\usepackage{amsfonts}
\usepackage{amsmath}
\usepackage{cite}
\usepackage[top=3.8cm,bottom=3.8cm,textwidth=16cm,centering,a4paper]{geometry}

\numberwithin{equation}{section}
\newtheorem{theorem}{Theorem}[section]

\newtheorem{remark}{Remark}[section]
\newtheorem{lemma}[theorem]{Lemma}

\newtheorem{definition}{Definition}[section]

\newenvironment{proof}[1][Proof]{\noindent\textbf{#1.} }{\hfill $\square$}
\everymath{\displaystyle}

\begin{document}
\vspace*{0.2cm}
	
\begin{center}
\setlength {\baselineskip}{1.25\baselineskip}
{\LARGE \bf Ground state solutions for Choquard equation with  a  nonlocal perturbation}
\end{center}
	
\begin{center}
\vskip 1.2\baselineskip
{\large Jiexiong Jin,\ \ Jianlun Liu\ \ \mbox{and}\ \ Hong-Rui Sun$^{*}$}
\vskip 0.1\baselineskip
{\sl School of Mathematics and Statistics, Lanzhou University, Lanzhou 730000,\\
	 People's Republic of China\\
}
\vskip 0.1\baselineskip
\end{center}

\footnotetext
{
\textit{E-mail addresses}: jxjinmath@163.com (J. Jin), jianlunliumath@163.com (J. Liu). \par
$^{\ast}$ Corresponding author. ~~\textit{E-mail addresses}: hrsun@lzu.edu.cn (H.R. Sun).}
	
\begin{abstract}
In this paper, we study the existence of positive ground state solutions for Choquard equation with  nonlocal perturbation
\begin{equation*}
-\Delta u+u=\lambda\left( I_{\alpha}\ast|u|^{p}\right) |u|^{p-2}u+\mu (I_{\alpha}\ast|u|^{q})|u|^{q-2}u \quad \text{in } \mathbb{R}^{N}
\end{equation*}%
where $N\geq 3$, $\alpha\in(0,N)$, $\mu,\lambda>0$, $2_{\alpha}\le q<p\le2_{\alpha}^{*}$, $2_{\alpha}=\frac{N+\alpha}{N}$ and $2_{\alpha}^{*}=\frac{N+\alpha}{N-2}$ are the critical exponents in the sense of Hardy-Littlewood-Sobolev 
inequality and $I_{\alpha}$ is the Riesz potential.
For $2_{\alpha}< q<p<2_{\alpha}^{*}$, we firstly prove the existence of a positive ground state solution for the above equation.
Then by using the subcritical approximation 
and the Poho\v{z}aev constraint method, we obtain a positive and radially nonincreasing ground state solution in $H^{1}(\mathbb{R}^{N})$ 
for the  critical problem with $q=2_{\alpha}$ or $p=2_{\alpha}^{*}$. Moreover, we find
regions in the $(p, q, \mu, \lambda)$-parameter space, such that the
critical equation has no ground state. 
A key discovery of this paper is the following: in the local perturbation setting (where the second term is \( |u|^{q-2}u \)), ground states exist in certain parameter ranges (see Theorem A); however, after replacing the local term by its nonlocal analogue \( (I_\alpha * |u|^q)|u|^{q-2}u \), the corresponding ground state  may cease to
exist in certain parameter regimes (see Remark 1.1). This reveals that the nonlocal perturbation is not merely a technical generalization but fundamentally changes the variational structure and the existence of solutions for the equation.
\end{abstract}
	
\vskip2mm
	
	
\section{Introduction}

~~~~In this paper, we are interested in the existence of standing waves for the following Choquard equation with a  nonlocal perturbation
\begin{equation}
i\psi_{t} = \Delta \psi +\lambda(I_{\alpha} * |\psi|^{p})|\psi|^{p-2}\psi+ \mu(I_{\alpha} * |\psi|^{q})|\psi|^{q-2}\psi 
\quad \text{in } \mathbb{R}^{N} \times \mathbb{R}, \label{1.1}
\end{equation}
where $N \geq 3$ is an integer, $\psi : \mathbb{R}^{N} \times \mathbb{R} \to \mathbb{C}$, $\mu,\lambda>0$, 
$2_{\alpha}\le q<p\le2_{\alpha}^{*}$.
In the sense of Hardy-Littlewood-Sobolev inequality, $2_{\alpha}=\frac{N+\alpha}{N}$ and $2_{\alpha}^{*}=\frac{N+\alpha}{N-2}$ 
are called the lower and upper critical exponents, respectively. $I_{\alpha}$ is the Riesz potential defined for every 
$x \in \mathbb{R}^{N} \setminus \{0\}$ by
\begin{equation}
I_{\alpha}(x) = \frac{A_{\alpha}(N)}{|x|^{N-\alpha}}, \quad A_{\alpha}(N) = 
\frac{\Gamma(\frac{N-\alpha}{2})}{\Gamma(\frac{\alpha}{2})\pi^{N/2}2^{\alpha}},
\label{1.002}
\end{equation}
where $\Gamma$ denotes the Gamma function.

We first recall the standing waves of Eq.(\ref{1.1}), namely solutions of the form 
$	\psi(t,x) = e^{-i\omega t}u(x)$, where $\omega\in\mathbb{R}$.
In the case $\lambda = 1$, this ansatz yields the equation for $u$ in the form
\begin{equation}
-\Delta u + \omega u =(I_{\alpha} * |u|^{p})|u|^{p-2}u+ \mu(I_{\alpha} * |u|^{q})|u|^{q-2}u  \quad \text{in } \mathbb{R}^{N}. \label{1.02}
\end{equation}
When $\mu=0$, then  Eq.(\ref{1.02}) reduces to the
following Choquard equation 
\begin{equation}
-\Delta u + \omega u = (I_{\alpha} * |u|^{p})|u|^{p-2}u \quad \text{in } \mathbb{R}^{N},\label{1.2}
\end{equation}
which  has several
physical origins. For $N=3$, $p=2$ and $\alpha=2$, Eq.(\ref{1.2}) is called the Choquard--Pekar equation. It seems to originate from Fr\"ohlich and Pekar's model of the polaron, where free electrons in an ionic lattice interact with photons associated with deformations of the lattice or with the polarization that it creates on the medium \cite{frohlich1937,Pekar}. The Choquard--Pekar equation is also introduced by Choquard in the modeling of a one-component plasma \cite{Lieb2}, which is a certain approximation to the Hartree--Fock theory. When dealing with the Schr\"odinger equation of quantum physics together with nonrelativistic Newtonian gravity, the Choquard--Pekar equation is known as the Schr\"odinger--Newton equation \cite{Penr}. For more physical details about Choquard equation, we refer readers to \cite{Gross,Moroz7} and the references therein.

In the last decades, the existence and qualitative properties of solutions for Eq.(\ref{1.2}) have been widely studied. 
When $N=3$, $p=2$ and $\alpha=2$,   Lions \cite{Lion3,Lion4} established  the existence of solutions 
via the symmetrization method, the Strauss lemma and the ordinary differential equation techniques. Ma and Zhao \cite{Mazhao} 
classified all positive solutions by the method of moving plane in an integral form.  In \cite{Moroz3},  Moroz and  Van
Schaftingen established the existence, qualitative properties and decay estimates of ground state solutions
for Eq.(\ref{1.2}) when $p\in(2_{\alpha},2_{\alpha}^{*})$. They also obtained some nonexistence results under the range
$p\ge2_{\alpha}^{*}~~\text{or}~~p\le2_{\alpha}$.
Moreover, Moroz and  Van Schaftingen studied the Choquard equations with a general class of nonhomogeneous nonlinearities \cite{Moroz2} 
and with a potential term \cite{Moroz4},  respectively.

Recently, many researchers have studied the existence and multiplicity of solutions for Eq.(\ref{1.2}) with a local term
\begin{equation}
-\Delta u + \omega u = (I_{\alpha} * |u|^{p})|u|^{p-2}u + \mu|u|^{q-2}u \quad \text{in } \mathbb{R}^{N},\label{1.3}
\end{equation}
where $N\ge3$,  $\alpha\in(0,N)$, $\omega,\mu>0$, $p\in[2_{\alpha},2_{\alpha}^{*}]$ and $q\in (2,2^{*}]$, where $2^{*}:=\frac{2N}{N-2}$.
When $N = 3$, $p = 2$, $\alpha \in (0,1)$
and $4 \le q < 6$, Chen and
Guo \cite{Chen} obtained a ground state for Eq.(\ref{1.3}) by using Nehari manifold method. 
 When $N = 3$, $\alpha = 2$, $p = 2$, $q \in (2,6)$, Vaira \cite{Vaira} obtained a positive radial ground state,
and Vaira \cite{Vaira2} further studied the nondegeneracy of the radial ground state for the special case $q = 3$.
When $p=2_{\alpha}^{*}$, Ao \cite{Ao} gave a nontrivial radial solution for Eq.(\ref{1.3}) 
with $q\in (2,2^{*})$ for $N\ge5$ and $q\in(3,4)$ for $N=4$. In  \cite{Seok}, Seok constructed
a radially symmetric solution of Eq.(\ref{1.3}) for the critical case $q = 2^{*}$.
Subsequently, Li and Ma \cite{Li1} considered Eq.(\ref{1.3}) in the case of $q\in(2,2^{*}]$ and  
$p=2_{\alpha}$ or $p=2_{\alpha}^{*}$. More precisely,  by using
the subcritical approximation and the Poho\v{z}aev constraint method, the following theorems were proved in \cite{Li1}.\\
\textbf{ Theorem A.} Let $N\geq 3$, $\alpha\in(0,N)$, $p=2_{\alpha}^{*}$ and $\mu>0$. Then there is a constant $\mu_{0}>0$ 
such that Eq.(\ref{1.3}) admits a positive ground state $u\in H^{1}(\mathbb{R}^{N})$ which is radially symmetric and  nonincreasing 
if one of the following conditions holds:\\
$(1)$ $N\geq 4$ and $q\in(2,2^{*})$;\\
$(2)$ $N=3$ and $q\in(4,2^{*})$;\\
$(3)$ $N=3$, $q\in(2,4]$ and $\mu>\mu_{0}$.\\
\textbf{ Theorem B.} Let $N\geq 3$, $\alpha\in(0,N)$, $p=2_{\alpha}$ and $\mu>0$. Then  there is a constant $\mu_{1}>0$ 
such that Eq.(\ref{1.3}) admits a positive ground state $u\in H^{1}(\mathbb{R}^{N})$ which is radially symmetric and nonincreasing 
if one of the following conditions holds:\\
$(1)$ $q\in(2,2+\frac{4}{N})$;\\
$(2)$ $q\in[2+\frac{4}{N},2^{*})$ and $\mu>\mu_{1}$.

In \cite{Ma3},
Ma continued the work in \cite{Li1} to  study the effect of the nonlocal term on the number of positive
solutions and establish the nonexistence of ground state solution and multiplicity of
positive solutions which are mainly caused by the appearance of the nonlocal term. Generally, the local and nonlocal nonlinearities
are competing and influence the structure of energy functional in the above works.
Motivated by this, a natural goal is to investigate the existence of  solutions to Choquard equation with  nonlocal perturbation. We also point out that while the Choquard equation with a local perturbation \( |u|^{q-2}u \) has been extensively studied, its nonlocal counterpart where the perturbation is replaced by \( (I_\alpha * |u|^q) |u|^{q-2}u \) remains largely unexplored.   Thus, in this paper we are interested in the existence of ground state solution for  following Choquard equation 
\begin{equation}
-\Delta u + u =\lambda(I_{\alpha} * |u|^{p})|u|^{p-2}u+ \mu(I_{\alpha} * |u|^{q})|u|^{q-2}u  \quad \text{in } \mathbb{R}^{N},
\tag{$P$}
\end{equation}
where $N\geq 3$, $\alpha\in(0,N)$,  $\mu$ and $\lambda$ are positive constants, $2_{\alpha}\le q<p\le2_{\alpha}^{*}$. 
By the Hardy-Littlewood-Sobolev inequality and the Sobolev embedding theorem, the functional $E_{p,q}: H^{1}(\mathbb{R}^{N}) \to \mathbb{R}$ defined by
\begin{equation}
E_{p,q}(u) = \frac{1}{2} \int_{\mathbb{R}^{N}} \left( |\nabla u|^{2} + |u|^{2} \right) -\frac{\lambda}{2p} \int_{\mathbb{R}^{N}} (I_{\alpha} * |u|^{p}) |u|^{p} - \frac{\mu}{2q}
\int_{\mathbb{R}^{N}} (I_{\alpha} * |u|^{q}) |u|^{q}
\label{eq:1.6}
\end{equation}
is well-defined and $C^{1}(H^{1}(\mathbb{R}^{N}),\mathbb{R})$,
\begin{equation}
\langle E_{p,q}^{\prime}(u), w \rangle = \int_{\mathbb{R}^{N}} \left( \nabla u \nabla w +  u w \right)- \lambda\int_{\mathbb{R}^{N}}(I_{\alpha} * |u|^{p}) |u|^{p-2} u w -
\mu\int_{\mathbb{R}^{N}}(I_{\alpha} * |u|^{q}) |u|^{q-2} u w 
\label{eq:1.7}
\end{equation}
for any $u, w \in H^{1}(\mathbb{R}^{N})$. Thus, any critical point of $E_{p.q}$ is a weak solution of problem ($P$). 
A nontrivial solution $u \in H^{1}(\mathbb{R}^{N})$ of problem ($P$) is called a ground state if
\begin{equation}
E_{p,q}(u) = m_{p,q}^{g} := \inf \left\{ E_{p,q}(v) : v \in H^{1}(\mathbb{R}^{N}) \setminus \{0\} \text{ and } E_{p,q}^{\prime}(v) = 0 \right\}.
\label{1.8}
\end{equation}

To state our first result, we set
\begin{equation}
m_{p,q}^{\gamma} = \inf_{\gamma \in \Gamma} \sup_{t \in [0,1]} E_{p,q}(\gamma(t)),
\label{1.4}
\end{equation}
where
\begin{equation*}
\Gamma = \left\{ \gamma \in C([0,1], H^{1}(\mathbb{R}^{N})) : \gamma(0) = 0 \text{ and } E_{p,q}(\gamma(1)) < 0 \right\}.
\end{equation*}

We now summarize our main results. 
\begin{theorem}
\label{th1.1} 
Let $N\geq 3$, $\alpha\in(0,N)$ and $2_{\alpha}< q<p<2_{\alpha}^{*}$.
Then for every $\mu,\lambda>0$,
problem ($P$) admits a positive ground state solution $u \in H^{1}(\mathbb{R}^{N})$ satisfying 
$E_{p,q}(u)=m_{p,q}^{g} = m_{p,q}^{\gamma}$.
Moreover, there exists $x_{0} \in \mathbb{R}^{N}$ and $v: (0,\infty) \to \mathbb{R}$ a positive nonincreasing function 
such that for almost every $x \in \mathbb{R}^{N}$, $u(x) = v(|x - x_{0}|)$.
\end{theorem}


\begin{theorem}
\label{th1.3}	
Let $N\geq 3$, $\alpha\in(0,N)$, $q=2_{\alpha}$. Then for every $\mu>0$, there is a constant $\lambda_{0}>0$ 
such that problem $(P)$ admits a positive ground state $u\in H^{1}(\mathbb{R}^{N})$ which is radially symmetric and nonincreasing 
if one of the following conditions holds:\\
$(1)$ $p\in\left(2_{\alpha},1+\frac{\alpha+2}{N}\right) $;\\
$(2)$ $p\in\left[1+ \frac{\alpha+2}{N},2_{\alpha}^{*}\right) $ for $\lambda>\lambda_{0}$.\\
Moreover, problem $(P)$ has no ground state solution if $p\in\left[1+ \frac{\alpha+2}{N},2_{\alpha}^{*}\right)$  for $ \lambda > 0 $ small. 
\end{theorem}

\begin{theorem}
\label{th1.2} 
Let $N\geq 3$, $\alpha\in(0,N)$, $p=2_{\alpha}^{*}$. Then for every $\lambda>0$, there is a constant $\mu_{0}>0$ such that 
problem $(P)$ admits a positive ground state $u\in H^{1}(\mathbb{R}^{N})$ which is radially symmetric and  nonincreasing 
	if one of the following conditions holds:\\
	$(1)$ $N=3$  and $q\in\left(1+ \frac{\alpha+1}{N-2},2_{\alpha}^{*}\right) $;\\
	$(2)$ $N=3$, $q\in\left(2_{\alpha},1+\frac{\alpha+1}{N-2}\right] $ for $\mu>\mu_{0}$;\\
	$(3)$ $N\geq 4$  and $q\in\left(1+ \frac{\alpha}{N-2},2_{\alpha}^{*}\right) $;\\
	$(4)$ $N\ge4$,  $q\in\left(2_{\alpha},1+\frac{\alpha}{N-2}\right] $ for $\mu>\mu_{0}$.\\
	Moreover, problem $(P)$ has no ground state solution if one of the following conditions holds:\\
	$(i)$ $N=3$  and $q \in 	\left(1+ \frac{\alpha}{3}, 1 + \alpha\right)  \cup \left( \max\{2, 1 + \alpha\}, 2 + \alpha\right)$ for $ \mu > 0 $ small;\\
	$(ii)$ $N\geq 4$  and $q \in 	\left(2_{\alpha}, 1 + \frac{\alpha}{N-2}\right)$ for $ \mu > 0 $ small.
\end{theorem}

\begin{theorem}
\label{th1.4}
Let $N\geq 3$, $\alpha\in(0,N)$, $q=2_{\alpha}$ and $p=2_{\alpha}^{*}$. Then there exist $\lambda_{2},\mu_{2}>0$ 
such that problem $(P)$ admits a positive ground state $u\in H^{1}(\mathbb{R}^{N})$ which is radially symmetric and nonincreasing 
if $\lambda>\lambda_{2}$ and $\mu>\mu_{2}$.
\end{theorem}
\begin{remark}\rm
Theorem $A$ shows that   
when $N\geq 4$ and $q\in(2,2^{*})$, Eq.(\ref{1.3}) admits a positive ground state for all $\mu>0$. However, if the local term $|u|^{q-2}u$ is replaced by the nonlacal term $(I_{\alpha} * |u|^{q})|u|^{q-2}u$, then Eq.(\ref{1.3}) turns to  problem $(P)$. In this case, 
the nonexistence of ground state solution for problem $(P)$ with $N\ge4$ and $q\in\left(2_{\alpha},1+\frac{\alpha}{N-2}\right] $ in Theorem \ref{th1.2} is  primarily due to the presence
of the nonlocal term, highlighting the distinct roles played by nonlocal and local nonlinearities. In the case $N=3$ and $q\in\left[ 1+\alpha,\max\{2, 1 + \alpha\}\right] $, the existence of ground state solutions for problem $(P)$ with small $\mu>0$ is still an open question.
\end{remark}

In the end of this section, we outline the methods used in this paper and highlight the key difficulties arising from the double nonlocal structure. 

To prove Theorem $1.1$,  we adopt the mountain-pass framework from \cite{Moroz3}.  
Since the double nonlocal terms destroy the pointwise structure, making the standard Nehari approach inapplicable. We instead construct a Cerami sequence at the level \(m_{p,q}^\gamma\) defined in (1.9). The main difficulty is to prove its convergence to a nontrivial solution. We overcome this via a refined analysis (see Section 3). Once a nontrivial solution \(u\) is obtained, it is not a priori a ground state. Following Jeanjean and Tanaka \cite{Jean2}, we use the Poho\v{z}aev identity (Lemma 2.5) to show that \(E_{p,q}(u)\) equals the mountain-pass level, thereby proving that \(u\) is a ground state.

To prove the existence results in Theorems \ref{th1.3}-\ref{th1.4}, we use the subcritical approximation and the Poho\v{z}aev constraint method, which has already 
been used to Schrodinger equation \cite{Liu}. More precisely, we define
\begin{equation}
	m_{p,q}=\inf\{E_{p,q}(v):v\in H^{1}(\mathbb{R}^{N})\setminus\{0\}\text{ and }P_{p,q}(v)=0\}, \label{1.11}
\end{equation}
where $P_{p,q}(u):H^{1}(\mathbb{R}^{N})\to\mathbb{R}$ is the Poho\v{z}aev functional defined by
\begin{align*}
	P_{p,q}(u) &= \frac{N-2}{2}\int_{\mathbb{R}^{N}}|\nabla u|^{2}+\frac{N}{2}\int_{\mathbb{R}^{N}}|u|^{2} \\
	&\quad -\frac{\lambda(N+\alpha)}{2p}
	\int_{\mathbb{R}^{N}}(I_{\alpha}\ast|u|^{p})|u|^{p}-\frac{\mu(N+\alpha)}{2q}\int_{\mathbb{R}^{N}}(I_{\alpha}\ast|u|^{q})|u|^{q}.
\end{align*}
The key step is to establish sharp upper bounds for \(m_{2_\alpha^*,q}\), \(m_{p,2_\alpha}\), and \(m_{2_\alpha^*,2_\alpha}\).  Unlike the local perturbation case, the interaction of  two nonlocal terms introduces new competing effects that must be carefully controlled. Precisely, to obtain the required upper bounds for \( m_{2_\alpha^*,q} \), \( m_{p,2_\alpha} \), and \( m_{2_\alpha^*,2_\alpha} \), we must perform much finer asymptotic estimates than in previous works, carefully selecting test functions (scalings of \( W_\epsilon \) and \( V_\delta \)) to ensure that the subcritical ground states do not vanish in the limit.
After obtaining the upper estimates of $m_{2_{\alpha}^{*},q},m_{2_{\alpha},q}$ and $m_{2_{\alpha}^{*},2_{\alpha}}$ by using the above facts,
we can show that $m_{p,q}$ is attained for various critical problems by using a sequence of ground states of the subcritical problems. By further showing that every weak solution of problem $(P)$ 
in $H^{1}(\mathbb{R}^{N})$ satisfies the Poho\v{z}aev identity, we can show that $m_{p,q}=m_{p,q}^{g}$ and a ground state 
is obtained. In this paper, to use the above method, finer calculation is needed for the interaction of two nonlocal nonlinear terms.
	
As for the nonexistence results in  Theorems \ref{th1.3}-\ref{th1.2},
the standard Nehari-Poho\v{z}aev argument works for most parameter regions. In the exceptional case \(N=3\), \(p=2_\alpha^*\), and \(q\in(\max\{2,1+\alpha\},2+\alpha)\), however, the standard identity-based argument fails because the two nonlocal terms are too balanced to yield a direct contradiction. To overcome this difficulty, we instead apply Moser iteration combined with the Kelvin transform (see Lemma \ref{L2.7}) and a similar technique as used in \cite{Ma3} to deduce the decay estimation of the ground states, then we can prove Theorems \ref{th1.2} in the case of $N=3$ and $q\in \left( \max\{2, 1 + \alpha\}, 2 + \alpha\right)$.

The structure of this paper is as follows. In Section 2, we present some preliminaries needed for the proofs of our main results. Section 3 is devoted to the proof of Theorem 1.1. In Section 4, after carefully studying the properties of $m_{p,q}$, we prove the existence results stated in Theorems 1.2–1.4. Finally, in the last section, we give the proof of the nonexistence results in Theorems 1.2 and 1.3.

\textbf{Basic notations:} Throughout this paper, we assume $N\ge3$. $B_r(y)=\left\{x\in\mathbb{R}^{N}:|x-y|\leq r\right\}$, 
$B_{r}^{c}(y)=\mathbb{R}^{N}\setminus B_{r}(y)$ and
$\overline{B}_{r}(y)$ is the closure of $B_{r}(y)$. Let $B_{r}:=B_{r}(0)$. $H^{1}(\mathbb{R}^{N})$ is the usual Sobolev space with norm $\|u\|_{H^{1}(\mathbb{R}^{N})}=\left(\int_{\mathbb{R}^{N}}|\nabla u|^{2}+|u|^{2}\right)^{1/2}$.  For any $1\leq r\leq +\infty$, we shall also denote by
$\|\cdot \|_{r}$ the $L^{r}$--norm. If we take a subsequence of a sequence $\{u_{n}\}$,
we may denote it again by $\{u_{n}\}$. $o(1)$ is the quantity which tends to zero as $n\to\infty$ and
$c,c_{i},C,C_{i}~ (i\in \mathbb{N})$ denote a number of positive constants,
which may vary from line to line. For any small $\varepsilon > 0$ and two nonnegative functions $f(\varepsilon)$ and $g(\varepsilon)$, we write
$f(\varepsilon) \lesssim g(\varepsilon)$ or $g(\varepsilon) \gtrsim f(\varepsilon)$ if there exists a positive constant $C$ independent of $\varepsilon$ such that $f(\varepsilon) \leq C g(\varepsilon)$.

\section{Preliminaries}
\vskip 2mm
~~~~In this section, we present some preliminary results which are needed in the proof
of our main results.

The following well-known Hardy-Littlewood-Sobolev inequality will be frequently used in this paper, which can be found in \cite[Theorem $4.3$]{Lieb}.
\begin{lemma}
\label{L2.1}
Let $ p, r > 1 $ and $ 0 < \alpha < N $ with $ \frac{1}{p} + \frac{N - \alpha}{N} + \frac{1}{r} = 2 $. Let $ u \in L^{p}(\mathbb{R}^{N})$ and $ v \in L^{r}(\mathbb{R}^{N}) $. Then there exists a sharp constant $ C(N, \alpha, p) $, independent of $ u $ and $ v $, such that
\begin{equation*}
\left| \int_{\mathbb{R}^{N}} \int_{\mathbb{R}^{N}} \frac{u(x)v(y)}{|x-y|^{N-\alpha}}  dx dy \right| \leq C(N, \alpha, p) \|u\|_{p} \|v\|_{r}.
\end{equation*}
If $p = r = \frac{2N}{N+\alpha}$, then
\begin{equation}
C(N, \alpha, p) = C_{\alpha}(N) = \pi^{\frac{N-\alpha}{2}} \frac{\Gamma(\frac{\alpha}{2})}{\Gamma(\frac{N+\alpha}{2})} 
\left\{ \frac{\Gamma(\frac{N}{2})}{\Gamma(N)} \right\}^{-\frac{\alpha}{N}}.\label{2.01}
\end{equation}
\end{lemma}

\begin{remark}\label{R2.1}
\rm
$(1)$ By the Hardy-Littlewood-Sobolev inequality above, for any $ v \in L^{s}(\mathbb{R}^{N}) $ with $ s \in 
\left( 1, \frac{N}{\alpha}\right)$, $ I_{\alpha} * v \in L^{\frac{Ns}{N - \alpha s}}(\mathbb{R}^{N}) $ and
\begin{equation*}
\|I_{\alpha} * v\|_{\frac{Ns}{N - \alpha s}} \leq C \|v\|_{s},
\end{equation*}
where $ C > 0 $ is a constant depending only on $ N $, $ \alpha $ and $ s $.
	
$(2)$ By the Hardy--Littlewood--Sobolev, the interpolation and the Sobolev inequalities, for any $ p \in \left[ 2_{\alpha}, 2_{\alpha}^{*} \right]$, we obtain
\begin{eqnarray}
\int_{\mathbb{R}^{N}} (I_{\alpha} * |u|^{p}) |u|^{p} 
&\leq& C \left( \int_{\mathbb{R}^{N}} |u|^{\frac{2Np}{N+\alpha}} \right)^{1 + \alpha/N} \label{2.0}\\
&\leq& C \left( \int_{\mathbb{R}^{N}} |u|^{2} \right)^{\frac{2^{*}-\tilde{p}}{2^{*}-2} \cdot \frac{N+\alpha}{N}} \left( \int_{\mathbb{R}^{N}} |u|^{2^{*}} \right)^{\frac{\tilde{p}-2}{2^{*}-2} \cdot \frac{N+\alpha}{N}},\\ \label{2.02}
 &\leq& C \|u\|_{2}^{\frac{2(2^{*}-\tilde{p})}{2^{*}-2} \cdot \frac{N+\alpha}{N}} \left( \frac{1}{S} \int_{\mathbb{R}^{N}} |\nabla u|^{2} \right)^{\frac{2^{*}(\tilde{p}-2)}{2(2^{*}-2)} \cdot \frac{N+\alpha}{N}},\label{2.03}
\end{eqnarray}
where
\begin{equation*}
S := \inf_{w \in D^{1,2}(\mathbb{R}^{N}) \setminus \{0\}} 
\frac{\displaystyle \int_{\mathbb{R}^{N}} |\nabla w|^{2}}
{\displaystyle \Bigl( \int_{\mathbb{R}^{N}} |w|^{2^{*}} \Bigr)^{\frac{2}{2^{*}}}},
\end{equation*}
 and $\tilde{p} = \frac{2Np}{N+\alpha}$ and  $ C > 0 $ is a constant depending only on $ N $, $ \alpha $ and $ p $.
\end{remark}

\begin{lemma}\cite[Proposition $4.7.12$]{Bogachev}
	\label{L2.6}
	Let 
	\( \Omega \subset \mathbb{R}^{N} \) be a domain, \( q \in (1,\infty) \) and \(\{u_{n}\}\) be a bounded sequence in \( L^{q}(\Omega) \). If \( u_{n} \to u \) a.e. on \( \Omega \), then \( u_{n} \rightharpoonup u \)  in \( L^{q}(\Omega) \).
\end{lemma}

The following lemma is a special case of \cite[Lemma $3.3$]{Moroz3}.
\begin{lemma}
\label{L2.02}
Let $N\geq 3$, $\alpha\in(0,N)$ and $p\in\left[ 2_{\alpha},2_{\alpha}^{*}\right]$, then for every $\epsilon>0$, there exists a positive constant $C(\epsilon,p)$ such
that for every $u\in H^{1}(\mathbb{R}^{N})$,
\begin{equation}
\int_{\mathbb{R}^{N}} (I_{\alpha} * |u|^{p}) |u|^{p} \le \epsilon^{2}\int_{\mathbb{R}^{N}} |\nabla u|^{2}+C(\epsilon,p)\int_{\mathbb{R}^{N}} |u|^{2}.
\end{equation}
\end{lemma}

\begin{lemma}
\label{L2.03}
Let $N \geq 3$ and $\alpha \in (0, N)$, $2_{\alpha}\le q<p\le2_{\alpha}^{*}$. If $u \in H^{1}(\mathbb{R}^{N})$ solves 
\begin{equation}
-\Delta u + u = \mu(I_{\alpha} * |u|^{q})|u|^{q-2}u + \lambda(I_{\alpha} * |u|^{p})|u|^{p-2}u \quad \text{in } \mathbb{R}^{N},\label{2.6}
\end{equation}
then $u \in L^{r}(\mathbb{R}^{N})$ for $r \in \left[ 2, \frac{N}{\alpha} \cdot 2^{*}\right) $. Moreover, there exists a positive constant $C(r)$ independent of $u$ such that
\begin{equation*}
\|u\|_{r} \leq C(r)\|u\|_{2}.
\end{equation*}
\end{lemma}
\begin{proof}
We follow the proof of \cite[Proposition $3.2$]{Moroz2}. 
For any function 
$M(x)$ and each $j \in \mathbb{N}$ define $M_{j}(x)$
by
\[
M_{j}(x) = 
\begin{cases} 
j, & 
\text{if } M(x) > j, \\
M(x), & 
\text{if } |M(x)| \leq j, \\
-j, & 
\text
{if } M(x) < -j.
\end
{cases}
\]
If $u \in H^{1}(\mathbb{R}^{N})$ solves Eq.(\ref{2.6}), we  set $H=|u|^{q-2}u$ and $K=|u|^{p-2}u$, then the sequences 
$\{H_{j} \}\subset L^{\frac{2N}{\alpha}}(\mathbb{R}^{N})$ and $\{K_{j}\}\subset L^{\frac{2N}{\alpha+2}}(\mathbb{R}^{N})$  satisfy $|H_{j}| \leq |H| $, $|K_{j}| \leq |K|$, $H_{j} \to H$ and $K_{j} \to K$ a.e. on $\mathbb{R}^{N}$. By Lemma \ref{L2.02}, there exists a  constant $\xi>1$ such that 
\begin{equation}
\lambda\int_{\mathbb{R}^{N}} (I_{\alpha} * |u|^{p}) |u|^{p} \le \frac{1}{4}\int_{\mathbb{R}^{N}} |\nabla u|^{2}+\frac{\xi}{4}\int_{\mathbb{R}^{N}} |u|^{2},\label{2.7}
\end{equation}
and
\begin{equation}
\mu	\int_{\mathbb{R}^{N}} (I_{\alpha} * |u|^{q}) |u|^{q} \le \frac{1}{4}\int_{\mathbb{R}^{N}} |\nabla u|^{2}+\frac{\xi}{4}\int_{\mathbb{R}^{N}} |u|^{2}.\label{2.8}
\end{equation}
For each $j$, define a bilinear form $a_{j} : H^{1}(\mathbb{R}^{N}) \times H^{1}(\mathbb{R}^{N}) \to \mathbb{R}$
by
\begin{equation*}
a_{j}(
\varphi, \psi) = \int_{\mathbb{R}^{N}}\left(  \nabla \varphi \nabla \psi + \xi \varphi \psi\right)  - \mu \int_{\mathbb{R}^{N}} (I_{\alpha} * (H_{j} \varphi)) H_{j} \psi - \lambda\int_{\mathbb{R}^{N}} (I_{\alpha} * (K_{j} \varphi)) K_{j} \psi, \quad \varphi, \psi \in H^{1}(\mathbb
{R}^{N}).
\end{equation*}
By ($\ref{2.7}$) and ($\ref{2.8}$), we have
\begin{equation}
a_{j}(
\varphi, \varphi) \geq \frac{1}{2} \int_{\mathbb{R}^{N}} |\nabla \varphi|^{2} + \frac{\xi}{2} \int_{\mathbb{R}^{N}} |\varphi|^{2}\label{2.9} 
\end{equation}
for any 
$\varphi \in H^{1}(\mathbb{R}^{N})$ and $j \in \mathbb{N}$. That is, $a_{j}$ is coercive. The Lax-Milgram theorem \cite[Corollary $5.8$]{Brez1} implies that there exists a unique solution $u_{j} \in H^{1}(\mathbb{R}^{N})$
to the problem
\begin{equation}
-\Delta u_{j} + \xi u_{j} = \mu(I_{\alpha} * (H_{j} u_{j})) H_{j} + \lambda(I_{\alpha} * (K_{j} u_{j})) K_{j}+ (\xi - 1)u \quad \text{in } \mathbb{R}^{N}, \label{2.10}
\end{equation}
where 
$u \in H^{1}(\mathbb{R}^{N})$
is the given solution of ($\ref{2.6}$).

We claim that the sequence $\{u_{j}\}$ converges weakly to $u$ in $H^{1}(\mathbb{R}^{N})$ as $j \to \infty$. Indeed, multiplying both sides of (\ref{2.10}) by $u_{j}$ and integrating it over $\mathbb{R}^{N}$, by using (\ref{2.9}) and the Cauchy inequality, we obtain that
\begin{equation*}
	\frac{1}{2} \int_{\mathbb{R}^{N}} |\nabla u_{j}|^{2} + \frac{\xi}{2} \int_{\mathbb{R}^{N}} |u_{j}|^{2} \leq (\xi - 1) \int_{\mathbb{R}^{N}} u u_{j} \leq \frac{\xi}{4} \int_{\mathbb{R}^{N}} |u_{j}|^{2} + C(\xi) \int_{\mathbb{R}^{N}} |u|^{2}.
\end{equation*}
That is,
\begin{equation}
	\frac{1}{2} \int_{\mathbb{R}^{N}} |\nabla u_{j}|^{2} + \frac{\xi}{4} \int_{\mathbb{R}^{N}} |u_{j}|^{2} \leq C(\xi) \int_{\mathbb{R}^{N}} |u|^{2}. \label{2.11}
\end{equation}
Hence, $\{u_{j}\}$ is bounded in $H^{1}(\mathbb{R}^{N})$ and then there exists $v \in H^{1}(\mathbb{R}^{N})$ such that $u_{j}\rightharpoonup  v$  in $H^{1}(\mathbb{R}^{N})$ and $u_{j} \to v$ a.e. on $\mathbb{R}^{N}$.  Since $|H_{j}| \leq |H|$, we obtain that  $\{H_{j}\}$ is bounded in $ L^{\frac{2N}{\alpha}}(\mathbb{R}^{N})$ and then $\{H_{j} u_{j}\}$ is bounded in $L^{\frac{2N}{N+\alpha}}(\mathbb{R}^{N})$. It follows from Lemma \ref{L2.6} that $H_{j} u_{j} \rightharpoonup Hv$ in $L^{\frac{2N}{N+\alpha}}(\mathbb{R}^{N})$  and then for any $\varphi \in C_{c}^{\infty}(\mathbb{R}^{N})$
\begin{equation}
	\int_{\mathbb{R}^{N}} (I_{\alpha} * (H_{j} u_{j})) H_{j} \varphi \to \int_{\mathbb{R}^{N}} (I_{\alpha} * (Hv)) H \varphi \label{2.12}
\end{equation}
as $j \to \infty$. Similarly, we have 
\begin{equation}
	\int_{\mathbb{R}^{N}} (I_{\alpha} * (K_{j} u_{j})) K_{j} \varphi \to \int_{\mathbb{R}^{N}} (I_{\alpha} * (Kv)) K \varphi \label{2.13}
\end{equation}
as $j \to \infty$. In view of (\ref{2.10}), (\ref{2.12}) and (\ref{2.13}), $v \in H^{1}(\mathbb{R}^{N})$ is a weak solution of

\begin{equation}
	-\Delta v + \xi v = \mu(I_{\alpha} * (Hv)) H + \lambda(I_{\alpha} * (Kv)) K + (\xi- 1) u \quad \text{in } \mathbb{R}^{N}. \label{2.14}
\end{equation}
Since (\ref{2.14}) has a unique solution $u$, we obtain that $v = u$ and the claim holds.

For $k > 0$, we define the truncation $u_{j,k} : \mathbb{R}^{N} \to \mathbb{R}$ by
\[
u_{j,k}(x) = 
\begin{cases} 
	k, & \text{if } u_{j}(x) \geq k, \\
	u_{j}(x), & \text{if } -k < u_{j}(x) < k, \\
	-k, & \text{if } u_{j}(x) \leq -k.
\end{cases}
\]
For any $r \geq 2$, $|u_{j,k}|^{r-2}u_{j,k} \in H^{1}(\mathbb{R}^{N})$. Taking it as a test function in (\ref{2.10}), one has
\begin{align}
&\frac{4(r-1)}{r^{2}} \int_{\mathbb{R}^{N}} |\nabla (u_{j,k}^{r/2})|^{2} + \xi \int_{\mathbb{R}^{N}} |u_{j,k}^{r/2}|^{2} \notag\\
& \leq \int_{\mathbb{R}^{N}} (r-1)|u_{j,k}|^{r-2} |\nabla u_{j,k
}|^{2} 
+\xi \int_{\mathbb{R}^{N}} |u_{j,k}|^{r-2}u_{j,k} u_{k}\notag \\
&=\mu\int_{\mathbb{R}^{N}} (I_{\alpha} * (H_{j} u_{j})) H_{j} |u_{j,k}|^{r-2} u_{j,k} +\lambda \int_{\mathbb{R}^{N}} (I_{\alpha} * (K_{j} u_{j})) K_{j} |u_{j,k}|^{r-2} u_{j,k}  \notag\\
&\quad + (\xi - 1) \int_{\mathbb{R}^{N}} u |u_{j,k}|^{r-2} u_{j,k}.\label{2.150}
\end{align}
For any $r \in \left[2, \frac{2N}{\alpha}\right)$, if $u_{j} \in L^{r}(\mathbb{R}^{N})$, then by the proof of poroposition $3.2$ in \cite{Moroz2},
\begin{align}
	&\int_{\mathbb{R}^{N}} (I_{\alpha} * (H_{j} u_{j})) H_{j} |u_{j,k}|^{r-2} u_{j,k} \notag\\
	&\leq \frac{r-1}{r^{2}} \int_{\mathbb{R}^{N}} |\nabla (u_{j,k}^{r/2})|^{2} + C(r) \int_{\mathbb{R}^{N}} |u_{j,k}^{r/2}|^{2} + o_{k}(1),\label{2.15}
\end{align}
and
\begin{align}
	&\int_{\mathbb{R}^{N}} (I_{\alpha} * (K_{j} u_{j})) K_{j} |u_{j,k}|^{r-2} u_{j,k} \notag\\
	&\leq \frac{r-1}{r^{2}} \int_{\mathbb{R}^{N}} |\nabla (u_{j,k}^{r/2})|^{2} + C(r) \int_{\mathbb{R}^{N}} |u_{j,k}^{r/2}|^{2} + o_{k}(1),\label{2.16}
\end{align}
where $\lim_{k \to \infty} o_{k}(1) = 0$. 
By the H\"older and the Young inequalities, we have
\begin{equation}
	\int_{\mathbb{R}^{N}} u|u_{j,k}|^{r-2} u_{j,k} \leq \|u\|_{r} \|u_{j,k}\|_{r}^{r-1} \leq C(r) \left( \int_{\mathbb{R}^{N}} |u|^{r} + \int_{\mathbb{R}^{N}} |u_{j,k}|^{r} \right).\label{2.17}
\end{equation}
Inserting (\ref{2.15})-(\ref{2.17}) into (\ref{2.150}), if $u_{j} \in L^{r}(\mathbb{R}^{N})$ with $r \in \left[2, \frac{2N}{\alpha}\right)$, we have
\begin{align}
	\int_{\mathbb{R}^{N}} |\nabla (u_{j,k}^{r/2})|^{2} &\leq C(r) \left( \int_{\mathbb{R}^{N}} |u|^{r} + \int_{\mathbb{R}^{N}} |u_{j,k}|^{r} \right) + o_{k}(1) \notag \\
	&\leq C(r) \left( \int_{\mathbb{R}^{N}} |u|^{r} + \int_{\mathbb{R}^{N}} |u_{j}|^{r} \right) + o_{k}(1), \label{2.18}
\end{align}
where $C(r)$ is a positive constant independent of $k$ and $j$. Letting $k \to \infty$ in (\ref{2.18}) and by using the Sobolev imbedding theorem, we have
\begin{equation}
	\left( \int_{\mathbb{R}^{N}} |u_{j}|^{\frac{r}{2} \cdot 2^{*}} \right)^{\frac{2}{2^{*}}} \leq C(r) \left( \int_{\mathbb{R}^{N}} |u|^{r} + \int_{\mathbb{R}^{N}} |u_{j}|^{r} \right). 
\end{equation}
In view of (\ref{2.11}), we have $\|u_{j}\|_{2} \leq C(\xi) \|u\|_{2}$, where $C(\xi)$ is independent of $j$. Iterating this process from $r = 2$ a finite number of steps, we obtain finally for every $r \in \left[2, \frac{2N}{\alpha}\right)$,
\begin{equation*}
	\|u_{j}\|_{\frac{r}{2} \cdot 2^{*}} \leq C(r) \|u\|_{2}.
\end{equation*}
By Fatou lemma, $\|u\|_{\frac{r}{2} \cdot 2^{*}} \leq C(r) \|u\|_{2}$. That is, $u \in L^{r}(\mathbb{R}^{N})$ for $r \in \left[2, \frac{N}{\alpha} \cdot 2^{*}\right)$ and $\|u\|_{r} \leq C(r) \|u\|_{2}$. The proof is complete.
\end{proof}

\begin{lemma}
\label{L2.2}
Let $N\geq 3$, $\alpha\in(0,N)$ and $2_{\alpha}\le q<p\le2_{\alpha}^{*}$. 
If $u\in H^{1}(\mathbb{R}^{N})$ is a solution of problem ($P$), then $u\in W_{loc}^{2,2}(\mathbb{R}^{N})$. Moreover, $u$ 
satisfies the Poho\v{z}aev identity
\begin{equation}
\frac{N-2}{2}\int_{\mathbb{R}^{N}}|\nabla u|^{2}+\frac{N}{2}\int_{\mathbb{R}^{N}}|u|^{2}=
\frac{\lambda(N+\alpha)}{2p}\int_{\mathbb{R}^{N}}(I_{\alpha}*|u|^{p})|u|^{p}+\frac{\mu(N+\alpha)}{2q}
\int_{\mathbb{R}^{N}}(I_{\alpha}*|u|^{q})|u|^{q}. \label{2.1}
\end{equation}
\end{lemma}
\begin{proof}
Let $u\in H^{1}(\mathbb{R}^{N})$ be a solution of problem ($P$), then by Lemma \ref{L2.03}, $u \in L^{r}(\mathbb{R}^{N})$ for $r \in \left[2, \frac{N}{\alpha} \cdot \frac{2N}{N-2}\right]$. Thus, $|u|^{p} \in L^{r}(\mathbb{R}^{N})$ for $r \in \left( \frac{2N}{N+\alpha}, \frac{N}{\alpha} \cdot \frac{2N}{N+\alpha}\right] $. Since $\frac{2N}{N+\alpha} < \frac{N}{\alpha} < \frac{N}{\alpha} \cdot \frac{2N}{N+\alpha}$, it follows from the H\"{o}lder inequality that for $s\in \left( \frac{2N}{N+\alpha}, \frac{N}{\alpha}\right)$, 
\begin{equation}
	 \int_{B_{R}(x)}\frac{|u|^{p}}{|x-y|^{N-\alpha}}\le \|u^{p}\|_{s} \left( \int_{B_{R}(0)}|z|^{-(N-\alpha)s'}\right) ^{\frac{1}{s'}}<\infty,\label{2.22}
\end{equation}
 where we have used the fact
\begin{equation*}
s'=\frac{s}{s-1}\quad\text{and }-(N-\alpha)s'+N>0.
\end{equation*}
For $s\in \left( \frac{N}{\alpha},\frac{N}{\alpha} \cdot \frac{2N}{N+\alpha} \right)$, it follows from the H\"{o}lder inequality that
\begin{equation}
	\int_{\mathbb{R}^{N}\setminus B_{R}(x)}\frac{|u|^{p}}{|x-y|^{N-\alpha}}\le \|u^{p}\|_{s} \left( \int_{\mathbb{R}^{N}\setminus B_{R}(0)}|z|^{-(N-\alpha)s'}\right) ^{\frac{1}{s'}}<\infty,\label{2.23}
\end{equation}
 where we have used the fact
\begin{equation*}
	s'=\frac{s}{s-1}\quad\text{and }-(N-\alpha)s'+N<0.
\end{equation*}
By (\ref{2.22}) and (\ref{2.23}), we have $I_{\alpha} * |u|^{p} \in L^{\infty}(\mathbb{R}^{N})$, and thus
\[
| - \Delta u + u | \leq C \left( |u|^{\frac{\alpha}{N}} + |u|^{\frac{2+\alpha}{N-2}} \right).
\]
By the regularity theory for local problems in bounded domains \cite[Appendix B]{Stru}, we deduce that $u \in W^{2,p}_{\text{loc}}(\mathbb{R}^{N})$ for every $p > 1$.

The identity (\ref{2.1}) can be proved by using the truncation argument, see \cite[Proposition $3,5$]{Moroz3} for the equation $-\Delta u + u = (I_{\alpha} * F(u))f(u)$ and \cite[Appendix B]{Willem1996} for $-\Delta u = g(u)$. The details will be omitted.
\end{proof}

To prove  the last part of Theorem \ref{th1.1}, the following lemma is used in this paper.
\begin{lemma} \textup{(\cite[Lemma $4.1$]{LiMa1})}
	\label{L2.5}
	Let $a>0$, $c>0$, $b \in \mathbb{R}$, $n \geq 3$ and $\alpha>0$ be constants. Define $f: [0,\infty) \to \mathbb{R}$ as
	\begin{equation*}
		f(t) = a t^{n-2} + b t^{n} - c t^{n+\alpha}.
	\end{equation*}
	Then $f$ has a unique critical point which corresponds to its maximum.
\end{lemma}

For $u \in H^{1}(\mathbb{R}^{N}) \setminus \{0\}$ and $\tau\geq 0$, we
define $u_{\tau}:\mathbb{R}^{N}\rightarrow\mathbb{R}$ by
\begin{equation}
	u_{\tau}(x)=\left\{\begin{array}{cc}
		u(x/\tau), & \tau>0, \\
		0, & \tau=0.
	\end{array}\right. \label{3.1}
\end{equation}
It follows from Lemmas \ref{L2.2} and \ref{L2.5} that there exists $u\in H^{1}(\mathbb{R}^{N})\setminus\{0\}$ such that $P_{p,q}(u)=0$. Thus, $m_{p,q}$ is well defined.
\begin{lemma}
	\label{L4.1}
	Let $N\geq 3$, $\alpha\in(0,N)$ and $2_{\alpha}\le q<p\le2_{\alpha}^{*}$. 
	Then for every $u\in H^{1}(\mathbb{R}^{N})\setminus\{0\}$, there exists a unique $\tau_{0}>0$ such that $E_{p,q}(u_{\tau_{0}})=\max_{\tau\geq 0}E_{p,q}(u_{\tau})$ and $P_{p,q}(u_{\tau_{0}})=0$. Moreover, $	m_{p,q} = \inf_{u \in H^{1}(\mathbb{R}^{N}) \setminus \{0\}} \sup_{\tau \geq 0} E_{p,q}(u_{\tau})$.
\end{lemma}

\begin{proof}
Let $u\in H^{1}(\mathbb{R}^{N})\setminus\{0\}$, then by direct calculation, we have
	\begin{eqnarray}
		\varphi(\tau):=E_{p,q}(u_{\tau}) &=& \frac{1}{2}\tau^{N-2}\int_{\mathbb{R}^{N}}|\nabla u|^{2}+
		\frac{1}{2}\tau^{N}\int_{\mathbb{R}^{N}}|u|^{2} \notag \\
		&\quad& -\frac{\mu}{2q}\tau^{N+\alpha}\int_{\mathbb{R}^{N}}(I_{\alpha}*|u|^{q})|u|^{q}-
		\frac{\lambda}{2p}\tau^{N+\alpha}\int_{\mathbb{R}^{N}}(I_{\alpha}*|u|^{p})|u|^{p}. \label{4.2}
	\end{eqnarray}
	By Lemma \ref{L2.5}, $\varphi(\tau)$ has a unique critical point $\tau_{0}$ which corresponding to its maximum point. 
	Hence, $E_{p,q}(u_{\tau_{0}})=\max_{\tau\geq 0}E_{p,q}(u_{\tau})$ and
	\begin{align*}
		0=\varphi^{\prime}(\tau_{0}) &= \frac{N-2}{2}\tau_{0}^{N-3}\int_{\mathbb{R}^{N}}|\nabla u|^{2}+
		\frac{N}{2}\tau_{0}^{N-1}\int_{\mathbb{R}^{N}}|u|^{2} \\
		&\quad -\frac{\mu(N+\alpha)}{2q}\tau_{0}^{N+\alpha-1}\int_{\mathbb{R}^{N}}(I_{\alpha}*|u|^{q})|u|^{q}
		-\frac{\lambda(N+\alpha)}{2p}\tau_{0}^{N+\alpha-1}\int_{\mathbb{R}^{N}}(I_{\alpha}*|u|^{p})|u|^{p}.
	\end{align*}
	That is $P_{p,q}(u_{\tau_{0}})=0$. Moreover, by the definition of $m_{p,q}$ in (\ref{1.11}), $	m_{p,q} = \inf_{u \in H^{1}(\mathbb{R}^{N}) \setminus \{0\}} \sup_{\tau \geq 0} E_{p,q}(u_{\tau})$. The proof is complete.
\end{proof}

\begin{lemma}\textup{(\cite[Lemma $1.21$]{Willem1996})}
\label{L2.3}
Let $r_{0} > 0$ and $ 2 \leq s < 2^{*} $. If $ \{u_{k}\} $ is bounded in $ H^1(\mathbb{R}^N) $ and if
\begin{equation*}
\sup_{y \in \mathbb{R}^{N}} \int_{B(y,r_{0})} |u_{k}|^{s} \to 0
\end{equation*}
as $ k \to \infty $, then $ u_{k} \to 0 $ in $ L^{t}(\mathbb{R}^{N}) $ for $ 2 < t < 2^{*} $.
\end{lemma}

\begin{lemma}\textup{(\cite[Lemma $3.6$]{Ma4})}
	\label{L2.41}
	Let \( r > 0 \), \( N \geq 3 \), \( \alpha \in (0, N) \) and \( 2_{\alpha} \leq p \leq 2_{\alpha}^{*} \). If $\{u_n\}$ is bounded in \( H^1(\mathbb{R}^N) \) and
	\[
	\lim_{n \to \infty} \sup_{z \in \mathbb{R}^N} \int_{B_r(z)} \int_{B_r(z)}  \frac{|u_n(x)|^p |u_n(y)|^p}{|x - y|^{N-\alpha}} \, dx \, dy = 0,
	\]
	then
	\[
	\lim_{n \to \infty} \int_{\mathbb{R}^N} |u_n|^s \, dx = \lim_{n \to \infty} \int_{\mathbb{R}^N} (I_\alpha * |u_n|^t) |u_n|^t \, dx = 0,
	\]
	for any \( 2 < s < 2^* \) and \( 2_{\alpha} < t < 2_{\alpha}^{*} \). Moreover, if \( p = 2_{\alpha}^{*} \), then
	\[
	\lim_{n \to \infty} \int_{\mathbb{R}^N} |u_n|^{2^{*} }\, dx = \lim_{n \to \infty} \int_{\mathbb{R}^N} (I_\alpha * |u_n|^{2_{\alpha}^{*}}) |u_n|^{2_{\alpha}^{*}} \, dx = 0.
	\]
\end{lemma}

The following fact is frequently used in this paper.
\begin{lemma}\textup{(\cite[Lemma $2.4$]{LiMa1})}
\label{lem:2.4}
Assume that $2_{\alpha} \leq p < 2_{\alpha}^{*} $. Let $\{u_{k}\} \subset H^{1}(\mathbb{R}^{N})$ be a sequence satisfying that 
$u_{k} \rightharpoonup u$ in $H^{1}(\mathbb{R}^{N})$. Then, for any $\varphi \in H^{1}(\mathbb{R}^{N})$,
\begin{equation*}
\int_{\mathbb{R}^{N}} (I_{\alpha} * |u_{k}|^{p}) |u_{k}|^{p-2} u_{k} \varphi \to \int_{\mathbb{R}^{N}} (I_{\alpha} * |u|^{p}) |u|^{p-2} u \varphi
\end{equation*}
as $k \to \infty$.
\end{lemma}

The following lemma is useful in concerning the uniform bound of radial nonincreasing functions.

\begin{lemma}\textup{(\cite[$4.2$ Lemma $2$]{Rere})}
\label{L2.51}
If $u\in L^{t}(\mathbb{R}^{N})$, $1\leq t<+\infty$, is a radial nonincreasing function, then one has
\begin{equation*}
|u(x)|\leq |x|^{-N/t}\left(\frac{N}{|S^{N-1}|}\right)^{1/t}\|u\|_{t}, \quad x\in\mathbb{R}^{N}\setminus \{0\}.
\end{equation*}
\end{lemma}

The following Moser iteration lemma is given in \cite[Proposition $B.1$]{Akahori}.
\begin{lemma}
\label{L2.7}
Assume $N \geq 3$. Let $a(x)$ and $b(x)$ be functions on $B_{4}$, and let $u \in H^{1}(B_{4})$ be a weak solution to  
\begin{equation}
-\Delta u + a(x)u = b(x)u \quad \text{in} \quad B_{4}. 
\end{equation}
Suppose that $a(x)$ and $u$ satisfy that  
\begin{equation}
a(x) \geq 0 \quad \text{for a.e. } x \in B_{4}, 
\end{equation}
and  
\begin{equation}
\int_{B_{4}} a(x)|u(x)v(x)|dx < \infty \quad \text{for each } v \in H^{1}_{0}(B_{4}). 
\end{equation}
$(i)$ Assume that for any $\varepsilon \in (0,1)$, there exists $t_{\varepsilon} > 0$ such that  
\begin{equation*}
\| \chi_{\{|b| > t_{\varepsilon}\}} b \|_{L^{N/2}(B_{4})} \leq \varepsilon,
\end{equation*}
where $\{|b| > t\} := \{ x \in B_{4} : |b(x)| > t\}$, and $\chi_{A}(x)$ denotes the characteristic function of $A \subset \mathbb{R}^{N}$. Then for any $r \in (0, \infty)$, there exists a constant $C(N, r, t_{\varepsilon})$ such that  
\begin{equation*}
\| |u|^{r+1} \|_{H^{1}(B_{1})} \leq C(N, r, t_{\varepsilon}) \| u \|_{L^{2^{*}}(B_{4})}.
\end{equation*}
$(ii)$ Let $s > N/2$ and assume that $b \in L^{s}(B_{4})$. Then there exists a constant $C(N, s, \| b \|_{L^{s}(B_{4})})$ such that  
\begin{equation*}
\| u \|_{L^{\infty}(B_{1})} \leq C(N, s, \| b \|_{L^{s}(B_{4})}) \| u \|_{L^{2^{*}}(B_{4})}.
\end{equation*}
Here, the constants $C(N, r, t_{\varepsilon})$ and $C(N, s, \| b \|_{L^{s}(B_{4})})$ in (i) and (ii) remain bounded as long as $r, t_{\varepsilon}$ and $\| b \|_{L^{s}(B_{4})}$ are bounded.
\end{lemma}

\section{Proof of Theorem \ref{th1.1}}

~~~~For the sake of simplicity, we assume that $\mu=\lambda=1$. In the following, we recall the definition of Cerami sequences.
\begin{definition} \label{def:2.5}
Let $(X, \|\cdot\|_{X})$ be a real Banach space with its dual space $(X^{\prime}, \|\cdot\|_{X^{\prime}})$ and $\varphi \in C^{1}(X, \mathbb{R})$. 
For $c \in \mathbb{R}$, we say that $\{u_{k}\} \subset X$ is a Cerami sequence $((C)_{c}~ \text{in short}~)$ of $\varphi$  if
\begin{equation*}
\varphi(u_{k}) \to c \quad \text{and} \quad (1 + \|u_{k}\|_{X}) \|\varphi^{\prime}(u_{k})\|_{X^{\prime}} \to 0
\end{equation*}
as $k \to \infty$.
\end{definition}

The following mountain pass lemma can be found in \cite[Corollary $2.9$]{LiWang2011}.

\begin{lemma} 
\label{lem:2.6}
Let $X$ be a Banach space and $M$ a metric space. Let $M_{0}$ be a closed subspace of $M$ and $\Gamma_{0} \subset C(M_{0}, X)$. Define
\begin{equation*}
\Gamma := \left\{ \gamma \in C(M, X) : \gamma|_{M_{0}} \in \Gamma_{0} \right\}.
\end{equation*}
If $\varphi \in C^{1}(X, \mathbb{R})$ satisfies
\begin{equation*}
\infty > c := \inf_{\gamma \in \Gamma} \sup_{t \in M} \varphi(\gamma(t)) > a := \sup_{\gamma_{0} \in \Gamma_{0}} \sup_{t \in M_{0}} \varphi(\gamma_{0}(t)),
\end{equation*}
then there exists a sequence $\{u_{k}\} \subset X$ satisfying
\begin{equation*}
\varphi(u_{k}) \to c \quad \text{and} \quad (1 + \|u_{k}\|_{X}) \|\varphi^{\prime}(u_{k})\|_{X^{\prime}} \to 0
\end{equation*}
as $k \to \infty$.
\end{lemma}

Let $m_{p,q}^{\gamma}$ be defined in \eqref{1.4}. In order to obtain a nontrivial solution of problem ($P$), 
we first establish some preliminary lemmas. 
\begin{lemma} 
\label{L3.2}
Assume that $2_{\alpha}\le q<p\le2_{\alpha}^{*}$, then there exists 
a $(C)_{m_{p,q}^{\gamma}}$ sequence $\{u_{k}\}$ of $E_{p,q}$ in $H^{1}(\mathbb{R}^{N})$ with $0 < m_{p,q}^{\gamma} < \infty$.
\end{lemma}

\begin{proof}
Firstly, we claim that $m_{p,q}^{\gamma} < \infty$. Indeed, for any $u \in H^{1}(\mathbb{R}^{N}) \setminus \{0\}$, let $u_{\tau}$ be defined in $(\ref{3.1})$, we have
\begin{eqnarray}
E_{p,q}(u_{\tau}) &=& \frac{1}{2} \tau^{N-2} \int_{\mathbb{R}^{N}} |\nabla u|^{2} + \frac{1}{2} \tau^{N} \int_{\mathbb{R}^{N}} |u|^{2} \notag\\
&\quad&- \frac{1}{2q} \tau^{N+\alpha} \int_{\mathbb{R}^{N}} (I_{\alpha} * |u|^{q}) |u|^{q} -\frac{1}{2p} \tau^{N+\alpha} 
\int_{\mathbb{R}^{N}} (I_{\alpha} * |u|^{p}) |u|^{p},
\label{eq:2.1}
\end{eqnarray}
from which we obtain that $\lim_{\tau \to \infty} E_{p,q}(u_{\tau}) = -\infty$, 
and then the claim follows.
	
Next, we show that $m_{p,q}^{\gamma} > 0$. By using \eqref{eq:1.6} and the Sobolev embedding theorem, we obtain that
\begin{equation*}
E_{p,q}(u) \geq \frac{1}{2} \|u\|_{H^{1}(\mathbb{R}^{N})}^{2} - C_{1} \|u\|_{H^{1}(\mathbb{R}^{N})}^{2q} - C_{2} \|u\|_{H^{1}(\mathbb{R}^{N})}^{2p}.
\end{equation*}
Therefore, it follows from $p>q > 1$ that there exists $\delta > 0$ such that
\begin{equation}
E_{p,q}(u) \geq \frac{1}{4} \|u\|_{H^{1}(\mathbb{R}^{N})}^{2}
\label{eq:2.2}
\end{equation}
for $\|u\|_{H^{1}(\mathbb{R}^{N})}^{2} \leq \delta$. In particular, we have $\|\gamma(0)\|_{H^{1}(\mathbb{R}^{N})}^{2} = 0 < \delta < \|\gamma(1)\|_{H^{1}(\mathbb{R}^{N})}^{2}$ for $\gamma \in \Gamma$, which implies that there exists $t_{0} \in (0,1)$ such that $\|\gamma(t_{0})\|_{H^{1}(\mathbb{R}^{N})}^{2} = \delta$. By \eqref{eq:2.2}, we have
\begin{equation*}
\frac{\delta}{4} \leq E_{p,q}(\gamma(t_{0})) \leq \sup_{t \in [0,1]} E_{p,q}(\gamma(t)),
\end{equation*}
which implies that $m_{p,q}^{\gamma} \geq \frac{\delta}{4} > 0$ since $\gamma \in \Gamma$ is arbitrary.
	
Apply Lemma \ref{lem:2.6} to the functional $E_{p,q}$, $M = [0,1]$, $M_{0} = \{0,1\}$ and $X = H^{1}(\mathbb{R}^{N})$, and the proof is complete.
\end{proof}\\

\begin{lemma} 
\label{L3.3}
Assume that $2_{\alpha}\le q<p\le2_{\alpha}^{*}$, then problem ($P$) admits a nontrivial solution $u \in H^{1}(\mathbb{R}^{N})$.
\end{lemma}
\begin{proof}
Let $\{u_{k}\}$ be a ($C$)$_{m_{p,q}^{\gamma}}$ sequence obtained in Lemma \ref{L3.2}. We first show that $\{u_{k}\}$ is bounded in 
$H^{1}(\mathbb{R}^{N})$.
By $p > q>1$, we obtain that
\begin{align*}
	m_{p,q}^{\gamma} + o(1) &\geq  E_{p,q}(u_{k}) - \frac{1}{2q}\langle E^{\prime}_{p,q}(u_{k}), u_{k} \rangle \\
	&= \frac{q-1}{2q} \int_{\mathbb{R}^{N}}\left(  |\nabla u_{k}|^{2} + |u_{k}|^{2}\right)  + \frac{p-q}{2pq}
	\int_{\mathbb{R}^{N}} (I_{\alpha} * |u_{k}|^{p}) |u_{k}|^{p},
\end{align*}
and then the sequence $\{u_{k}\}$ is bounded in $H^{1}(\mathbb{R}^{N})$.

For any sufficiently large $k$, we have
\begin{align*}
	\int_{\mathbb{R}^{N}} \left( |\nabla u_{k}|^{2} +  |u_{k}|^{2} \right) 
	&= 2 E_{p,q}(u_{k}) + \frac{1}{q} \int_{\mathbb{R}^{N}} (I_{\alpha} * |u_{k}|^{q}) |u_{k}|^{q} + \frac{1}{p} 
	\int_{\mathbb{R}^{N}} (I_{\alpha} * |u_{k}|^{p}) |u_{k}|^{p} \\
	&\geq m_{p,q}^{\gamma} > 0.
\end{align*}
That is,
\begin{equation}
	\liminf_{k \to \infty} \|u_{k}\|_{H^{1}(\mathbb{R}^{N})} > 0.
	\label{eq:2.3}
\end{equation}
We then claim that
\begin{equation}
	\liminf_{k \to \infty} \sup_{y \in \mathbb{R}^{N}} \int_{B_{1}(y)} |u_{k}(x)|^{2} > 0.
	\label{eq:2.4}
\end{equation}
If it is false, by Lemma \ref{L2.3}, after passing to a subsequence, it follows that $u_{k} \to 0$ in $L^{r}(\mathbb{R}^{N})$ 
for any $2 < r < 2^{*}$. Therefore, by $(\ref{2.0})$ and the assumptions on $p$ and $q$, we have
\begin{equation*}
	\|u_{k}\|_{H^{1}(\mathbb{R}^{N})}^{2} \leq \langle E_{p,q}^{\prime}(u_{k}), u_{k} \rangle + \int_{\mathbb{R}^{N}} 
	(I_{\alpha} * |u_{k}|^{q}) |u_{k}|^{q} + \int_{\mathbb{R}^{N}} (I_{\alpha} * |u_{k}|^{p}) |u_{k}|^{p} \to 0
\end{equation*}
as $k \to \infty$. This contradicts \eqref{eq:2.3}. So, \eqref{eq:2.4} holds. Going if necessary to a subsequence, there exists a sequence 
$\{a_{k}\} \subset \mathbb{R}^{N}$ such that, the sequence of the functions $\tilde{u}_{k}(x) := u_{k}(x - a_{k})$ converges weakly 
in $H^{1}(\mathbb{R}^{N})$ to some function $u \in H^{1}(\mathbb{R}^{N}) \setminus \{0\}$. By Lemma \ref{lem:2.4} and 
$\langle E_{p,q}^{\prime}(\tilde{u}_{k}(x)), w(x) \rangle = \langle E_{p,q}^{\prime}(u_{k}(x)), w(x + a_{k}) \rangle$, we obtain
\begin{align*}
	0 &= \lim_{k \to \infty} \int_{\mathbb{R}^{N}}\left(  \nabla \tilde{u}_{k}  \nabla w +  \tilde{u}_{k} w \right) - 
	\int_{\mathbb{R}^{N}}(I_{\alpha} * |\tilde{u}_{k}|^{q}) |\tilde{u}_{k}|^{q-2} \tilde{u}_{k} w -
	\int_{\mathbb{R}^{N}} (I_{\alpha} * |\tilde{u}_{k}|^{p}) |\tilde{u}_{k}|^{p-2} \tilde{u}_{k} w \\
	&= \int_{\mathbb{R}^{N}} \left(  \nabla u  \nabla w +  u w \right) - \int_{\mathbb{R}^{N}}(I_{\alpha} * |u|^{q}) |u|^{q-2} u w -
	\int_{\mathbb{R}^{N}} (I_{\alpha} * |u|^{p}) |u|^{p-2} u w 
\end{align*}
for any $w \in H^{1}(\mathbb{R}^{N})$. Thus, $u$ is a nontrivial weak solution of problem ($P$). The proof is complete.
\end{proof}

By Lemma \ref{L2.5} and Lemma \ref{L3.3}, we can obtain the following lemma.
\begin{lemma} 
\label{L3.4}
Assume that $2_{\alpha}< q<p<2_{\alpha}^{*}$ and 
 $u \in H^{1}(\mathbb{R}^{N}) \setminus \{0\}$ is a solution of problem ($P$). Then there exists a path 
$\gamma \in C([0,1], H^{1}(\mathbb{R}^{N}))$ such that
\begin{equation*}
\gamma(0) = 0, \quad \gamma(1/2) = u, \quad E_{p,q}(\gamma(1)) < 0
\end{equation*}
and
\begin{equation*}
E_{p,q}(\gamma(t)) < E_{p,q}(u) \quad \text{for any } t \in [0,1] \setminus \{1/2\}.
\end{equation*}
\end{lemma}

\begin{proof}
Let $u \in H^{1}(\mathbb{R}^{N}) \setminus \{0\}$ be a solution of problem ($P$), define the path $\hat{\gamma}: [0,\infty) \to H^{1}(\mathbb{R}^{N})$ as
\[
\hat{\gamma}(\tau) = \begin{cases} 
u(x / \tau), & \tau > 0, \\
0, & \tau = 0.
\end{cases}
\]
Then we have
\begin{eqnarray}
E_{p,q}(\hat{\gamma}(\tau)) &= &\frac{1}{2} \tau^{N-2} \int_{\mathbb{R}^{N}} |\nabla u|^{2} + 
\frac{1}{2} \tau^{N} \int_{\mathbb{R}^{N}} |u|^{2} \notag\\
&\quad&-\frac{1}{2q} \tau^{N+\alpha} \int_{\mathbb{R}^{N}} (I_{\alpha} * |u|^{q}) |u|^{q} - 
\frac{1}{2p} \tau^{N+\alpha} \int_{\mathbb{R}^{N}} (I_{\alpha} * |u|^{p}) |u|^{p}.
\label{eq:4.1}
\end{eqnarray}
In the following, we prove the continuity of $\hat{\gamma}$. It is obvious for $\tau > 0$. Now, we discuss the case $\tau = 0$. 
By the definition of $\hat{\gamma}(\tau)$, we get that
\begin{equation*}
\lim_{\tau \to 0^{+}} \int_{\mathbb{R}^{N}} \left( |\nabla \hat{\gamma}(\tau)|^{2} +  |\hat{\gamma}(\tau)|^{2} \right) 
= \lim_{\tau \to 0^{+}} \left( \tau^{N-2} \int_{\mathbb{R}^{N}} |\nabla u|^{2} + \tau^{N} \int_{\mathbb{R}^{N}} |u|^{2} \right) = 0,
\end{equation*}
which implies that $\hat{\gamma}$ is continuous at $0$.
	
By the Poho\v{z}aev identity $(\ref{2.1})$, we obtain that
\begin{equation}
\frac{N-2}{2N} \int_{\mathbb{R}^{N}} |\nabla u|^{2} + \frac{1}{2} \int_{\mathbb{R}^{N}} |u|^{2} - 
\frac{N+\alpha}{2Nq} \int_{\mathbb{R}^{N}} (I_{\alpha} * |u|^{q}) |u|^{q}-\frac{N+\alpha}{2Np} \int_{\mathbb{R}^{N}} (I_{\alpha} * |u|^{p}) |u|^{p}=0.
\label{eq:4.2}
\end{equation}
Substituting \eqref{eq:4.2} into \eqref{eq:4.1}, for $\tau > 0$ we have
\begin{align*}
E_{p,q}(\hat{\gamma}(\tau)) &= \left( \frac{1}{2} \tau^{N-2} - \frac{N-2}{2N} \tau^{N} \right) \int_{\mathbb{R}^{N}} |\nabla u|^{2} \nonumber \\
&\quad + \left( \frac{N+\alpha}{2Nq} \tau^{N} - \frac{1}{2q} \tau^{N+\alpha} \right) \int_{\mathbb{R}^{N}} (I_{\alpha} * |u|^{q}) |u|^{q}\\
&\quad+ \left( \frac{N+\alpha}{2Np} \tau^{N} - \frac{1}{2p} \tau^{N+\alpha} \right) \int_{\mathbb{R}^{N}} (I_{\alpha} * |u|^{p}) |u|^{p}.
\end{align*}
By direct calculation, we have
\begin{equation*}
\frac{d}{d\tau} E_{p,q}(\hat{\gamma}(\tau)) \bigg|_{\tau=1} = 0,
\end{equation*}
that is, $\tau = 1$ is a critical point of $E_{p,q}(\hat{\gamma}(\tau))$.
	
In view of Lemma \ref{L2.5} and \eqref{eq:4.1}, we know that $E_{p,q}(\hat{\gamma}(\tau))$ has a unique maximum point $\tau = 1$. 
On the other hand, we also have
\begin{equation*}
\lim_{\tau \to \infty} E_{p,q}(\hat{\gamma}(\tau)) = -\infty.
\end{equation*}
Thus, path $\gamma$ can be defined by a suitable change of variable. The proof is complete.
\end{proof}

Now we are ready to complete the proof of Theorem \ref{th1.1}.\\
\textbf{Proof of  Theorem \ref{th1.1}:}
We first obtain a ground state solution of problem ($P$). In view of Lemmas \ref{L3.2} and \ref{L3.3}, 
we obtain a ($C$)$_{m_{p,q}^{\gamma}}$ sequence $\{u_{k}\}$ of $E_{p,q}$ in $H^{1}(\mathbb{R}^{N})$ 
at the mountain-pass level $m_{p,q}^{\gamma} > 0$, which converges weakly to a solution $u \in H^{1}(\mathbb{R}^{N}) \setminus \{0\}$ 
of problem ($P$). By using Fatou lemma, we have
\begin{align*}
E_{p,q}(u) &= E_{p,q}(u) - \frac{1}{2} \langle E_{p,q}^{\prime}(u), u \rangle \\
&= \left( \frac{1}{2} - \frac{1}{2q} \right) \int_{\mathbb{R}^{N}} (I_{\alpha} * |u|^{q}) |u|^{q} + \left( \frac{1}{2} - 
\frac{1}{2p} \right) \int_{\mathbb{R}^{N}} (I_{\alpha} * |u|^{p}) |u|^{p} \\
&\leq \left( \frac{1}{2} - \frac{1}{2q} \right) \liminf_{k \to \infty} \int_{\mathbb{R}^{N}} (I_{\alpha} * |u_{k}|^{q}) |u_{k}|^{q}
 + \left( \frac{1}{2} - \frac{1}{2p} \right) \liminf_{k \to \infty} \int_{\mathbb{R}^{N}} (I_{\alpha} * |u_{k}|^{p}) |u_{k}|^{p} \\
&\leq \liminf_{k \to \infty} \left[ \left( \frac{1}{2} - \frac{1}{2q} \right) \int_{\mathbb{R}^{N}} (I_{\alpha} * |u_{k}|^{q}) |u_{k}|^{q} 
+ \left( \frac{1}{2} - \frac{1}{2p} \right) \int_{\mathbb{R}^{N}} (I_{\alpha} * |u_{k}|^{p}) |u_{k}|^{p} \right] \\
&= \liminf_{k \to \infty} \left[ E_{p,q}(u_{k}) - \frac{1}{2} \langle E_{p,q}^{\prime}(u_{k}), u_{k} \rangle \right] \\
&= m_{p,q}^{\gamma}.
\end{align*}
That is, $E_{p,q}(u) \leq m_{p,q}^{\gamma}$ and then $m_{p,q}^{g} \leq m_{p,q}^{\gamma}$. Let $v \in H^{1}(\mathbb{R}^{N}) \setminus \{0\}$ 
be any solution of problem ($P$). It follows from Lemma \ref{L3.4} and $(\ref{1.4})$ that $E_{p,q}(v) \geq m_{p,q}^{\gamma}$ 
and then $m_{p,q}^{g} \geq m_{p,q}^{\gamma}$. Hence, $E_{p,q}(u) = m_{p,q}^{\gamma} = m_{p,q}^{g}$.

The positivity and symmetry of $u$ can be obtained similar to that of \cite[Proposition $5.3$]{Moroz2}, and we omit it. The proof is complete. \hfill $\Box$\\

\section{Proof of Theorems \ref{th1.3}-\ref{th1.4}: Existence Results}
\vskip2mm

\quad We firstly give the relationship of $m_{p,q}^{g}$ and $m_{p,q}$, which are defined in (\ref{1.8}) and  (\ref{1.11}), respectively.
\begin{lemma}
\label{L4.2}
Let $N\geq 3$ and $\alpha\in(0,N)$. Then $m_{p,q}\leq m_{p,q}^{g}$ for $2_{\alpha}\le q<p\le2_{\alpha}^{*}$ and $m_{p,q}=m_{p,q}^{g}$ for $2_{\alpha}< q<p<2_{\alpha}^{*}$.
\end{lemma}

\begin{proof}
The first assertion follows from Lemma \ref{L2.2}. To prove the second assertion, for any $u\in H^{1}(\mathbb{R}^{N})\setminus\{0\}$ 
with $P_{p,q}(u)=0$, let $u_{\tau}$ be defined in (\ref{3.1}). By (\ref{4.2}), there exists $\tau_{0}>0$ large enough 
such that $E_{p,q}(u_{\tau_{0}})<0$. Theorem \ref{th1.1} and Lemma \ref{L4.1} imply that
\begin{equation*}
	m_{p,q}^{\gamma}\leq\max_{\tau\geq 0}E_{p,q}(u_{\tau})=E_{p,q}(u).
\end{equation*}
Since $u$ is arbitrary, we obtain that $m_{p,q}^{g}=m_{p,q}^{\gamma}\leq m_{p,q}$ and hence $m_{p,q}=m_{p,q}^{g}$ 
for $2_{\alpha}< q<p<2_{\alpha}^{*}$.
\end{proof}

The following several lemmas are concerned with the properties of $m_{p,q}$.
\begin{lemma}
Assume that $N\geq 3$, $\alpha\in(0,N)$ and $2_{\alpha}\le q<p\le2_{\alpha}^{*}$. 
Then for every $\mu,\lambda>0$, $m_{p,q}\geq 0$.
\end{lemma}

\begin{proof}
Let $\{u_{n}\}\subset H^{1}(\mathbb{R}^{N})\setminus\{0\}$ be a sequence satisfying $\lim_{n\to\infty}E_{p,q}(u_{n})=m_{p,q}$ 
and $P_{p,q}(u_{n})=0$. Then we have
\begin{align*}
E_{p,q}(u_{n}) &= E_{p,q}(u_{n})-\frac{1}{N}P_{p,q}(u_{n}) \\
&= \frac{1}{N}\int_{\mathbb{R}^{N}}|\nabla u_{n}|^{2}+\frac{\mu\alpha}{2Nq}\int_{\mathbb{R}^{N}}(I_{\alpha}*|u_{n}|^{q})|u_{n}|^{q}+
\frac{\lambda\alpha}{2Np}\int_{\mathbb{R}^{N}}(I_{\alpha}*|u_{n}|^{p})|u_{n}|^{p} \\
&\geq 0,
\end{align*}
which implies that $m_{p,q}\geq 0$.
\end{proof}

\begin{lemma}
\label{L4.4}
Assume that $N\geq 3$, $\alpha\in(0,N)$, $2_{\alpha}< q<p<2_{\alpha}^{*}$. 
Then for every $\mu,\lambda>0$, $\limsup_{p\to2_{\alpha}}m_{p,q}\leq m_{2_{\alpha},q}$, $\limsup_{p\to2_{\alpha}^{*}}m_{p,q}\leq m_{2_{\alpha}^{*},q}$ and $\limsup_{p\to2_{\alpha}^{*},q\to2_{\alpha}}m_{p,q}\leq m_{2_{\alpha}^{*},2_{\alpha}}$.
\end{lemma}
\begin{proof}
We only prove that $\limsup_{p\to2_{\alpha}^{*},q\to2_{\alpha}}m_{p,q}\leq m_{2_{\alpha}^{*},2_{\alpha}}$ here. The others can be done similarly. 
For any fixed $\epsilon\in(0,1)$, there exists $u\in H^{1}(\mathbb{R}^{N})\setminus\{0\}$ with $P_{2_{\alpha}^{*},2_{\alpha}}(u)=0$ such that $E_{2_{\alpha}^{*},2_{\alpha}}(u)<m_{2_{\alpha}^{*},2_{\alpha}}+\epsilon$. It follows from (\ref{4.2}) that there exists $\tau_{0}>0$ large enough 
such that $E_{2_{\alpha}^{*},2_{\alpha}}(u_{\tau_{0}})\leq-2$. It follows from the Young inequality that
\begin{equation}
|u|^{p}\leq\frac{2_{\alpha}^{*}-p}{2_{\alpha}^{*}-2_{\alpha}}|u|^{2_{\alpha}}
+\frac{p-2_{\alpha}}{2_{\alpha}^{*}-2_{\alpha}}|u|^{2_{\alpha}^{*}}. \label{4.3}
\end{equation}
By the Hardy-Littlewood-Sobolev inequality and the Sobolev embedding theorem, there exist $C_{1},C_{2}>0$ independent of $u$, such that
\begin{eqnarray}
&&\int_{\mathbb{R}^{N}}(I_{\alpha}*|u|^{2_{\alpha}})\,|u|^{2_{\alpha}}\leq C_{1}\|u\|_{2}^{2\cdot2_{\alpha}}
\leq C_{2}\|u\|_{H^{1}(\mathbb{R}^{N})}^{2\cdot2_{\alpha}}, \notag\\
&&\int_{\mathbb{R}^{N}}(I_{\alpha}*|u|^{2_{\alpha}^{*}})\,|u|^{2_{\alpha}^{*}}\leq C_{1}\|u\|_{2N/(N-2)}^{2\cdot2_{\alpha}^{*}}
\leq C_{2}\|u\|_{H^{1}(\mathbb{R}^{N})}^{2\cdot2_{\alpha}^{*}}, \label{4.4}\\
&&\int_{\mathbb{R}^{N}}(I_{\alpha}*|u|^{2_{\alpha}})\,|u|^{2_{\alpha}^{*}}\leq C_{1}\|u\|_{2}^{2_{\alpha}}\|u\|_{2^{*}}^{2_{\alpha}^{*}}
\leq C_{2}\|u\|_{H^{1}(\mathbb{R}^{N})}^{2_{\alpha}+2_{\alpha}^{*}}. \notag
\end{eqnarray}
Then the Lebesgue dominated convergence theorem implies that
\begin{equation*}		\frac{\mu\tau^{N+\alpha}}{2q}\int_{\mathbb{R}^{N}}(I_{\alpha}*|u|^{q})\,|u|^{q}+	\frac{\lambda\tau^{N+\alpha}}{2p}\int_{\mathbb{R}^{N}}(I_{\alpha}*|u|^{p})\,|u|^{p}
\end{equation*}
is continuous on $q\in[2_{\alpha},2_{\alpha}^{*})$ and $p\in(2_{\alpha},2_{\alpha}^{*}]$ uniformly with $\tau\in[0,\tau_{0}]$. 
Hence, there exists $\delta>0$ such that $|E_{p,q}(u_{\tau})-E_{2_{\alpha}^{*},2_{\alpha}}(u_{\tau})|<\epsilon$ 
for $2_{\alpha}<q<2_{\alpha}+\delta$, $2_{\alpha}^{*}-\delta<p<2_{\alpha}^{*}$ and $0\leq\tau\leq\tau_{0}$, which implies that $E_{p,q}(u_{\tau_{0}})\leq-1$ for all $2_{\alpha}<q<2_{\alpha}+\delta$ and $2_{\alpha}^{*}-\delta<p<2_{\alpha}^{*}$. 
Since $E_{p,q}(u_{\tau})>0$ for $\tau$ small enough and $E_{p,q}(u_{0})=0$ for $2_{\alpha}\le q<p\le2_{\alpha}^{*}$, there exists $\tau_{p,q}\in(0,\tau_{0})$ such that 
$\frac{d}{d\tau}(E_{p,q}(u_{\tau}))\mid_{\tau=\tau_{p,q}}=0$ and then $P_{p,q}(u_{\tau_{p,q}})=0$. By Lemma \ref{L4.1}, $E_{2_{\alpha}^{*},2_{\alpha}}(u_{\tau_{p,q}})\leq E_{2_{\alpha}^{*},2_{\alpha}}(u)$. Hence,
\begin{equation*}
m_{p,q}\leq E_{p,q}(u_{\tau_{p,q}})\leq E_{2_{\alpha}^{*},2_{\alpha}}(u_{\tau_{p,q}})+\epsilon\le E_{2_{\alpha}^{*},2_{\alpha}}(u)+\epsilon<m_{2_{\alpha}^{*},2_{\alpha}}+2\epsilon
\end{equation*}
for any $2_{\alpha}<q<2_{\alpha}+\delta$ and $2_{\alpha}^{*}-\delta<q<2_{\alpha}^{*}$. Thus, $\limsup_{p\to2_{\alpha}^{*},q\to2_{\alpha}}m_{p,q}\leq m_{2_{\alpha}^{*},2_{\alpha}}$.
\end{proof}

Let $2_{\alpha}< q<p<2_{\alpha}^{*}$, Theorem \ref{th1.1} and Lemma \ref{L2.2} and \ref{L4.2}  
imply that there exists a positive and radially nonincreasing function sequence $\{u_{p,q}\}\subset H^{1}_{r}(\mathbb{R}^{N})\setminus\{0\}$ 
such that
\begin{equation}
	E^{\prime}_{p,q}(u_{p,q})=0, \quad E_{p,q}(u_{p,q})=m_{p,q} \quad \text{and} \quad P_{p,q}(u_{p,q})=0. \label{4.5}
\end{equation}

For such a function sequence, we have the following result.

\begin{lemma}
\label{L4.5}
Assume that $N\geq 3$, $\alpha\in(0,N)$, $2_{\alpha}< q<p<2_{\alpha}^{*}$ and $\{u_{p,q}\}\subset H^{1}_{r}(\mathbb{R}^{N})\backslash\{0\}$ satisfies (\ref{4.5}). Then for every $\mu,\lambda>0$, $\{u_{p,q}\}_{q\to 2_{\alpha}}$, 
$\{u_{p,q}\}_{p\to2_{\alpha}^{*}}$, $\{u_{p,q}\}_{p\to 2_{\alpha}^{*},q\to2_{\alpha}}$ are bounded in $H^{1}(\mathbb{R}^{N})$ and
\begin{equation*}
\liminf_{q\to2_{\alpha}}m_{p,q}>0, \quad \liminf_{p\to2_{\alpha}^{*}}m_{p,q}>0, \quad \liminf_{p\to 2_{\alpha}^{*},q\to2_{\alpha}}m_{p,q}>0.
\end{equation*}
\end{lemma}

\begin{proof}
We only prove this lemma for $p\to2_{\alpha}^{*}$. The others can be done similarly. By Lemma \ref{L4.4}, for $p\to2_{\alpha}^{*}$, we get that
\begin{align}
m_{2_{\alpha}^{*},q}+1\geq m_{p,q} &= E_{p,q}(u_{p,q})-\frac{1}{2q}\langle E^{\prime}_{p,q}(u_{p,q}),u_{p,q}\rangle \nonumber \\
&= \left(\frac{1}{2}-\frac{1}{2q}\right)\int_{\mathbb{R}^{N}}\left( |\nabla u_{p,q}|^{2}+|u_{p,q}|^{2}\right)  \nonumber \\
&\qquad +\left(\frac{1}{2q}-\frac{1}{2p}\right)\lambda\int_{\mathbb{R}^{N}}(I_{\alpha}*|u_{p,q}|^{p})|u_{p,q}|^{p}. \label{4.7}
\end{align}
Thus, the sequence $\{u_{p,q}\}$ is bounded in $H^{1}(\mathbb{R}^{N})$ for $p\to2_{\alpha}^{*}$.
	
By $(\ref{4.3})$, $(\ref{4.4})$, the Cauchy inequality and the Sobolev imbedding theorem, for $p\to2_{\alpha}^{*}$, 
there exists $C_{3},C_{4}>0$ such that
\begin{align*}
0 &= P_{p,q}(u_{p,q}) = \frac{N-2}{2}\int_{\mathbb{R}^{N}}|\nabla u_{p,q}|^{2}+\frac{N}{2}\int_{\mathbb{R}^{N}}|u_{p,q}|^{2} \\
&\quad -\frac{\mu(N+\alpha)}{2q}\int_{\mathbb{R}^{N}}(I_{\alpha}*|u_{p,q}|^{q})\,|u_{p,q}|^{q}-\frac{\lambda(N+\alpha)}{2p}
\int_{\mathbb{R}^{N}}(I_{\alpha}*|u_{p,q}|^{p})\,|u_{p,q}|^{p} \\
&\geq C_{3}\|u_{p,q}\|_{H^{1}(\mathbb{R}^{N})}^{2}-C_{4}\left(\|u_{p,q}\|_{H^{1}(\mathbb{R}^{N})}^{22_{\alpha}}
+\|u_{p,q}\|_{H^{1}(\mathbb{R}^{N})}^{22_{\alpha}^{*}}\right),
\end{align*}
which implies that there exists $C_{5}>0$ such that
\begin{equation}
\|u_{p,q}\|_{H^{1}(\mathbb{R}^{N})}\geq C_{5}. \label{4.8}
\end{equation}
Combining $(\ref{4.7})$ and $(\ref{4.8})$, we obtain that $\liminf_{p\to2_{\alpha}^{*}}m_{p,q}>0$.
\end{proof}

Lemmas \ref{L4.4} and \ref{L4.5} imply that $m_{2_{\alpha}^{*},q},m_{2_{\alpha},q},m_{2_{\alpha}^{*},2_{\alpha}}>0$. 
To study the properties of $m_{p,q}$, we first consider the following critical Choquard equations
\begin{equation}
	-\Delta W  = (I_{\alpha} * |W|^{2_{\alpha}^{*}})|W|^{2_{\alpha}^{*}-2}W \quad \text{in } \mathbb{R}^{N},\label{1.16}
\end{equation}
and
\begin{equation}
	-\Delta V  = (I_{\alpha} * |V|^{2_{\alpha}})|V|^{2_{\alpha}-2}V \quad \text{in } \mathbb{R}^{N}.\label{1.17}
\end{equation}
It is known \cite[Lemma $1.2$]{Lele} that the radial ground states of Eq.$(\ref{1.16})$ are given by the function
\begin{equation}
	W_{1}(x) := \left[ N(N-2) \right]^{\frac{N-2}{4}} \left( \frac{1}{1+|x|^{2}} \right)^{\frac{N-2}{2}}\label{1.18} 
\end{equation}
and the family of its rescalings
\begin{equation}
	W_{\epsilon}(x) := \epsilon^{-\frac{N-2}{2}} W_{1}(x/\epsilon), \quad \epsilon > 0. \label{1.19}
\end{equation}
Moreover, $W_{1}(x)$ is the extremal function of
\begin{equation*}
	S_{\alpha} := \inf_{u \in D^{1,2}(\mathbb{R}^{N}) \setminus \{0\}} \frac{\int_{\mathbb{R}^{N}} |\nabla u|^{2}}{\left( \int_{\mathbb{R}^{N}} (I_{\alpha} * |u|^{2^{*}_{\alpha}}) |u|^{2^{*}_{\alpha}} \right)^{\frac{1}{2^{*}_{\alpha}}}}.
\end{equation*}
In \cite[Lemma $1.2$]{GaoF}, they proved that $S_{\alpha}=\frac{S}{(A_{\alpha}(N)C_{\alpha}(N))^{\frac{1}{2^{*}_{\alpha}}}}$, where 
\begin{equation*}
	S:=\inf_{u\in D^{1,2}(\mathbb{R}^{N})\setminus\{0\}}\frac{\int_{\mathbb{R}^{N}}|\nabla u|^{2}}{\left(\int_{\mathbb{R}^{N}}
		|u|^{\frac{2N}{N-2}}\right)^{\frac{N-2}{N}}},
\end{equation*}
$A_{\alpha}(N)$ and $C_{\alpha}(N)$
are defined in $(\ref{1.002})$ and $(\ref{2.01})$, respectively.
It is well-known \cite[Lemma $4.3$]{Lieb}, that the radial ground states of Eq.$(\ref{1.17})$ are given by the function
\begin{equation}
	V_{1}(x) := \left( \frac{A}{1 + |x|^{2}} \right)^{\frac{N}{2}} \label{1.20}
\end{equation}
with a suitable constant $A > 0$, and the family of its rescalings
\begin{equation*}
	V_{\rho}(x) := \rho^{-\frac{N}{2}} U_{1}(x/\rho), \quad \rho > 0. 
\end{equation*}
Moreover, $V_{1}(x)$ is the extremal function of $S_{1}$, where
\begin{equation}
	S_{1}=\inf_{u\in H^{1}(\mathbb{R}^{N})\setminus\{0\}}\frac{\int_{\mathbb{R}^{N}}|u|^{2}}{\left(\int_{\mathbb{R}^{N}}(I_{\alpha}*|u|^{2_{\alpha}})|u|^{2_{\alpha}}\right)^{\frac{1}{2_{\alpha}}}}. 
\end{equation}
In this paper, we choose $A$ such that 
\begin{equation}
	\int_{\mathbb{R}^{N}}(I_{\alpha}*|V_{1}|^{2_{\alpha}})|V_{1}|^{2_{\alpha}}=1.
\end{equation}

In the following, we will give the upper estimates of $m_{2_{\alpha}^{*},q},m_{2_{\alpha},q}$ and $m_{2_{\alpha}^{*},2_{\alpha}}$ 
in three lemmas. 
To the end, for any $\epsilon,\delta>0$, we define
\begin{equation}
u_{\epsilon}(x)=\varphi(x)W_{\epsilon}(x), \quad v_{\delta}(x)=\delta^{\frac{N}{2}}V_{1}(\delta x), \label{4.9}
\end{equation}
where $\varphi\in C_{c}^{\infty}(\mathbb{R}^{N})$ is a cut off function satisfying: (a) $0\leq\varphi(x)\leq 1$ for any 
$x\in\mathbb{R}^{N}$; (b) $\varphi(x)\equiv 1$ in $B_{1}(0)$; (c) $\varphi(x)\equiv 0$ in $\mathbb{R}^{N}\setminus B_{2}(0)$. $W_{\epsilon}$ and  $V_{1}$ are defined in $(\ref{1.19})$ and $(\ref{1.20})$, respectively.

By \cite{Brez} (see also \cite[Lemma $1.46$]{Willem1996}), we have the following estimates.
\begin{equation}
\int_{\mathbb{R}^{N}}|\nabla u_{\epsilon}|^{2} = S^{\frac{N}{2}}+O(\epsilon^{N-2}), \quad N\geq 3,
\end{equation}
\begin{equation}
\int_{\mathbb{R}^{N}}|u_{\epsilon}|^{2N/(N-2)} = S^{\frac{N}{2}}+O(\epsilon^{N}), \quad N\geq 3, 
\end{equation}
and
\begin{equation}
\int_{\mathbb{R}^{N}}|u_{\epsilon}|^{2}=\left\{\begin{array}{ll}
K_{2}\epsilon^{2}+O(\epsilon^{N-2}), & N\geq 5, \\
K_{2}\epsilon^{2}\,|\ln\epsilon|+O(\epsilon^{2}), & N=4, \\
K_{2}\epsilon+O(\epsilon^{2}), & N=3,
\end{array}\right. 
\end{equation}
where $K_{2}>0$. By direct calculation, for $p\in(2_{\alpha},2_{\alpha}^{*})$, there exists $K_{3}>0$ such that
\begin{equation}
\int_{\mathbb{R}^{N}}(I_{\alpha}*|u_{\epsilon}|^{p})\,|u_{\epsilon}|^{p}\geq K_{3}\epsilon^{-(N-2)p+N+\alpha}. 
\end{equation}
Moreover, similar to \cite{Gao2}, by direct computation, we have
\begin{equation}
\int_{\mathbb{R}^{N}}\big{(}I_{\alpha}*|u_{\epsilon}|^{2_{\alpha}^{*}}\big{)}\,|u_{\epsilon}|^{2_{\alpha}^{*}}
\geq(A_{\alpha}(N)C_{\alpha}(N))^{\frac{N}{2}}S_{\alpha}^{\frac{N+\alpha}{2}}+O(\epsilon^{\frac{N+\alpha}{2}}). 
\end{equation}

\begin{lemma}
\label{L4.6}
Let $N\geq 3$, $\alpha\in(0,N)$ and $q\in(2_{\alpha},2_{\alpha}^{*})$.
		
$(1)$ If $q\in\left(1+ \frac{\alpha+1}{N-2},2_{\alpha}^{*}\right) $ for $N=3$ or $q\in
\left(1+ \frac{\alpha}{N-2},2_{\alpha}^{*}\right) $ for $N\ge 4$, then for every $\mu,\lambda>0$
\begin{equation}
m_{2_{\alpha}^{*},q}<\frac{2+\alpha}{2(N+\alpha)}\lambda^{-\frac{N-2}{2+\alpha}}S_{\alpha}^{\frac{N+\alpha}{2+\alpha}}. \label{4.16}
\end{equation}
		
$(2)$ If  $q\in\left(2_{\alpha},1+\frac{\alpha+1}{N-2}\right] $ for $N=3$ or $q\in
\left(2_{\alpha},1+\frac{\alpha}{N-2}\right] $ for $N\ge4$, then for every $\lambda>0$, there exists $\mu_{0}>0$ 
such that $(\ref{4.16})$ holds for $\mu>\mu_{0}$.

\end{lemma}

\begin{proof}
We use $u_{\epsilon}$ to estimate $m_{2_{\alpha}^{*},q}$, where $u_{\epsilon}$ is defined in $(\ref{4.9})$. By Lemma \ref{L4.1}, 
there exists a unique $\tau_{\epsilon}$ such that $P_{2_{\alpha}^{*},q}((u_{\epsilon})_{\tau_{\epsilon}})=0$ and $E_{2_{\alpha}^{*},q}((u_{\epsilon})_{\tau_{\epsilon}})=\sup_{\tau\geq 0}E_{2_{\alpha}^{*},q}((u_{\epsilon})_{\tau})$. 
Thus, $m_{2_{\alpha}^{*},q}\leq\sup_{\tau\geq 0}E_{2_{\alpha}^{*},q}((u_{\epsilon})_{\tau})$. By direct calculation, one has
\begin{align}
E_{2_{\alpha}^{*},q}((u_{\epsilon})_{\tau}) &= \frac{\tau^{N-2}}{2}\int_{\mathbb{R}^{N}}|\nabla u_{\epsilon}|^{2}+\frac{\tau^{N}}{2}\int_{\mathbb{R}^{N}}|u_{\epsilon}|^{2} \nonumber \\
&\qquad -\frac{\mu\tau^{N+\alpha}}{2q}\int_{\mathbb{R}^{N}}(I_{\alpha}*|u_{\epsilon}|^{q})|u_{\epsilon}|^{q}-
\frac{\lambda\tau^{N+\alpha}}{22_{\alpha}^{*}}\int_{\mathbb{R}^{N}}(I_{\alpha}*|u_{\epsilon}|^{2_{\alpha}^{*}})|u_{\epsilon}|^{2_{\alpha}^{*}} \notag\\
&\leq\frac{\tau^{N-2}}{2}\left( S^{\frac{N}{2}}+O(\epsilon^{N-2})\right) -\frac{\lambda\tau^{N+\alpha}}{22_{\alpha}^{*}}
\left((A_{\alpha}(N)C_{\alpha}(N))^{\frac{N}{2}}
S_{\alpha}^{\frac{N+\alpha}{2}}+O(\epsilon^{\frac{N+\alpha}{2}})\right) \nonumber \\
&\quad +\frac{\tau^{N}}{2}
\left\{\begin{array}{ll}
K_{2}\epsilon^{2}+O(\epsilon^{N-2}), & N\geq 5, \\
K_{2}\epsilon^{2}|\ln\epsilon|+O(\epsilon^{2}), & N=4, \\
K_{2}\epsilon+O(\epsilon^{2}), & N=3,
\end{array}\right. \nonumber \\
&\quad -\frac{\mu\tau^{N}}{2q}K_{3}\epsilon^{-(N-2)q+N+\alpha}. \label{4.17}
\end{align}
	
We claim that for every fixed $\lambda>0$ there exist $\tau_{0},\tau_{1}>0$ independent of $\epsilon$ and $\mu>0$ such that 
$\tau_{\epsilon}\in[\tau_{0},\tau_{1}]$ for $\epsilon>0$ small. Suppose by contradiction that $\tau_{\epsilon}\to 0$ or 
$\tau_{\epsilon}\rightarrow\infty$ as $\epsilon\to 0$. $(\ref{4.17})$ implies that 
$\sup_{\tau\geq 0}E_{2_{\alpha}^{*},q}((u_{\epsilon})_{\tau})\leq 0$ as $\epsilon\to 0$ and then $m_{2_{\alpha}^{*},q}\leq 0$, 
which contradicts $m_{2_{\alpha}^{*},q}>0$. Thus, the claim holds.
	
By direct calculation, we obtain
\begin{equation}
\frac{\tau^{N-2}}{2}S^{\frac{N}{2}}-\frac{\lambda\tau^{N+\alpha}}{22_{\alpha}^{*}}\left( A_{\alpha}(N)C_{\alpha}(N)\right) ^{\frac{N}{2}}S_{\alpha}^{\frac{N+\alpha}{2}}\leq\frac{2+\alpha}{2(N+\alpha)}\lambda^{-\frac{N-2}{2+\alpha}}S_{\alpha}^{\frac{N+\alpha}{2+\alpha}}. 
\end{equation}
	
For $N= 3$ and $q\in\left(1+ \frac{\alpha+1}{N-2},2_{\alpha}^{*}\right) $ or $N\ge4$ and $q\in\left(1+ \frac{\alpha}{N-2},2_{\alpha}^{*}\right) $, we have
\begin{align*}
0<-(N-2)q+N+\alpha<
	\left\{\begin{array}{ll}
	1, & N= 3, \\
	2, & N\ge4.
	\end{array}\right. 
\end{align*}
 Thus, for every $\mu,\lambda>0$, 
\begin{equation}
\sup_{\tau\geq 0}E_{2_{\alpha}^{*},q}((u_{\epsilon})_{\tau})<\frac{2+\alpha}{2(N+\alpha)}\lambda^{-\frac{N-2}{2+\alpha}}
S_{\alpha}^{\frac{N+\alpha}{2+\alpha}} \label{4.19}
\end{equation}
for $\epsilon>0$ small enough. If $q\in\left(2_{\alpha},1+\frac{\alpha+1}{N-2}\right] $ 
for $N=3$ or $q\in\left(2_{\alpha},1+\frac{\alpha}{N-2}\right]  $ for $N\ge4$, there exists $\mu_{0}>0$ and $\epsilon_{0}>0$ 
such that $(\ref{4.19})$ holds for $\mu>\mu_{0}$ and $\epsilon=\epsilon_{0}$. The proof is complete.
\end{proof}

\begin{lemma}
\label{L4.7}
Let $N\geq 3$, $\alpha\in(0,N)$ and $p\in(2_{\alpha},2_{\alpha}^{*})$.

$(1)$ If $p\in\left(2_{\alpha},1+\frac{\alpha+2}{N}\right) $, then for every $\lambda,\mu>0$,
\begin{equation}
m_{p,2_{\alpha}}<\frac{\alpha}{2(N+\alpha)}\mu^{-\frac{N}{\alpha}}S_{1}^{\frac{N+\alpha}{\alpha}}. \label{4.20}
\end{equation}
		
$(2)$ If $p\in\left[1+ \frac{\alpha+2}{N},2_{\alpha}^{*}\right) $, then for every $\mu>0$, there exists $\lambda_{0}>0$ 
such that $(\ref{4.20})$ holds for $\lambda>\lambda_{0}$.

\end{lemma}

\begin{proof}
We use $v_{\delta}$ to estimate $m_{p,2_{\alpha}}$, where $v_{\delta}$ is defined in $(\ref{4.9})$. 
Similar to the proof of Lemma \ref{L4.6}, we have
\begin{align}
E_{p,2_{\alpha}}((v_{\delta})_{\tau}) &= \frac{\tau^{N-2}}{2}\int_{\mathbb{R}^{N}}|\nabla v_{\delta}|^{2}
+\frac{\tau^{N}}{2}\int_{\mathbb{R}^{N}}|v_{\delta}|^{2} \nonumber \\
&\qquad -\frac{\lambda\tau^{N+\alpha}}{2p}\int_{\mathbb{R}^{N}}(I_{\alpha}*|v_{\delta}|^{p})\,|v_{\delta}|^{p}
-\frac{\mu\tau^{N+\alpha}}{22_{\alpha}}\int_{\mathbb{R}^{N}}(I_{\alpha}*|v_{\delta}|^{2_{\alpha}})|v_{\delta}|^{2_{\alpha}} \nonumber \\
&=\frac{\tau^{N-2}}{2}\delta^{2}\int_{\mathbb{R}^{N}}|\nabla V|^{2}+\frac{\tau^{N}}{2}\int_{\mathbb{R}^{N}}|V|^{2}
-\frac{\lambda\tau^{N+\alpha}}{2p}\delta^{pN-N-\alpha}
\int_{\mathbb{R}^{N}}(I_{\alpha}*|V|^{p})|V|^{p} \nonumber \\
&\qquad -\frac{\mu\tau^{N+\alpha}}{22_{\alpha}}\int_{\mathbb{R}^{N}}(I_{\alpha}*|V|^{2_{\alpha}})|V|^{2_{\alpha}} 
\end{align}
and then for every $\mu>0$, there exist $\tau_{2},\tau_{3}>0$ independent of $\delta$ and $\mu>0$ such that 
$\tau_{\delta}\in[\tau_{2},\tau_{3}]$ for $\delta>0$ small. Direct calculation gives that
\begin{equation}
\frac{\tau^{N}}{2}\int_{\mathbb{R}^{N}}|V|^{2}-\frac{\mu\tau^{N+\alpha}}{22_{\alpha}}
\int_{\mathbb{R}^{N}}(I_{\alpha}*|V|^{2_{\alpha}})|V|^{2_{\alpha}}\leq\frac{\alpha}{2(N+\alpha)}\mu^{-\frac{N}{\alpha}}S_{1}^{\frac{N+\alpha}{\alpha}}. 
\end{equation}
	
If $p\in\left(2_{\alpha},1+\frac{\alpha+2}{N}\right) $, we have $pN-N-\alpha<2$. Thus, for every $\mu,\lambda>0$,
\begin{equation}
\sup_{\tau\geq 0}E_{p,2_{\alpha}}((v_{\delta})_{\tau})<\frac{\alpha}{2(N+\alpha)}\mu^{-\frac{N}{\alpha}}S_{1}^{\frac{N+\alpha}{\alpha}} \label{4.23}
\end{equation}
for $\delta>0$ small enough. If $p\in\left[1+ \frac{\alpha+2}{N},2_{\alpha}^{*}\right) $, then for every $\mu>0$, 
there exists $\lambda_{0}>0$ and $\delta_{0}>0$ such that $(\ref{4.23})$ holds for $\lambda>\lambda_{0}$ and $\delta=\delta_{0}$. The proof is complete.
\end{proof}

\begin{lemma}
\label{L4.8}
Let $N\geq 3$ and $\alpha\in(0,N)$. Then for sufficiently large $\mu$ and $\lambda>0$,
\begin{equation*}
m_{2_{\alpha}^{*},2_{\alpha}}<\min\left\{\frac{\alpha}{2(N+\alpha)}\mu^{-\frac{N}{\alpha}}
S_{1}^{\frac{N+\alpha}{\alpha}},\frac{2+\alpha}{2(N+\alpha)}\lambda^{-\frac{N-2}{2+\alpha}}S_{\alpha}^{\frac{N+\alpha}{2+\alpha}}\right\}.
\end{equation*}
\end{lemma}

\begin{proof}
We first use $v_{\delta}$ to estimate $m_{2_{\alpha}^{*},2_{\alpha}}$, where $v_{\delta}$ is defined in (\ref{4.9}). 
Similar to the proof of Lemma \ref{L4.7},
\begin{eqnarray*}
E_{2_{\alpha}^{*},2_{\alpha}}((v_{\delta})_{\tau})&=& \frac{\tau^{N-2}}{2}\delta^{2}\int_{\mathbb{R}^{N}}|\nabla V|^{2}
+\frac{\tau^{N}}{2}\int_{\mathbb{R}^{N}}|V|^{2}\\
&\quad&-\frac{\mu\tau^{N+\alpha}}{22_{\alpha}}\int_{\mathbb{R}^{N}}\left( I_{\alpha}*|V|^{2_{\alpha}}\right)|V|^{2_{\alpha}}  -\frac{\lambda\tau^{N+\alpha}}{22_{\alpha}^{*}}\int_{\mathbb{R}^{N}}\left( I_{\alpha}*|V|^{2_{\alpha}^{*}}\right) |V|^{2_{\alpha}^{*}}.
\end{eqnarray*}
Thus, there exist $\tau_{6}, \tau_{7}>0$ independent of $\mu,\lambda>1$ and $\delta>0$ such that $\tau_{\delta}\in[\tau_{6},\tau_{7}]$ 
for $\delta>0$ small. Hence, for sufficiently small $\delta>0$, there exists $\lambda_{0}>1$ such that
\begin{equation*}
\sup_{\tau\geq 0}E_{2_{\alpha}^{*},2_{\alpha}}((v_{\delta})_{\tau})<\frac{\alpha}{2(N+\alpha)}\mu^{-\frac{N}{\alpha}}S_{1}^{\frac{N+\alpha}{\alpha}}
\end{equation*}
for $\lambda>\lambda_{0}$ and then $m_{2_{\alpha}^{*},2_{\alpha}}<\frac{\alpha}{2(N+\alpha)}\mu^{-\frac{N}{\alpha}}S_{1}^{\frac{N+\alpha}{\alpha}}$.
	
Next, we use $u_{\epsilon}$ to estimate $m_{2_{\alpha}^{*},2_{\alpha}}$, where $u_{\epsilon}$ is defined in $(\ref{4.9})$. 
Similar to the proof of Lemma \ref{L4.6},
\begin{eqnarray*}
E_{2_{\alpha}^{*},2_{\alpha}}((u_{\epsilon})_{\tau}) &\leq& \frac{\tau^{N-2}}{2}\left( S^{\frac{N}{2}}+O(\epsilon^{N-2})\right) -\frac{\lambda\tau^{N+\alpha}}{22_{\alpha}^{*}}\left(\left( A_{\alpha}(N)C_{\alpha}(N)\right) ^{\frac{N}{2}}S_{\alpha}^{\frac{N+\alpha}{2}}+O(\epsilon^{\frac{N+\alpha}{2}})\right)\\
&\quad&	-\frac{\mu\tau^{N+\alpha}}{22_{\alpha}}K_{3}\epsilon^{-(N-2)2_{\alpha}+N+\alpha} + \frac{\tau^{N}}{2}
\left\{\begin{array}{ll}
K_{2}\epsilon^{2}+O(\epsilon^{N-2}), & N\geq 5, \\
K_{2}\epsilon^{2}|\ln\epsilon|+O(\epsilon^{2}), & N=4, \\
K_{2}\epsilon+O(\epsilon^{2}), & N=3.
\end{array}\right.
\end{eqnarray*}
Thus, there exist $\tau_{8}, \tau_{9}>0$ independent of $\mu,\lambda>1$ and $\epsilon>0$ such that $\tau_{\epsilon}\in[\tau_{8},\tau_{9}]$ 
for $\epsilon>0$ small. Hence, for sufficiently small $\epsilon>0$, there exists $\mu_{0}>1$ such that
\begin{equation*}
\sup_{\tau\geq 0}E_{2_{\alpha}^{*},2_{\alpha}}((u_{\epsilon})_{\tau})<\frac{2+\alpha}{2(N+\alpha)}\lambda^{-\frac{N-2}{2+\alpha}}
S_{\alpha}^{\frac{N+\alpha}{2+\alpha}}
\end{equation*}
for $\mu>\mu_{0}$ and then $m_{2_{\alpha}^{*},2_{\alpha}}<\frac{2+\alpha}{2(N+\alpha)}\lambda^{-\frac{N-2}{2+\alpha}}
S_{\alpha}^{\frac{N+\alpha}{2+\alpha}}$. The proof is complete.
\end{proof}

Now we are ready to prove Theorems \ref{th1.3}--\ref{th1.4}.\\
\textbf{Proof of Theorem \ref{th1.3} (Existence result):}
Let $q_{n}\to {2_{\alpha}}^{+}$ as $n\to\infty$ and $\{u_{n}:=u_{p,q_{n}}\}\subset H^{1}_{r}(\mathbb{R}^{N})$ be a positive 
and radially nonincreasing sequence which satisfies $(\ref{4.5})$. Lemma \ref{L4.5} shows that $\{u_{n}\}$ is bounded in $H^{1}(\mathbb{R}^{N})$. 
Thus, there exists a nonnegative and radially nonincreasing function $u\in H^{1}_{r}(\mathbb{R}^{N})$ such that up to a subsequence, 
$u_{n}\rightharpoonup u$  in $H^{1}(\mathbb{R}^{N})$, $u_{n}\to u$ in $L^{r}(\mathbb{R}^{N})$ 
for $r\in\left( 2,2^{*}\right) $ and $u_{n}\to u$ a.e. in $\mathbb{R}^{N}$. 

Next, we will show that $u$ is a solution of problem ($P$). 
By $q_{n}\to {2_{\alpha}}^{+}$ 
and the H\"{o}lder inequality, we have
\begin{equation}
	\{|u_{n}|^{q_{n}}\} \text{ is bounded in } L^{\frac{2N}{N+\alpha}}(\mathbb{R}^{N}),\label{4.34}
\end{equation}
$\{|u_{n}|^{q_{n}-2}u_{n}\}$ is bounded in $L^{\frac{2N2_{\alpha}}{(2_{\alpha}-1)(N+\alpha)}}(\mathbb{R}^{N})$, 
$\{|u_{n}|^{q_{n}-2}u_{n}\psi\}$ is bounded in $L^{\frac{2N}{N+\alpha}}(\mathbb{R}^{N})$ and $\{|u|^{2_{\alpha}-2}u\psi\}
\subset L^{\frac{2N}{N+\alpha}}(\mathbb{R}^{N})$ for any $\psi\in C^{\infty}_{c}(\mathbb{R}^{N})$. 
By $(\ref{4.34})$, we have $|u_{n}|^{q_{n}}\rightharpoonup|u|^{2_{\alpha}}$  in 
$L^{\frac{2N}{N+\alpha}}(\mathbb{R}^{N})$. By Remark \ref{R2.1}, $I_{\alpha}*(|u|^{2_{\alpha}-2}u\psi)\in L^{\frac{2N}{N-\alpha}}(\mathbb{R}^{N})$. 
Hence,
\begin{equation}
	\int_{\mathbb{R}^{N}}\left( I_{\alpha}*|u_{n}|^{q_{n}}\right)  |u|^{2_{\alpha}-2}u\psi 
	\to \int_{\mathbb{R}^{N}}\left( I_{\alpha}*|u|^{2_{\alpha}}\right)  |u|^{2_{\alpha}-2}u\psi \label{4.35}
\end{equation}
as $n\rightarrow\infty$. It follows from $N\geq 3$ that $\frac{N}{\frac{N-2}{2}(2_{\alpha}-1)}$ 
and $\frac{N}{\frac{N-2}{2}(2_{\alpha}^{*}-1)}\in\left( \frac{2N}{N+\alpha},\infty\right) $. 
Since $q_{n}\rightarrow{2_{\alpha}}^{+}$ and $\psi\in L^{r}(\mathbb{R}^{N})$ for $r\in(1,\infty)$, 
by the Young inequality, the H\"{o}lder inequality and Lemma \ref{L2.51} with $t=2^{*}$, 
there exists a constant $C>0$ independent of $n$ such that
\begin{eqnarray}
	\left| |u_{n}|^{q_{n}-2}u_{n}\psi\right|  &\leq& C\left(|u_{n}|^{2_{\alpha}-1}|\psi|+|u_{n}|^{2_{\alpha}^{*}-1}|\psi|\right) \notag\\
	&\leq& C\left(|x|^{\frac{2-N}{2}(2_{\alpha}-1)}|\psi|+|x|^{\frac{2-N}{2}(2_{\alpha}^{*}-1)}|\psi|\right)\in L^{\frac{2N}{N+\alpha}}(\mathbb{R}^{N}). 
\end{eqnarray}
By the Hardy-Littlewood-Sobolev inequality and the Lebesgue dominated convergence theorem,
\begin{equation}
	\left|\int_{\mathbb{R}^{N}}(I_{\alpha}*|u_{n}|^{q_{n}})\,|u_{n}|^{q_{n}-2}u_{n}\psi
	-\int_{\mathbb{R}^{N}}(I_{\alpha}*|u_{n}|^{q_{n}})\,|u|^{2_{\alpha}-2}u\psi\right|=o_{n}(1).\label{4.37}
\end{equation}
Thus, in view of (\ref{4.35}) and (\ref{4.37}), for any $\psi\in C^{\infty}_{c}(\mathbb{R}^{N})$,
\begin{align*}
	0 &= \langle E^{\prime}_{p,q_{n}}(u_{n}),\psi\rangle \\
	&= \int_{\mathbb{R}^{N}}\nabla u_{n}\nabla\psi+u_{n}\psi-\lambda\int_{\mathbb{R}^{N}}\left( I_{\alpha}*|u_{n}|^{p}\right) |u_{n}|^{p-2}u_{n}\psi-\mu\int_{\mathbb{R}^{N}}\left( I_{\alpha}*|u_{n}|^{q_{n}}\right) |u_{n}|^{q_{n}-2}u_{n}\psi \\
	&\rightarrow \int_{\mathbb{R}^{N}}\nabla u\nabla\psi+u\psi-\lambda\int_{\mathbb{R}^{N}}\left( I_{\alpha}*|u|^{p}\right) |u|^{p-2}u\psi
	-\mu\int_{\mathbb{R}^{N}}\left( I_{\alpha}*|u|^{2_{\alpha}}\right) |u|^{2_{\alpha}-2}u\psi
\end{align*}
as $n\rightarrow\infty$. That is, $u$ is a solution of problem $(P)$.

We claim that $u\neq 0$. Suppose by contradiction that $u=0$. By using $P_{p,q_{n}}(u_{n})=0$, 
$\int_{\mathbb{R}^{N}}(I_{\alpha}*|u_{n}|^{p})|u_{n}|^{p}=o_{n}(1)$ and the Young inequality $(\ref{5.3})$, we get that
\begin{align}
	\int_{\mathbb{R}^{N}}|\nabla u_{n}|^{2}+\frac{N}{N-2}\int_{\mathbb{R}^{N}}|u_{n}|^{2} &=\frac{\mu(N+\alpha)}{(N-2)q_{n}}\int_{\mathbb{R}^{N}}(I_{\alpha}*|u_{n}|^{q_{n}})\,|u_{n}|^{q_{n}}+o_{n}(1) \nonumber \\
	&\leq\frac{\mu N}{N-2}\int_{\mathbb{R}^{N}}(I_{\alpha}*|u_{n}|^{2_{\alpha}})|u_{n}|^{2_{\alpha}}+o_{n}(1) \nonumber \\
	&\leq\frac{\mu N}{N-2}\left(\frac{\int_{\mathbb{R}^{N}}|u_{n}|^{2}}{S_{1}}\right)^{2_{\alpha}}+o_{n}(1), \label{5.5}
\end{align}
which implies that either $\|u_{n}\|_{H^{1}(\mathbb{R}^{N})}\to 0$ or $\limsup_{n\to\infty}\|u_{n}\|_{2}^{2}\geq\mu^{-\frac{N}{\alpha}}S_{1}^{\frac{N+\alpha}{\alpha}}$. 
If $\|u_{n}\|_{H^{1}(\mathbb{R}^{N})}\to 0$, then $(\ref{4.7})$ implies that $m_{p,q_{n}}\to 0$, 
which contradicts Lemma \ref{L4.5}. If $\limsup_{n\to\infty}\|u_{n}\|_{2}^{2}\geq\mu^{-\frac{N}{\alpha}}S_{1}^{\frac{N+\alpha}{\alpha}}$, 
by using the first equality in $(\ref{5.5})$, we obtain
\begin{eqnarray*}
	m_{p,2_{\alpha}} &\geq&\limsup_{n\to\infty}m_{p,q_{n}}\\
	& =& \limsup_{n\to\infty}\left(E_{p,q_{n}}(u_{n})-\frac{1}{N}P_{p,q_{n}}(u_{n})\right)\\
	& =& \limsup_{n\to\infty}\left(\frac{1}{N}\int_{\mathbb{R}^{N}}|\nabla u_{n}|^{2}+\frac{\mu\alpha}{2Nq_{n}}\int_{\mathbb{R}^{N}}(I_{\alpha}*|u_{n}|^{q_{n}})|u_{n}|^{q_{n}}+\frac{\lambda\alpha}{2Np}\int_{\mathbb{R}^{N}}(I_{\alpha}*|u_{n}|^{p})|u_{n}|^{p}\right) \\
	&\geq& \frac{\alpha}{2(N+\alpha)}\mu^{-\frac{N}{\alpha}}S_{1}^{\frac{N+\alpha}{\alpha}},
\end{eqnarray*}
which contradicts Lemma \ref{L4.7}. Thus $u\ne 0$. By 
Lemma \ref{L2.2}, $P_{p,2_{\alpha}}(u)=0$.

By  Fatou lemma, we have
\begin{eqnarray*}
	m_{p,2_{\alpha}} &\le&E_{p,2_{\alpha}}(u) \\
	&=& E_{p,2_{\alpha}}(u)-\frac{1}{N}P_{p,2_{\alpha}}(u)\\
	&=& \frac{1}{N}\int_{\mathbb{R}^{N}} |\nabla u|^{2}+\frac{\lambda\alpha}{2Np}\int_{\mathbb{R}^{N}}(I_{\alpha}*|u|^{p})|u|^{p}+ \frac{\mu\alpha}{2N2_{\alpha}}\int_{\mathbb{R}^{N}}(I_{\alpha}*|u|^{2_{\alpha}})|u|^{2_{\alpha}} \\
	&\le&\liminf_{n\to\infty}\left(\frac{1}{N}\int_{\mathbb{R}^{N}} |\nabla u_{n}|^{2}+\frac{\lambda\alpha}{2Np}
	\int_{\mathbb{R}^{N}}(I_{\alpha}*|u|^{p})|u|^{p}+ \frac{\mu\alpha}{2Nq_{n}}\int_{\mathbb{R}^{N}}(I_{\alpha}*|u_{n}|^{q_{n}})
	|u_{n}|^{q_{n}}\right) \\
	&=& \liminf_{n\to\infty}\left(E_{p,q_{n}}(u_{n})-\frac{1}{N}P_{p,q_{n}}(u_{n})\right)\\
	&=&\liminf_{n\to\infty}m_{p,q_{n}}\le\limsup_{n\to\infty}m_{p,q_{n}}\le m_{p,2_{\alpha}},
\end{eqnarray*}
which implies that $E_{p,2_{\alpha}}(u)=m_{p,2_{\alpha}}$. By the definition of $m_{p,2_{\alpha}}^{g}$, we have $m_{p,2_{\alpha}}^{g} \le E_{p,2_{\alpha}}(u) = m_{p,2_{\alpha}}$, which combining with Lemma \ref{L4.2} show that $m_{p,2_{\alpha}}^{g}  = m_{p,2_{\alpha}}= E_{p,2_{\alpha}}(u)$. That is, $u$ is a nonnegative  and radially nonincreasing ground state solution of problem $(P)$.
The strongly maximum
principle implies that $u$ is positive. The proof is complete.
\hfill $\Box$\\
\textbf{Proof of Theorem \ref{th1.2} (Existence result):}
Let $p_{n}\to{2_{\alpha}^{*}}^{-}$ as $n\to\infty$ and $\{u_{n}:=u_{p_{n},q}\}\subset H^{1}_{r}(\mathbb{R}^{N})$ 
be a positive and radially nonincreasing sequence which satisfies $(\ref{4.5})$. By Lemma \ref{L4.5}, $\{u_{n}\}$ is bounded in $H^{1}(\mathbb{R}^{N})$. 
Thus, there exists a nonnegative and radially nonincreasing function $u\in H^{1}_{r}(\mathbb{R}^{N})$ such that up to a subsequence, 
$u_{n}\rightharpoonup u$ in $H^{1}(\mathbb{R}^{N})$, $u_{n}\to u$ in $L^{r}(\mathbb{R}^{N})$ for 
$r\in\left( 2,2^{*}\right) $ and $u_{n}\to u$ a.e. in $\mathbb{R}^{N}$.
	
By $p_{n}\rightarrow{2_{\alpha}^{*}}^{-}$ and the H\"{o}lder inequality, we have
\begin{equation}
\{|u_{n}|^{p_{n}}\} \text{ is bounded in } L^{\frac{2N}{N+\alpha}}(\mathbb{R}^{N}),\label{5.1}
\end{equation}
$\{|u_{n}|^{p_{n}-2}u_{n}\}$ is bounded in $L^{\frac{2N}{(2_{\alpha}^{*}-1)(N+\alpha)}}(\mathbb{R}^{N})$, $\{|u_{n}|^{p_{n}-2}u_{n}\psi\}$ is bounded in $L^{\frac{2N}{N+\alpha}}(\mathbb{R}^{N})$ and $\{|u|^{2_{\alpha}^{*}-2}u\psi\}\subset L^{\frac{2N}{N+\alpha}}(\mathbb{R}^{N})$ for any $\psi\in C^{\infty}_{c}(\mathbb{R}^{N})$. Similar to the proof of Theorem \ref{th1.3}, we deduce that $u$ is a solution of problem $(P)$.

We claim that $u\ne 0$. Suppose by contradiction that $u= 0$. By using $P_{p_{n},q}(u_{n})=0$, 
$\int_{\mathbb{R}^{N}}(I_{\alpha}*|u_{n}|^{q})|u_{n}|^{q}=o_{n}(1)$ and the Young inequality
\begin{equation}
|u_{n}|^{p_{n}}\leq\frac{2_{\alpha}^{*}-p_{n}}{2_{\alpha}^{*}-2_{\alpha}}|u_{n}|^{2_{\alpha}}
+\frac{p_{n}-2_{\alpha}}{2_{\alpha}^{*}-2_{\alpha}}|u_{n}|^{2_{\alpha}^{*}}, \label{5.3}
\end{equation}
we get that
\begin{align}
\int_{\mathbb{R}^{N}}|\nabla u_{n}|^{2}+\frac{N}{N-2}\int_{\mathbb{R}^{N}}|u_{n}|^{2} 
&=\frac{\lambda(N+\alpha)}{(N-2)p_{n}}\int_{\mathbb{R}^{N}}\left( I_{\alpha}*|u_{n}|^{p_{n}}\right) |u_{n}|^{p_{n}}+o_{n}(1) \nonumber \\
&\leq\lambda\int_{\mathbb{R}^{N}}\left( I_{\alpha}*|u_{n}|^{2_{\alpha}^{*}}\right) |u_{n}|^{2_{\alpha}^{*}}+o_{n}(1) \nonumber \\
&\leq\lambda\left(\frac{\int_{\mathbb{R}^{N}}|\nabla u_{n}|^{2}}{S_{\alpha}}\right)^{2_{\alpha}^{*}}+o_{n}(1), 
\end{align}
which implies that either $\|u_{n}\|_{H^{1}(\mathbb{R}^{N})}\to 0$ or $\limsup_{n\to\infty}\|\nabla u_{n}\|_{2}^{2}\geq\lambda^{-\frac{N-2}{2+\alpha}}S_{\alpha}^{\frac{N+\alpha}{2+\alpha}}$.
If $\|u_{n}\|_{H^{1}(\mathbb{R}^{N})}\to 0$, then $(\ref{4.7})$ implies that $m_{p_{n},q}\to 0$, 
which contradicts Lemma \ref{L4.5}. If $\limsup_{n\to\infty}\|\nabla u_{n}\|_{2}^{2}\geq\lambda^{-\frac{N-2}{2+\alpha}}
S_{\alpha}^{\frac{N+\alpha}{2+\alpha}}$, then
\begin{eqnarray}
m_{2_{\alpha}^{*},q} &\geq&\limsup_{n\to\infty}m_{p_{n},q} \notag\\
&=& \limsup_{n\to\infty}\left(E_{p_{n},q}(u_{n})-\frac{1}{N}P_{p_{n},q}(u_{n})\right) \notag\\
&=& \limsup_{n\to\infty}\left(\frac{1}{N}\int_{\mathbb{R}^{N}} |\nabla u_{n}|^{2}+ \frac{\lambda\alpha}{2Np_{n}}\int_{\mathbb{R}^{N}}(I_{\alpha}*|u_{n}|^{p_{n}})|u_{n}|^{p_{n}}+\frac{\mu\alpha}{2Nq}\int_{\mathbb{R}^{N}}(I_{\alpha}*|u_{n}|^{q})|u_{n}|^{q}\right) \notag\\
&\geq&\limsup_{n\to\infty}\left(\frac{1}{N}\int_{\mathbb{R}^{N}} |\nabla u_{n}|^{2}+ \frac{(N-2)\alpha}{2N(N+\alpha)}
\int_{\mathbb{R}^{N}}|\nabla u_{n}|^{2}\right) \notag\\
&\geq& \frac{2+\alpha}{2(N+\alpha)}\lambda^{-\frac{N-2}{2+\alpha}}S_{\alpha}^{\frac{N+\alpha}{2+\alpha}},\label{4.4.1}
\end{eqnarray}
which contradicts Lemma \ref{L4.6}. Thus $u\neq 0$. 

By Lemma \ref{L2.2}, $P_{2_{\alpha}^{*},q}(u)=0$. 
 Similar to the proof of Theorem \ref{th1.3}, we can prove that $u$ is a positive and radially nonincreasing ground state solution of problem $(P)$. 
The proof is complete.
 \hfill $\Box$\\
\textbf{Proof of Theorem \ref{th1.4}:}
Let $a_{n}\to 0^{+}$ as $n\to\infty$ and $\{u_{n}:=u_{2_{\alpha}^{*}-a_{n},2_{\alpha}+a_{n}}\}\subset H^{1}_{r}(\mathbb{R}^{N})$ 
be a positive and radially nonincreasing sequence which satisfies $(\ref{4.5})$. Lemma \ref{L4.5} shows that $\{u_{n}\}$ is bounded in 
$H^{1}(\mathbb{R}^{N})$. Thus, there exists a nonnegative and radially nonincreasing function $u\in H^{1}_{r}(\mathbb{R}^{N})$ 
such that up to a subsequence, $u_{n}\rightharpoonup u$ in $H^{1}(\mathbb{R}^{N})$, $u_{n}\to u$ in $L^{r}(\mathbb{R}^{N})$ 
for $r\in\left( 2,2^{*}\right) $ and $u_{n}\to u$ a.e. in $\mathbb{R}^{N}$. 
Similar to the proof of Theorem \ref{th1.2} and \ref{th1.3}, we deduce that $u$ is a solution of problem $(P)$.
 		
We claim that $u\ne 0$. Suppose by contradiction that $u= 0$. By using $P_{2_{\alpha}^{*}-a_{n},2_{\alpha}+a_{n}}(u_{n})=0$ 
and the Young inequality $(\ref{5.3})$, we get that
\begin{align}
&\frac{N-2}{2}\int_{\mathbb{R}^{N}}|\nabla u_{n}|^{2}+\frac{N}{2}\int_{\mathbb{R}^{N}}|u_{n}|^{2} \nonumber \\
&=\frac{\mu(N+\alpha)}{2(2_{\alpha}+a_{n})}\int_{\mathbb{R}^{N}}\big{(}I_{\alpha}*|u_{n}|^{2_{\alpha}+a_{n}}\big{)}
\:|u_{n}|^{2_{\alpha}+a_{n}}+\frac{\lambda(N+\alpha)}{2(2_{\alpha}^{*}-a_{n})}\int_{\mathbb{R}^{N}}
\big{(}I_{\alpha}*|u_{n}|^{2_{\alpha}^{*}-a_{n}}\big{)}\:|u_{n}|^{2_{\alpha}^{*}-a_{n}} \nonumber \\
&\leq\frac{\mu(N+\alpha)}{22_{\alpha}}\int_{\mathbb{R}^{N}}(I_{\alpha}*|u_{n}|^{2_{\alpha}})|u_{n}|^{2_{\alpha}}
+\frac{\lambda(N+\alpha)}{22_{\alpha}^{*}}\int_{\mathbb{R}^{N}}(I_{\alpha}*|u_{n}|^{2_{\alpha}^{*}})|u_{n}|^{2_{\alpha}^{*}}+o_{n}(1) \nonumber \\
&\leq\frac{\mu(N+\alpha)}{22_{\alpha}}\left(\frac{\int_{\mathbb{R}^{N}}|u_{n}|^{2}}{S_{1}}\right)^{2_{\alpha}}
+\frac{\lambda(N+\alpha)}{22_{\alpha}^{*}}\left(\frac{\int_{\mathbb{R}^{N}}|\nabla u_{n}|^{2}}{S_{\alpha}}\right)^{2_{\alpha}^{*}}+o_{n}(1), 
\end{align}
which implies that either $\|u_{n}\|_{H^{1}(\mathbb{R}^{N})}\to 0$  or $\limsup_{n\to\infty}\|u_{n}\|_{2}^{2}
\geq\mu^{-\frac{N}{\alpha}}S_{1}^{\frac{N+\alpha}{\alpha}}$ or $\limsup_{n\to\infty}\|\nabla u_{n}\|_{2}^{2}\geq\lambda^{-\frac{N-2}{2+\alpha}}S_{\alpha}^{\frac{N+\alpha}{2+\alpha}}$. If $\|u_{n}\|_{H^{1}(\mathbb{R}^{N})}\to 0$, 
then  $(\ref{4.7})$ implies that $m_{2_{\alpha}^{*}-a_{n},2_{\alpha}+a_{n}}\to 0$, which contradicts Lemma \ref{L4.5}. 
If $\limsup_{n\to\infty}\|\nabla u_{n}\|_{2}^{2}\geq\lambda^{-\frac{N-2}{2+\alpha}}S_{\alpha}^{\frac{N+\alpha}{2+\alpha}}$, 
then similar to $(\ref{4.4.1})$,
\begin{align*}
m_{2_{\alpha}^{*},2_{\alpha}} 
&\geq \limsup_{n\to\infty} m_{2_{\alpha}^{*}-a_{n},2_{\alpha}+a_{n}} \\
&= \limsup_{n\to\infty} \left( E_{2_{\alpha}^{*}-a_{n},2_{\alpha}+a_{n}}(u_{n}) - \frac{1}{N} P_{2_{\alpha}^{*}
-a_{n},2_{\alpha}+a_{n}}(u_{n}) \right) \\
&= \limsup_{n\to\infty} \Biggl( \frac{1}{N} \int_{\mathbb{R}^{N}} |\nabla u_{n}|^{2} 
+ \frac{\mu\alpha}{2N(2_{\alpha}+a_{n})} \int_{\mathbb{R}^{N}} (I_{\alpha}*|u_{n}|^{2_{\alpha}+a_{n}}) |u_{n}|^{2_{\alpha}+a_{n}} \\
&\quad + \frac{\lambda\alpha}{2N(2_{\alpha}^{*}-a_{n})} \int_{\mathbb{R}^{N}} (I_{\alpha}*|u_{n}|^{2_{\alpha}^{*}-a_{n}}) 
|u_{n}|^{2_{\alpha}^{*}-a_{n}} \Biggr) \\
&\geq \frac{2+\alpha}{2(N+\alpha)} \lambda^{-\frac{N-2}{2+\alpha}} S_{\alpha}^{\frac{N+\alpha}{2+\alpha}},
\end{align*}
which contradicts Lemma \ref{L4.8}. 
If $\limsup_{n\to\infty}\|u_{n}\|^{2}_{2}\geq\mu^{-\frac{N}{\alpha}}S^{\frac{N+\alpha}{\alpha}}_{1}$, 
by using $P_{2_{\alpha}^{*}-a_{n},2_{\alpha}+a_{n}}(u_{n})=0$ and $\langle E^{\prime}_{2_{\alpha}^{*}-a_{n},2_{\alpha}+a_{n}}(u_{n}),u_{n}\rangle=0$, 
we obtain that
\begin{eqnarray*}
&&\frac{\mu\alpha}{2N(2_{\alpha}+a_{n})}\int_{\mathbb{R}^{N}}(I_{\alpha}*|u_{n}|^{2_{\alpha}+a_{n}})|u_{n}|^{2_{\alpha}+a_{n}}\\
&=& \frac{\frac{\mu\alpha}{2N(2_{\alpha}+a_{n})}\left(\frac{N}{2}-\frac{N+\alpha}{2\left( 2_{\alpha}^{*}-a_{n}\right) }\right)}{\frac{\mu(N+\alpha)}{2(2_{\alpha}+a_{n})}-
\frac{ \mu\left( N+\alpha\right) }{2\left( 2_{\alpha}^{*}-a_{n}\right) }}\int_{\mathbb{R}^{N}}|u_{n}|^{2}
+
\frac{\frac{\mu\alpha}{2N(2_{\alpha}+a_{n})}\left(\frac{N-2}{2}
-\frac{N+\alpha}{2\left( 2_{\alpha}^{*}-a_{n}\right) }\right)}{\frac{\mu(N+\alpha)}{2(2_{\alpha}+a_{n})}
-\frac{\mu \left( N+\alpha\right) }{2\left( 2_{\alpha}^{*}-a_{n}\right) }}\int_{\mathbb{R}^{N}}|\nabla u_{n}|^{2}
\end{eqnarray*}
and then
\begin{eqnarray*}
m_{2_{\alpha}^{*},2_{\alpha}} &\geq&\limsup_{n\to\infty}\left(\frac{1}{N}\int_{\mathbb{R}^{N}}|\nabla u_{n}|^{2}+\frac{\mu\alpha}{2N(2_{\alpha}+a_{n})}\int_{\mathbb{R}^{N}}(I_{\alpha}*|u_{n}|^{2_{\alpha}+a_{n}})|u_{n}|^{2_{\alpha}+a_{n}}\right)\\ 
&\geq& \limsup_{n\to\infty}\left(\frac{\frac{\mu\alpha}{2N(2_{\alpha}+a_{n})}\left(\frac{N}{2}
-\frac{N+\alpha}{2\left( 2_{\alpha}^{*}-a_{n}\right) }\right)}{\frac{\mu(N+\alpha)}{2(2_{\alpha}+a_{n})}-\frac{\mu\left(  N+\alpha\right) }{2\left( 2_{\alpha}^{*}-a_{n}\right) }}
\int_{\mathbb{R}^{N}}|u_{n}|^{2}\right) \\
&\geq& \frac{\alpha}{2(N+\alpha)}\mu^{-\frac{N}{\alpha}}S^{\frac{N+\alpha}{\alpha}}_{1},
\end{eqnarray*}
which contradicts Lemma \ref{L4.8}. Thus $u\ne 0$. 

By Lemma \ref{L2.2}, $P_{2_{\alpha}^{*},2_{\alpha}}(u)=0$.
Analogous to the argument used in Theorem \ref{th1.3} and \ref{th1.2}, we deduce that $u$ is a positive and radially nonincreasing ground state solution of problem $(P)$. 
The proof is complete.
 \hfill $\Box$
 
\section{Proof of Theorems \ref{th1.3}-\ref{th1.2}: Nonexistence Results}
~~~~Without loss of generality, we let $\lambda=1$ when $p=2_{\alpha}^{*}$ and $\mu=1$ when $q=2_{\alpha}$ in problem $(P)$.
For convenience, we redefine the energy functionals as follow 
\begin{equation*}
	J_{\lambda}(u) :=E_{p,2_{\alpha}}= \frac{1}{2} \int_{\mathbb{R}^{N}} \left( |\nabla u|^{2} + |u|^{2} \right)- \frac{\lambda}{2p} \int_{\mathbb{R}^{N}} (I_{\alpha} * |u|^{p}) |u|^{p} - \frac{1}{22_{\alpha}} 
	\int_{\mathbb{R}^{N}} (I_{\alpha} * |u|^{2_{\alpha}}) |u|^{2_{\alpha}} ,
\end{equation*}
and
\begin{equation*}
	J_{\mu}(u) :=E_{2_{\alpha}^{*},q}= \frac{1}{2} \int_{\mathbb{R}^{N}} \left( |\nabla u|^{2} + |u|^{2} \right)- \frac{\mu}{2q} 
	\int_{\mathbb{R}^{N}} (I_{\alpha} * |u|^{q}) |u|^{q}- \frac{1}{22_{\alpha}^{*}} \int_{\mathbb{R}^{N}} (I_{\alpha} * |u|^{2_{\alpha}^{*}}) |u|^{2_{\alpha}^{*}}  ,
\end{equation*}
Similarly, we redefine the energy of the ground states
\begin{equation*}
	c_{\lambda}:=\inf\{J_{\lambda}(v):v\in H^{1}(\mathbb{R}^{N})\setminus\{0\}\text{ and }J_{\lambda}^{\prime}(v)=0\}.
\end{equation*}
and
\begin{equation*}
	c_{\mu}:=\inf\{J_{\mu}(v):v\in H^{1}(\mathbb{R}^{N})\setminus\{0\}\text{ and }J_{\mu}^{\prime}(v)=0\}.
\end{equation*}
By the existence proofs of Theorems \ref{th1.3}-\ref{th1.2} and Lemma \ref{L4.1}, we  have the following min-max description
\begin{equation}
	c_{\lambda}= \inf_{u \in H^{1}(\mathbb{R}^{N}) \setminus \{0\}} \sup_{\tau \geq 0} J_{\lambda}(u_{\tau}) ~\text{and}~c_{\mu}= \inf_{u \in H^{1}(\mathbb{R}^{N}) \setminus \{0\}} \sup_{\tau \geq 0} J_{\mu}(u_{\tau}). \label{5.05}
\end{equation}

Let $u_{\lambda,\mu}$ be the ground state for problem $(P)$, then we have the following lemma.
\begin{lemma}
\label{L6.1}
Assume that $N\ge3$, $\alpha\in(0,N)$,  $q=2_{\alpha}< p<2_{\alpha}^{*}$ or $2_{\alpha}< q<p=2_{\alpha}^{*}$, then the families of solutions ${\{u_{1,\mu}\}}_{\mu>0}$  and ${\{u_{\lambda,1}\}}_{\lambda>0}$  are bounded in $H^{1}(\mathbb{R}^{N})$.
\end{lemma}
\begin{proof}
 For $\mu>\mu_{0}$, where $\mu_{0}$ is given in Lemma \ref{L4.6}, then it follows from $ p >q>1 $ and Lemma \ref{L4.6} that
\begin{eqnarray}
\frac{2+\alpha}{2(N+\alpha)}S_{\alpha}^{\frac{N+\alpha}{2+\alpha}}>c_{\mu} &=& J_{\mu}(u_{1,\mu}) - \frac{1}{2q}J'_{\mu}(u_{1,\mu})u_{1,\mu}\notag\\
&=& \left( \frac{1}{2} - \frac{1}{2p} \right) \int_{\mathbb{R}^N} \left( |\nabla u_{1,\mu}|^2 + |u_{1,\mu}|^2 \right) \notag\\
&\quad&+ \left( \frac{1}{2q} - \frac{1}{2p} \right) \mu \int_{\mathbb{R}^{N}} (I_{\alpha} * |u_{1,\mu}|^{q}) |u_{1,\mu}|^{q}\notag\\
&\geq& \left( \frac{1}{2} - \frac{1}{2p} \right) \int_{\mathbb{R}^N}\left(  |\nabla u_{1,\mu}|^2 + |u_{1,\mu}|^2\right).\label{5.02}
\end{eqnarray}

For $\mu\le\mu_{0}$, let $U$ be the ground state for problem $(P)$ with $\mu=\mu_{2}>\mu_{0}$, then it follows from (\ref{5.05}) that
\begin{eqnarray}
c_{\mu}&\le& \sup_{\tau\geq 0}J_{\mu}(u)(U_{\tau}) = J_{\mu}(u)(U_{\tau_{0}})\notag\\
&\le& \sup_{\tau\geq 0}J_{\mu_{2}}(U_{\tau}) +  \frac{\mu_{2}-\mu}{2q}\tau_{0}^{N+\alpha} \int_{\mathbb{R}^{N}} (I_{\alpha} * |U|^{q}) |U|^{q}\notag\\
&=&c_{\mu_{2}}+\frac{\mu_{2}-\mu}{2q}\tau_{0}^{N+\alpha} \int_{\mathbb{R}^{N}} (I_{\alpha} * |U|^{q}) |U|^{q} \label{5.01},
\end{eqnarray}
where $\tau_{0}$ satisfies
\begin{align*}
	& \frac{N-2}{2}\tau_{0}^{N-3}\int_{\mathbb{R}^{N}}|\nabla U|^{2}+
	\frac{N}{2}\tau_{0}^{N-1}\int_{\mathbb{R}^{N}}|U|^{2} \\
	&= \frac{\mu(N+\alpha)}{2q}\tau_{0}^{N+\alpha-1}\int_{\mathbb{R}^{N}}(I_{\alpha}*|U|^{q})|U|^{q}
	+\frac{N+\alpha}{2p}\tau_{0}^{N+\alpha-1}\int_{\mathbb{R}^{N}}(I_{\alpha}*|U|^{p})|U|^{p}.
\end{align*}
If $\tau_{0}\ge1$, then
\begin{align*}
	& \frac{N-2}{2}\int_{\mathbb{R}^{N}}|\nabla U|^{2}+
	\frac{N}{2}\int_{\mathbb{R}^{N}}|U|^{2} \\
	&\ge\tau^{\alpha}\left(  \frac{\mu(N+\alpha)}{2q}\int_{\mathbb{R}^{N}}(I_{\alpha}*|U|^{q})|U|^{q}
	+\frac{N+\alpha}{2p}\int_{\mathbb{R}^{N}}(I_{\alpha}*|U|^{p})|U|^{p}\right) .
\end{align*}
Hence 
\begin{equation*}
	\tau_{0}\le\left( \frac{\frac{N-2}{2}\int_{\mathbb{R}^{N}}|\nabla U|^{2}+
		\frac{N}{2}\int_{\mathbb{R}^{N}}|U|^{2}}{\frac{\mu(N+\alpha)}{2q}\int_{\mathbb{R}^{N}}(I_{\alpha}*|U|^{q})|U|^{q}
		+\frac{N+\alpha}{2p}\int_{\mathbb{R}^{N}}(I_{\alpha}*|U|^{p})|U|^{p}}\right) ^{\frac{1}{\alpha}},
\end{equation*}
which implies that $\tau_{0}$ is bounded. By (\ref{5.01}), we have $c_{\mu}<\infty$, which together (\ref{5.02}) shows that $\{u_{1,\mu}\}$ is bounded in $H^{1}(\mathbb{R}^{N})$.

Arguing as above, we show that $\{u_{\lambda,1}\}$ is bounded in $H^{1}(\mathbb{R}^{N})$.
 The proof is completed.
\end{proof}\\

It is easy to see that under the rescaling
\begin{equation}
w(x) = \mu^{\frac{(\alpha+2)(N-2)}{2[(2q+q\alpha-2)(N-2)-(N+\alpha)\alpha]}} u(\mu^{\frac{\alpha+2}{(2q+q\alpha-2)(N-2)-(N+\alpha)\alpha}} x),\label{6.4}
\end{equation}
the equation $(P)$ with $\lambda=1$ is reduced to
\begin{equation*}
-\Delta w + \mu^{\sigma} w = \mu^{\sigma} (I_{\alpha} * |w|^{q})|w|^{q-2} w + (I_{\alpha} * |w|^{2^{*}_{\alpha}})|w|^{2^{*}_{\alpha}-2} w, \tag{$\bar{Q}_{\mu}$}
\end{equation*}
where $\sigma := \frac{2(\alpha+2)}{(2q+q\alpha-2)(N-2)-(N+\alpha)\alpha} > 1$.
The associated energy functional is defined by
\begin{equation*}
I_{\mu}(w) := \frac{1}{2} \int_{\mathbb{R}^{N}} \left( |\nabla w|^{2} + \mu^{\sigma} |w|^{2}\right)  - \frac{1}{2q} \mu^{\sigma} \int_{\mathbb{R}^{N}} (I_{\alpha} * |w|^{q})|w|^{q} - \frac{1}{22^{*}_{\alpha}} \int_{\mathbb{R}^{N}} (I_{\alpha} * |w|^{2^{*}_{\alpha}})|w|^{2^{*}_{\alpha}}.
\end{equation*}
Moreover, direct computations establish the following relations.
\begin{lemma}
\label{L6.3}
Let $u \in H^{1}(\mathbb{R}^{N})$ and $w$ be the rescaling of $u$ defined in $(\ref{6.4})$. Then\\
$(1)$ $\|\nabla w\|_{2} = \|\nabla u\|_{2}$, $ \int_{\mathbb{R}^{N}} (I_{\alpha} * |w|^{2^{*}_{\alpha}})|w|^{2^{*}_{\alpha}} = \int_{\mathbb{R}^{N}} (I_{\alpha} * |u|^{2^{*}_{\alpha}})|u|^{2^{*}_{\alpha}}$,\\
$(2)$ $\mu^{\sigma} \|w\|_{2}^{2} = \|u\|_{2}^{2}$, $\mu^{\sigma} \int_{\mathbb{R}^{N}} (I_{\alpha} * |w|^{q})|w|^{q} = \mu\int_{\mathbb{R}^{N}} (I_{\alpha} * |u|^{q})|u|^{q}$,\\
$(3)$ $I_{\mu}(w) = J_{\mu}(u)$.
\end{lemma}

We define the Nehari manifolds as follows
\begin{equation*}	\mathcal{N}_{\mu} = \left\{ w \in H^{1}(\mathbb{R}^{N}) \setminus \{0\} \middle| \int_{\mathbb{R}^{N}} |\nabla w|^{2} + \mu^{\sigma} \int_{\mathbb{R}^{N}} |w|^{2} = \mu^{\sigma} \int_{\mathbb{R}^{N}} (I_{\alpha} * |w|^{q})|w|^{q} + \int_{\mathbb{R}^{N}} (I_{\alpha} * |w|^{2^{*}_{\alpha}})|w|^{2^{*}_{\alpha}} \right\}
\end{equation*}
and
\begin{equation*}
\mathcal{N}_{0} = \left\{ w \in D^{1,2}(\mathbb{R}^{N}) \setminus \{0\} \middle| \int_{\mathbb{R}^{N}} |\nabla w|^{2} = \int_{\mathbb{R}^{N}} (I_{\alpha} * |w|^{2^{*}_{\alpha}})|w|^{2^{*}_{\alpha}} \right\}.
\end{equation*}
 
Define the Poho\v{z}aev manifold as follows
\begin{equation*}
\mathcal{\bar{P}}_{\mu} := \{w \in H^{1}(\mathbb{R}^{N}) \setminus \{0\} \mid \bar{P}_{\mu}(w) = 0\},
\end{equation*}
where
\begin{eqnarray*}
\bar{P}_{\mu}(w) &:=& \frac{N-2}{2} \int_{\mathbb{R}^{N}} |\nabla w|^{2} + \frac{N}{2} \mu^{\sigma} \int_{\mathbb{R}^{N}} |w|^{2} \\
\quad&&- \frac{N+\alpha}{2q} \mu^{\sigma} \int_{\mathbb{R}^{N}} (I_{\alpha} * |w|^{q}) |w|^{q} - \frac{N-2}{2} \int_{\mathbb{R}^{N}} (I_{\alpha} * |w|^{2^{*}_{\alpha}}) |w|^{2^{*}_{\alpha}}.
\end{eqnarray*}
Then by Lemmas \ref{L2.2} and \ref{L6.3}, $w \in \mathcal{\bar{P}}_{\mu}$ provided that $u\in H^{1}(\mathbb{R}^{N})$ is a solution of problem ($P$). 
 
 In what follows, let $w_{\mu}$  be a ground state for problem $(\bar{Q}_{\mu})$.
\begin{lemma}
\label{L6.4}
Assume $N\ge3$ and $q \in \left( 1+ \frac{\alpha}{N-2}, 2_{\alpha}^{*}\right) $, then the families of solutions ${\{w_{\mu}\}}_{\mu>0}$ is bounded in $H^{1}(\mathbb{R}^{N})$.
\end{lemma}

\begin{proof}
It follows from Lemmas \ref{L6.1} and \ref{L6.3} that $\|\nabla w_{\mu}\|_{2} = \|\nabla u_{\mu}\|_{2} \leq \|u_{\mu}\|_{H^{1}(\mathbb{R}^{N})}$, which shows that $\{w_{\mu}\}$ is bounded in $D^{1,2}(\mathbb{R}^{N})$. Therefore, it suffices to show that $\{w_{\mu}\}$ is also bounded in $L^{2}(\mathbb{R}^{N})$. By the Nehari and Poho\v{z}aev identities, it is easy to show 
\begin{equation}
\|w_{\mu}\|_{2}^{2} = \frac{(N+\alpha) - q(N-2)}{2q} \int_{\mathbb{R}^{N}} (I_{\alpha} * |w_{\mu}|^{q}) |w_{\mu}|^{q}.\label{6.3}
\end{equation}
By $(\ref{2.03})$ and $(\ref{6.3})$, we obtain
\begin{equation*}
\|w_{\mu}\|_{2}^{2 - \frac{2(2^{*}-\tilde{q})}{2^{*}-2} \cdot \frac{N+\alpha}{N}} \leq C \frac{(N+\alpha) - q(N-2)}{2q} \left( \frac{1}{S} \int_{\mathbb{R}^{N}} |\nabla w_{\mu}|^{2} \right)^{\frac{2^{*}(\tilde{q}-2)}{2(2^{*}-2)} \cdot \frac{N+\alpha}{N}}.
\end{equation*}
Since $q > 1 + \frac{\alpha}{N-2}$ implies that $2 - \frac{2(2^{*}-\tilde{q})}{2^{*}-2} \cdot \frac{N+\alpha}{N} > 0$, it follows from the boundedness of $\|\nabla w_{\mu}\|_{2}$ that $w_{\mu}$ is bounded in $L^{2}(\mathbb{R}^{N})$. The proof is complete.
\end{proof}
 
\begin{lemma}
\label{L6.6}
Let $N = 3~\text{or}~4$ and $q \in \left( 1+ \frac{\alpha}{N-2}, 2_{\alpha}^{*}\right)$, then there exists $\xi_{\mu} \in (0, +\infty)$ such that
\begin{equation}
w_{\mu} - \xi_{\mu}^{-\frac{N-2}{2}} W_{1}(\xi_{\mu}^{-1}x) \to 0 \label{5.12}
\end{equation}
as $\mu \to 0$ in $D^{1,2}(\mathbb{R}^{N})$, where $\xi_{\mu} \to 0$ as $\mu \to 0$ and
 $W_{1}$ is defined in $(\ref{1.18})$. In the higher dimension cases $N\ge5$ and \( \alpha > N - 4 \),  $w_{\mu} - \epsilon_{0}^{-\frac{N-2}{2}} W_{1}(\epsilon_{0}^{-1}x) \to 0$ as $\mu \to 0$ in $H^{1}(\mathbb{R}^{N})$, where
 \begin{equation*}
 \epsilon_{0}:= \left( \frac{\left[ (N+\alpha) - q(N-2)\right]\int_{\mathbb{R}^{N}} (I_{\alpha} * | W_{1}|^{q}) | W_{1}|^{q} }{2q\| W_{1}\|_{2}^{2}}\right)^{\frac{1}{2+(N-2)q-(N+\alpha)}} 
 \end{equation*}

\end{lemma}

\begin{proof}
Note that $w_{\mu}$ is a positive radially symmetric function, and by Lemma \ref{L6.4}, $\{w_{\mu}\}_{\mu>0}$ is bounded in $H^{1}(\mathbb{R}^{N})$. Then there exists $w_{0} \in H^{1}(\mathbb{R}^{N})$ verifying $-\Delta w =  (I_{\alpha} * |w|^{2^{*}_{\alpha}})|w|^{2^{*}_{\alpha}-2} w$ such that
\begin{eqnarray}
&&w_{\mu}\rightharpoonup w_{0} \quad \text{in } H^{1}(\mathbb{R}^{N}), \\
&&w_{\mu} \to w_{0} \quad \text{in } L^{r}(\mathbb{R}^{N}) \quad \text{for any } r \in (2, 2^{*}), \\
&&w_{\mu} \to w_{0} \quad a.e.  \text{ on } \mathbb{R}^{N}. 
\end{eqnarray}
Observe that
\begin{equation*}
I_{0}(w_{\mu}) = I_{\mu}(w_{\mu}) + \frac{\mu^{\sigma}}{2q} \int_{\mathbb{R}^{N}} (I_{\alpha} * |w_{\mu}|^{q})|w_{\mu}|^{q} - \frac{\mu^{\sigma}}{2} \int_{\mathbb{R}^{N}} |w_{\mu}|^{2} = c_{\mu} + o(1) = c_{0} + o(1),
\end{equation*}
and
\begin{equation*}
I_{0}'(w_{\mu}) w = I_{\mu}'(w_{\mu}) w + \mu^{\sigma} \int_{\mathbb{R}^{N}} (I_{\alpha} * |w_{\mu}|^{q})|w_{\mu}|^{q-2} w_{\mu} w - \mu^{\sigma} \int_{\mathbb{R}^{N}} w_{\mu} w = o(1).
\end{equation*}
Therefore, $\{w_{\mu}\}$ is a $PS$ sequence of $I_{0}$.
	
By Lemma \ref{L2.41}, it is standard \cite[Theorem $5.1$]{Tint} to show that there exist $\zeta_{\mu}^{(j)} \in (0, +\infty)$ satisfying $\zeta_{\mu}^{(j)} \to 0$ as $\mu \to 0$, $w^{(j)} \in D^{1,2}(\mathbb{R}^{N})$ with $j = 1, 2, \cdots, k$ such that
\begin{equation}
w_{\mu} = w_{0} + \sum_{j=1}^{k} (\zeta_{\mu}^{(j)})^{-\frac{N-2}{2}} w^{(j)} ((\zeta_{\mu}^{(j)})^{-1}x) + \overline{w}_{\mu}, 
\end{equation}
where $k$ is a non-negative integer, $\overline{w}_{\mu} \to 0$ in $L^{2^{*}}(\mathbb{R}^{N})$ and $w^{(j)}$ are nontrivial solutions of the limit equation $-\Delta w =  (I_{\alpha} * |w|^{2^{*}_{\alpha}})|w|^{2^{*}_{\alpha}-2} w$. Moreover, we have
\begin{align}
\limsup_{\mu \to 0} \|w_{\mu}\|_{D^{1,2}(\mathbb{R}^{N})}^{2} &\geq \|w_{0}\|_{D^{1,2}(\mathbb{R}^{N})}^{2} + \sum_{j=1}^{k} \|w^{(j)}\|_{D^{1,2}(\mathbb{R}^{N})}^{2},  \\
\gamma_{0}:= \inf_{w \in \mathcal{N}_{0}} I_{0}(w) &= I_{0}(w_{0}) + \sum_{j=1}^{k} I_{0}(w^{(j)}). 
\end{align}	
Moreover, $I_{0}(w_{0}) \geq 0$ and $I_{0}(w^{(j)}) \geq m_{0}$ for all $j = 1, 2, \cdots, k$.

If $N=3,4$, then $w_{0}\notin L^{2} (\mathbb{R}^{N})$ provided $w_{0}\ne0$. By Fatou lemma, we have $\|w_{0}\|_{2}^{2} \leq \liminf_{\mu \to 0} \|w_{\mu}\|_{2}^{2} < \infty$, therefore, $w_{0} = 0$ and hence $k = 1$. Thus, we obtain $I_{0}(w^{(1)}) = m_{0}$ and hence $w^{(1)} = W_{\epsilon}$ for some $\epsilon\in (0, +\infty)$. Therefore, we conclude that
\begin{equation*}
w_{\mu} - \xi_{\mu}^{-\frac{N-2}{2}} W_{1}(\xi_{\mu}^{-1}x) \to 0 \quad \text{in } L^{2^{*}}(\mathbb{R}^{N})
\end{equation*}
 as $\mu \to 0$, where $\xi_{\mu} := \epsilon \zeta_{\mu}^{(1)} \in (0, +\infty)$ satisfying $\xi_{\mu} \to 0$ as $\mu \to 0$. Since
\begin{equation*}
I_{0}'(w_{\mu} - \xi_{\mu}^{-\frac{N-2}{2}} W_{1}(\xi_{\mu}^{-1}x)) = I_{0}'(w_{\mu}) - I_{0}'(W_{1}) + o(1) = o(1)
\end{equation*}
as $\mu \to 0$, it follows that $w_{\mu} - \xi_{\mu}^{-\frac{N-2}{2}} W_{1}(\xi_{\mu}^{-1}x) \to 0$ in $D^{1,2}(\mathbb{R}^{N})$.

If $N\ge5$ and \( \alpha > N - 4 \), similar to the argument of \cite[Lemma $5.6$]{Ma4}, we have $\|w_{\mu}\|_{q}\sim 1 $ as $ \mu \to 0 $, from which we have \( w_{0} \neq 0 \) and hence \( I_{0}(w_{0}) = m_{0} \) and \( k = 0 \)
. Thus  
\( w_{\mu} \to w_{0} \) in \( L^{2^{*}} (\mathbb{R}^{N}) \). Since \( I'_{0}(w_{\mu}) \to 0 \), it follows that \( w_{\mu} \to w_{0} \) in \( D^{1,2} (\mathbb{R}^{N}) \).

Since 
\( w_{\mu}(x) \) is radially decreasing, for every \( x \in \mathbb{R}^{N} \setminus \{0\} \)
, we have
\[
w_{
	\lambda}^{2}(x) \leq \frac{1}{|B_{|x|}|} \int_{B_{|x|}} |w_{\mu}|^{2} \leq \frac{1}{|x|^{N}} \int_{\mathbb{R}^{N}} |w_{\mu}|^{2} \leq \frac
{C}{|x|^{N}},
\]
then
\begin{equation}
	w_{
		\mu}(x) \leq C|x|^{-\frac{N}{2}}, \quad |x| \geq
	1.\label{5.19}
\end{equation}
Since
\( \alpha > N - 4 \), then we have \( 2_{\alpha}^{*} > 2 \)
and hence
\[
|w_{
	\mu}|^{2_{\alpha}^{*}} |x|^{N} \leq  C|x|^{-\frac{N}{2}(2_{\alpha}^{*}-2)} \to 0, \quad \text{as } |x| \to +\infty
.
\]
By virtue of \cite[Lemma $3.10$]{Ma4}, we obtain
\[
(I_{
	\alpha} * |w_{\mu}|^{2_{\alpha}^{*}})(x) \leq C|x|^{-N+\alpha}, \quad |x| \geq
1,
\]
and then
\begin{equation}
	(I_{
		\alpha} * |w_{\mu}|^{2_{\alpha}^{*}})(x)|w_{\mu}|^{2_{\alpha}^{*}-2}(x) \leq C|x|^{-\frac{N^{2}-N\alpha+4\alpha}{2(N-2)}}, \quad |x| \geq \tilde
	{R}.
\end{equation}
Since
\[
\left( -\Delta - C |x|^{-\frac{N^{2} - N\alpha + 4\alpha}{2(N-2)}} \right) w_{\mu} \leq \left( -\Delta + \mu^{\sigma} - (I_{\alpha} * |w_{\mu}|^{2_{\alpha}^{*}}) w_{\mu}^{2_{\alpha}^{*}-2} - \mu^{\sigma} (I_{\alpha} * |w_{\mu}|^{q}) w_{\mu}^{q-2} \right) w_{\mu
} = 0,
\]
for large 
\(|x|\)
. We also have
\[
\left( -\Delta - C |x|^{-\frac{N^{2} - N\alpha + 4\alpha}{2(N-2)}} \right) \frac{1}{|x|^{N-2-\varepsilon_{0}}} = \left( \varepsilon_{0} (N-2-\varepsilon_{0}) - C |x|^{-\frac{(N-4)(N-\alpha)+8}{2(N-2)}} \right) \frac{1}{|x|^{N-\varepsilon
		_{0}}},
\]
which is positive for 
\(|x|\) large enough. By (\ref{5.19}) and the maximum principle on \(\mathbb{R}^{N} \setminus B_{R}\)
, we deduce that
\begin{equation}
	w_{
	\mu}(x) \leq \frac{w_{\mu}(R) R^{N-2-\varepsilon_{0}}}{|x|^{N-2-\varepsilon_{0}}} \leq \frac{C R^{N/2-2-\varepsilon_{0}}}{|x|^{N-2-\varepsilon_{0}}}, \quad \text{for } |x| \geq
	R.
\end{equation}
When 
\(\varepsilon_{0} > 0\) is small enough, the domination is in \(L^{2}(\mathbb{R}^{N})\) for \(N \geq 5\), and this shows, by the dominated convergence theorem, that \(w_{\mu} \to w_{0}\) in \(L^{2}(\mathbb{R}^{N})\). Thus, we conclude that \(w_{\mu} \to w_{0}\) in \(H^{1}(\mathbb{R}^{N})\)
.
Moreover, by (\ref{6.3}), we obtain
\begin{equation}
\|w_{0}\|_{2}^{2} = \frac{(N+\alpha) - q(N-2)}{2q} \int_{\mathbb{R}^{N}} (I_{\alpha} * |w_{0}|^{q}) |w_{0}|^{q}.
\end{equation}
from which it follows that \( w_{0} = W_{\epsilon_{0}} \) with
\begin{equation*}
	\epsilon_{0} = \left( \frac{\left[ (N+\alpha) - q(N-2)\right]\int_{\mathbb{R}^{N}} (I_{\alpha} * | W_{1}|^{q}) | W_{1}|^{q} }{2q\| W_{1}\|_{2}^{2}}\right)^{\frac{1}{2+(N-2)q-(N+\alpha)}}  .
\end{equation*}
Therefore, we conclude that
\begin{equation*}
	w_{\mu} - \epsilon_{0}^{-\frac{N-2}{2}} W_{1}(\epsilon_{0}^{-1}x) \to 0 \quad \text{in } D^{1,2}(\mathbb{R}^{N}).
\end{equation*}
The proof is complete.
\end{proof}

Under the rescaling
\begin{equation}
\tilde{w}(x) = \xi_{\mu}^{\frac{N-2}{2}} w(\xi_{\mu}x), \label{6.12}
\end{equation}
the equation $(\bar{Q}_{\mu})$ reads as
\begin{equation}
-\Delta \tilde{w} + \mu^{\sigma} \xi_{\mu}^{2} \tilde{w} = \mu^{\sigma} \xi_{\mu}^{N+\alpha - q(N-2)} \left( I_{\alpha} * |\tilde{w}|^{q}\right)  |\tilde{w}|^{q-2} \tilde{w} + \left( I_{\alpha} * |\tilde{w}|^{2^{*}_{\alpha}}\right) |\tilde{w}|^{2^{*}_{\alpha}-2} \tilde{w}. \tag{$\tilde{Q}_{\mu}$}
\end{equation}
The corresponding energy functional is given by
\begin{eqnarray*}
\tilde{I}_{\mu}(\tilde{w}) &:=& \frac{1}{2} \int_{\mathbb{R}^{N}} |\nabla \tilde{w}|^{2} + \mu^{\sigma} \xi_{\mu}^{2} |\tilde{w}|^{2}- \frac{1}{22^{*}_{\alpha}} \int_{\mathbb{R}^{N}} (I_{\alpha} * |\tilde{w}|^{2^{*}_{\alpha}}) |\tilde{w}|^{2^{*}_{\alpha}} \\
\quad&&- \frac{1}{2q} \mu^{\sigma} \xi_{\mu}^{N+\alpha - q(N-2)} \int_{\mathbb{R}^{N}} (I_{\alpha} * |\tilde{w}|^{q}) |\tilde{w}|^{q}.
\end{eqnarray*}
Clearly, we have $\tilde{I}_{\mu}(\tilde{w}) = I_{\mu}(w) = J_{\mu}(u)$. 
Furthermore, we have the following lemma.
\begin{lemma}
Let $u \in H^{1}(\mathbb{R}^{N})$ and $ w, \tilde{w}$ satisfy $(\ref{6.4})$ and $(\ref{6.12})$, then the following statements hold  \\
$(1)$ $\|\nabla \tilde{w}\|_{2}^{2} = \|\nabla w\|_{2}^{2} = \|\nabla u\|_{2}^{2}$, $\int_{\mathbb{R}^{N}} (I_{\alpha} * |\tilde{w}|^{2^{*}_{\alpha}})|\tilde{w}|^{2^{*}_{\alpha}}= \int_{\mathbb{R}^{N}} (I_{\alpha} * |w|^{2^{*}_{\alpha}})|w|^{2^{*}_{\alpha}} = \int_{\mathbb{R}^{N}} (I_{\alpha} * |u|^{2^{*}_{\alpha}})|u|^{2^{*}_{\alpha}}$,\\
$(2)$ $\xi_{\mu}^{2}\|\tilde{w}\|_{2}^{2} = \|w\|_{2}^{2} = \mu^{-\sigma}\|u\|_{2}^{2}$,\\
$(3)$ $\xi_{\mu}^{(N+\alpha)-q(N-2)}\int_{\mathbb{R}^{N}}(I_{\alpha} * |\tilde{w}|^{q})|\tilde{w}|^{q} = \int_{\mathbb{R}^{N}}(I_{\alpha} * |w|^{q})|w|^{q} = \mu^{1-\sigma}\int_{\mathbb{R}^{N}}(I_{\alpha} * |u|^{q})|u|^{q}$.
\end{lemma}

In what follows, let $\tilde{w}_{\mu}$  be the ground state for problem $(\tilde{Q}_{\mu})$. Note that the corresponding Nehari and Poho\v{z}aev's identities are as follows  
\begin{equation*}
\int_{\mathbb{R}^{N}}|\nabla\tilde{w}_{\mu}|^{2} + \mu^{\sigma}\xi_{\mu}^{2}\int_{\mathbb{R}^{N}}|\tilde{w}_{\mu}|^{2} = \mu^{\sigma}\xi_{\mu}^{N+\alpha-q(N-2)} \int_{\mathbb{R}^{N}}(I_{\alpha} * |\tilde{w}_{\mu}|^{q})|\tilde{w}_{\mu}|^{q} + \int_{\mathbb{R}^{N}} (I_{\alpha} * |\tilde{w}_{\mu}|^{2^{*}_{\alpha}}) |\tilde{w}_{\mu}|^{2^{*}_{\alpha}}
\end{equation*}
and
\begin{eqnarray*}
&&\frac{N-2}{2} \int_{\mathbb{R}^{N}} |\nabla \tilde{w}_{\mu}|^{2} + \frac{N}{2} \mu^{\sigma} \xi_{\mu}^{2} \int_{\mathbb{R}^{N}} |\tilde{w}_{\mu}|^{2} \\
&=& \frac{N + \alpha}{2q} \mu^{\sigma} \xi_{\mu}^{N+\alpha-q(N-2)} \int_{\mathbb{R}^{N}} (I_{\alpha} * |\tilde{w}_{\mu}|^{q}) |\tilde{w}_{\mu}|^{q} + \frac{N-2}{2} \int_{\mathbb{R}^{N}} (I_{\alpha} * |\tilde{w}_{\mu}|^{2^{*}_{\alpha}}) |\tilde{w}_{\mu}|^{2^{*}_{\alpha}},
\end{eqnarray*}
it follows that
\begin{equation}
\xi_{\mu}^{(N-2)(q-1)-\alpha} \int_{\mathbb{R}^{N}} |\tilde{w}_{\mu}|^{2} = \frac{(N+\alpha) - q(N-2)}{2q} \int_{\mathbb{R}^{N}} (I_{\alpha} * |\tilde{w}_{\mu}|^{q}) |\tilde{w}_{\mu}|^{q}. \label{6.14}
\end{equation}

To control the norm $\|\tilde{w}_{\mu}\|_{2}$, we note that for any $\mu > 0$, $\tilde{w}_{\mu} > 0$ satisfies the linear inequality  
\begin{equation}
-\Delta \tilde{w}_{\mu} + \mu^{\sigma} \xi_{\mu}^{2} \tilde{w}_{\mu} > 0, \quad x \in \mathbb{R}^{N}. \label{5.20}
\end{equation}
Then we have the following lemma.
\begin{lemma}
\label{L6.5}
Let $N \ge 3$, $\max\{0,N-4\}<\alpha<N$ and $q \in \left( 1+ \frac{\alpha}{N-2}, 2_{\alpha}^{*}\right)$, then there exist $R>0$ and $C > 0$ such that  for small $\mu>0$,
\begin{equation}
\tilde{w}_{\mu}(x) \geq C|x|^{-(N-2)} \exp(-\mu^{\frac{\sigma}{2}} \xi_{\mu} |x|), \quad |x| \geq R. 
\end{equation}
\end{lemma}

\begin{proof}
Define the barrier
\begin{equation*}
h_{\mu} (x) := |x|^{-(N-2)}\exp(-\mu^{\frac{\sigma}{2}} \xi_{\mu} |x|),\quad |x| \geq 1.
\end{equation*}
A direct computation shows that 
\begin{equation*}
-\Delta h_{\mu} + \mu^{\sigma} \xi_{\mu}^{2} h_{\mu} 
= -\mu^{\frac{\sigma}{2}} \xi_{\mu}(N-3)  |x|^{-(N-1)}  \exp(-\mu^{\frac{\sigma}{2}} \xi_{\mu} |x|) 
\leq 0.
\end{equation*}
By Lemma \ref{L6.6} and (\ref{6.12}), we have
\begin{align}
\| \nabla (\tilde{w}_{\mu} - W_{1}) \|_{2} &\to 0, \quad \|\tilde{w}_{\mu} - W_{1}\|_{2^{*}} \to 0, \quad \text{as}~ \mu \to 0, \label{6.13}
\end{align}
from which it follows that
\begin{equation*}
\tilde{w}_{\mu}\to W_{1}~ \text{a.e. on}~ \mathbb{R}^{N} 
\end{equation*}  
as  $\mu \to 0$ and hence there exists $R\ge1$ such that
\begin{equation}
\tilde{w}_{\mu}(x) \geq \frac{1}{2} W_{1} (x)
\end{equation}
for sufficiently small $\mu > 0$ and $|x|=R$. Choose $C > 0$ such that
\begin{equation*}
CR^{-(N-2)}\exp(-\mu^{\frac{\sigma}{2}} \xi_{\mu} R) \leq \frac{1}{2} W_{1} (R).
\end{equation*}
Then by (\ref{5.20}) and the comparison principle \cite[Theorem 2.7]{Agmon}  for the operator $-\Delta  + \mu^{\sigma} \xi_{\mu}^{2}$, we have
\begin{equation*}
\tilde{w}_{\mu} \geq C h_{\mu} \quad \text{for } |x| \ge R.
\end{equation*}
The proof is complete.
\end{proof}

\begin{lemma}
\label{L6.8}
Let $N \ge 3$, $\max\{0,N-4\}<\alpha<N$ and $q \in \left( 1+ \frac{\alpha}{N-2}, 2_{\alpha}^{*}\right)$, then there exist constants $L_{0} > 0$ and $C_{0} > 0$ such that for any small $\mu > 0$ and $|x| \geq L_{0} \mu^{-\sigma/2} \xi_{\mu}^{-1}$,
\begin{equation*}
\tilde{w}_{\mu}(x) \leq C_{0} \mu^{N\sigma/4} \xi_{\mu}^{(N-2)/2} \exp(-\frac{1}{2} \mu^{\sigma/2} \xi_{\mu}  |x|).
\end{equation*}
\end{lemma}
	
\begin{proof}
Since $\{w_{\mu}\}_{\mu>0}$ is bounded in $H^{1}(\mathbb{R}^{N})$, radially symmetric and non-increasing with respect to $r=|x|>0$, we get
\begin{equation}
|w_{\mu}(x)|^{2} \leq \frac{1}{|B_{|x|}|} \int_{B_{|x|}} |w_{\mu}|^{2} \leq C |x|^{-N}.\label{6.18}
\end{equation}
Note that $\alpha > N-4$ implies that $2^{*}_{\alpha} > 2$ and hence
\begin{equation*}
|w_{\mu}(x)|^{2^{*}_{\alpha}} |x|^{N} \leq C |x|^{-\frac{N}{2}(2^{*}_{\alpha}-2)} \to 0, \quad \text{as } |x| \to \infty.
\end{equation*}
Therefore, it follows from \cite[Lemma 3.10]{Ma4} that for all large $|x|$
\begin{equation*}
(I_{\alpha} * |w_{\nu}|^{2^{*}_{\alpha}})(x) \leq C |x|^{-(N-\alpha)}.
\end{equation*}
Thus, if $|x| \geq L_{0} \mu^{-\sigma/2} \xi_{\mu}^{-1}$ with $L_{0} > 0$ being large enough, we have
\begin{align*}
& (I_{\alpha} * |\tilde{w}_{\mu}|^{2^{*}_{\alpha}})(x) |\tilde{w}_{\mu}|^{2^{*}_{\alpha}-2}(x) \\
&= \xi_{\mu}^{(N-2)(2^{*}_{\alpha}-1)-\alpha} (I_{\alpha} * |w_{\mu}|^{2^{*}_{\alpha}})( \xi_{\mu} x) |w_{\mu}|^{2^{*}_{\alpha}-2}( \xi_{\mu} x) \\
&\leq \xi_{\mu}^{2} L_{0}^{-\frac{N^{2} - N\alpha + 4\alpha}{4(N-2)}} \mu^{\frac{(N^{2} - N\alpha + 4\alpha)\sigma}{4(N-2)}} \\
&\leq \frac{1}{4} \mu \xi_{\mu}^{2},
\end{align*}
here we have used the fact that $\frac{(N^{2} - N\alpha + 4\alpha)\sigma}{4(N-2)} > 1$. Since $\sigma>1$ and
$q>\frac{N+\alpha}{N}>\frac{2\alpha}{N}$,
for $|x| \geq L_{0} \mu^{-\sigma/2} \xi_{\mu}^{-1}$, by the boundedness of $u_{\nu} \in H^{1}(\mathbb{R}^{N})$, we get
\begin{align*}
&\mu^{\sigma} \xi_{\mu}^{N+\alpha - q(N-2)} (I_{\alpha} * |\tilde{w}_{\mu}|^{q})(x) |\tilde{w}_{\mu}|^{q-2}(x)\\
&= \mu^{\sigma} \xi_{\mu}^{N+\alpha - q(N-2)}  \xi_{\mu}^{(N-2)(q-1)-\alpha} (I_{\alpha} * |w_{\mu}|^{q})( \xi_{\mu} x) |w_{\mu}|^{q-2}( \xi_{\mu} x) \\
&\leq \mu^{\sigma} \xi_{\mu}^{2} C | \xi_{\mu} x|^{-\frac{N}{2}(q-\frac{2\alpha}{N})} \\
&\leq C  L_{0}^{-\frac{N}{2}(q-\frac{2\alpha}{N})}\mu^{\sigma}  \xi_{\mu}^{2}  \mu^{\frac{N\sigma}{4}(q-\frac{2\alpha}{N})} \\
&\lesssim \frac{1}{4}  \xi_{\mu}^{2} \mu^{\frac{N\sigma}{4}(q-\frac{2\alpha}{N})+\sigma} \\
&\leq \frac{1}{4} \mu  \xi_{\mu}^{2}.
\end{align*}
Therefore, we obtain
\begin{equation*}
-\Delta \tilde{w}_{\mu}(x) + \frac{1}{2}\mu^{\sigma} \xi_{\mu}^{2} \tilde{w}_{\mu}(x) \leq 0, \quad \text{for all } |x| \geq L_{0} \mu^{-\sigma/2} \xi_{\mu}^{-1}.
\end{equation*}
Since $\tilde{w}_{\mu}(x) = \xi_{\mu}^{\frac{N-2}{2}} w_{\mu}(\xi_{\mu} x)$, it follows from $(\ref{6.18})$  that
\begin{equation*}
\tilde{w}_{\mu}(L_{0} \mu^{-\sigma/2} \xi_{\mu}^{-1}) \lesssim \xi_{\mu}^{\frac{N-2}{2}} |L_{0} \mu^{-\sigma/2}|^{-\frac{N}{2}} = L_{0}^{-\frac{N}{2}} \mu^{\frac{N\sigma}{4}} \xi_{\mu}^{\frac{N-2}{2}}.
\end{equation*}
	
We adopt an argument as used in [1, Lemma 3.2]. Let $R >  L_{0} \mu^{-\sigma/2} \xi_{\mu}^{-1}$, and introduce a positive function	
\begin{equation*}
\psi_{R}(r) := \exp(-\frac{1}{2} \mu^{\sigma/2} \xi_{\mu} (r - L_{0} \mu^{-\sigma/2} \xi_{\mu}^{-1})) + \exp(\frac{1}{2} \mu^{N/2} \xi_{\mu}(r - R)).
\end{equation*}
It is easy to see that
\begin{equation*}
|\psi_{R}'(r)| \leq \frac{1}{2} \mu^{N/2} \xi_{\mu}\psi_{R}(r), \quad \psi_{R}''(r) = \frac{1}{4}\mu^{\sigma} \xi_{\mu} \psi_{R}(r).
\end{equation*}
We use the same symbol $\psi_{R}$ to denote the radial function $\psi_{R}(|x|)$ on $\mathbb{R}^{N}$. Then for $L_{0} \geq 2(N-1)$ and $L_{0} \mu^{-\sigma/2} \xi_{\mu}^{-1}< r < R$, we have
\begin{align*}
-\Delta \psi_{R} + \frac{1}{2} \mu^{\sigma} \xi_{\mu}^{2} \psi_{R} 
&= -\psi_{R}'' - \frac{N-1}{r} \psi_{R}' + \frac{1}{2} \mu^{\sigma} \xi_{\mu}^{2} \psi_{R} \\
&\geq -\frac{1}{4} \mu^{\sigma} \xi_{\mu}^{2}  \psi_{R} - \frac{N-1}{L_{0}} \mu^{\sigma/2} \xi_{\mu} \cdot \frac{1}{2} \mu^{\sigma/2} \xi_{\mu} \psi_{R} + \frac{1}{2} \mu^{\sigma} \xi_{\mu}^{2} \psi_{R} \\
&\geq 0.
\end{align*}
Furthermore, $\psi_{R}(L_{0} \mu^{-\sigma/2} \xi_{\mu}^{-1}) \geq 1$ and $\psi_{R}(R) \geq 1$, thus we have
\begin{equation*}
\tilde{w}_{\mu}(R) \leq \tilde{w}_{\mu}(L_{0} \mu^{-\sigma/2} \xi_{\mu}^{-1}) \leq C L_{0}^{-\frac{N}{2}} \mu^{\frac{N\sigma}{4}} \xi_{\mu}^{\frac{N-2}{2}} \min\{\psi_{R}(L_{0} \mu^{-\sigma/2} \xi_{\mu}^{-1}), \psi_{R}(R)\}.
\end{equation*}	
Hence, the comparison principle implies that if $L_{0} \mu^{-\sigma/2} \xi_{\mu}^{-1} \leq |x| \leq R$, then
\begin{equation*}
\tilde{w}_{\nu}(x) \leq C L_{0}^{-\frac{N}{2}} \mu^{\frac{N\sigma}{4}} \xi_{\mu}^{\frac{N-2}{2}} \psi_{R}(|x|).
\end{equation*}
Since $R >L_{0} \mu^{-\sigma/2} \xi_{\mu}^{-1}$ is arbitrary, taking $R \to \infty$, we find that
\begin{equation*}
\tilde{w}_{\mu}(x) \leq C L_{0}^{-\frac{N}{2}} \mu^{\frac{N\sigma}{4}} \xi_{\mu}^{\frac{N-2}{2}} \exp(-\frac{1}{2} \mu^{\sigma/2} \xi_{\mu}  |x|),
\end{equation*}
for all $|x| \geq L_{0} \mu^{-\sigma/2} \xi_{\mu}^{-1}$. The proof is complete.
\end{proof}
	
We consider the Kelvin transform of $\tilde{w}_{\mu}$:
\begin{equation*}
K[\tilde{w}_{\mu}](x) := |x|^{-(N-2)} \tilde{w}_{\mu}\left( \frac{x}{|x|^{2}} \right).
\end{equation*}
It is easy to see that $\| K[\tilde{w}_{\mu}] \|_{L^{\infty}(B_{1})} \lesssim 1$ implies that
\begin{equation*}
	\tilde{w}_{\mu}(x) \lesssim |x|^{-(N-2)}, \qquad |x| \geq 1,
\end{equation*}
uniformly for small $\mu > 0$.

It is easy to verify that $K[\tilde{w}_{\mu}]$ satisfies
\begin{eqnarray*}
-\Delta K[\tilde{w}_{\mu}] + \frac{\mu^{\sigma} \xi_{\mu}^{2}}{|x|^{4}} K[\tilde{w}_{\mu}] &=& \frac{1}{|x|^{4}} (I_{\alpha} * |\tilde{w}_{\mu}|^{2^{*}_{\alpha}}) \left( \frac{x}{|x|^{2}} \right) |\tilde{w}_{\mu}|^{2^{*}_{\alpha} - 2} \left( \frac{x}{|x|^{2}} \right) K[\tilde{w}_{\mu}] \\
&\quad&+\frac{\mu^{\sigma}\xi_{\mu}^{\eta}}{|x|^{4}} (I_{\alpha} * |\tilde{w}_{\mu}|^{q}) \left( \frac{x}{|x|^{2}} \right) |\tilde{w}_{\mu}|^{q - 2} \left( \frac{x}{|x|^{2}} \right) K[\tilde{w}_{\mu}]. 
\end{eqnarray*}
here and in what follows, we set
\begin{equation*}
\eta := N+\alpha - q(N - 2) > 0. 
\end{equation*}

Let
\begin{equation*}
	a(x) = \frac{\mu^{\sigma} \xi_{\mu}^{2}}{|x|^{4}},
\end{equation*}
and
\begin{eqnarray*}
b(x) &=& \frac{1}{|x|^{4}} (I_{\alpha} * |\tilde{w}_{\mu}|^{2^{*}_{\alpha}}) \left( \frac{x}{|x|^{2}} \right) |\tilde{w}_{\mu}|^{2^{*}_{\alpha} - 2} \left( \frac{x}{|x|^{2}} \right) 
+ \frac{\mu^{\sigma}\xi_{\mu}^{\eta}}{|x|^{4}} (I_{\alpha} * |\tilde{w}_{\mu}|^{q}) \left( \frac{x}{|x|^{2}} \right) |\tilde{w}_{\mu}|^{q - 2} \left( \frac{x}{|x|^{2}} \right)\\
&=& \frac{1}{|x|^{N-\alpha}} (I_{\alpha} * |\tilde{w}_{\mu}|^{2^{*}_{\alpha}}) \left( \frac{x}{|x|^{2}} \right) K[\tilde{w}_{\mu}]^{2^{*}_{\alpha} - 2}(x) 
+ \frac{\mu^{\sigma}\xi_{\mu}^{\eta}}{|x|^{\gamma}} (I_{\alpha} * |\tilde{w}_{\mu}|^{q}) \left( \frac{x}{|x|^{2}} \right) K[\tilde{w}_{\mu}]^{q - 2} (x)
\end{eqnarray*}
where and in what follows, we set
\begin{equation*}
\gamma := 2N - q(N - 2) > 0. 
\end{equation*}
Then $(\tilde{Q}_{\mu})$ reads as
\begin{equation}
-\Delta K[\tilde{w}_{\mu}] + a(x) K[\tilde{w}_{\mu}] = b(x) K[\tilde{w}_{\mu}].
\end{equation}


We also see from Lemma \ref{L6.8} that if $|x| \leq \mu^{\sigma/2} \xi_{\mu} / L_{0}$, then
\begin{equation}
K[\tilde{w}_{\mu}](x) \lesssim \frac{1}{|x|^{N-2}} \mu^{\frac{N\sigma}{4}} \xi_{\mu}^{\frac{N-2}{2}} e^{-\frac{1}{2} \mu^{\sigma/2} \xi_{\mu} |x|^{-1}}. \label{6.20}
\end{equation}
from which it follows that for any $v \in H_{0}^{1}(B_{4})$,
\begin{equation}
\int_{B_{4}} \frac{\mu^{\sigma} \xi_{\mu}^{2}}{|x|^{4}} K[\tilde{w}_{\mu}](x)|v(x)|dx < \infty. \label{6.22}
\end{equation}
Since $\tilde{w}_{\mu} \to W_{1}$ in $L^{2^{*}}(\mathbb{R}^{N})$ as $\mu \to 0$, and for any $s > 1$, the Lebesgue space $L^{s}(\mathbb{R}^{N})$ has the Kadets-Klee property, it is easy to see that
\begin{equation*}
\lim_{\mu \to 0} \int_{\mathbb{R}^{N}} |\tilde{w}_{\mu}^{2^{*}_{\alpha}} - W_{1}^{2^{*}_{\alpha}}|^{\frac{2N}{N+\alpha}} dx = 0
\end{equation*}
and
\begin{equation*}
\lim_{\mu \to 0} \int_{\mathbb{R}^{N}} |\tilde{w}_{\mu}^{2^{*}_{\alpha}-2} - W_{1}^{2^{*}_{\alpha}-2}|^{\frac{2N}{\alpha - N + 4}} dx = 0.
\end{equation*}
Therefore, by the H\"older inequality and the Hardy-Littlewood-Sobolev inequality, we find
\begin{align}
& \left\| \frac{1}{|x|^{4}} (I_{\alpha} * (|\tilde{w}_{\mu}|^{2^{*}_{\alpha}} - |W_{1}|^{2^{*}_{\alpha}})) \left( \frac{x}{|x|^{2}} \right) |\tilde{w}_{\mu}|^{2^{*}_{\alpha}} \left( \frac{x}{|x|^{2}} \right) \right\|_{L^{\frac{N}{2}}(\mathbb{R}^{N})}^{\frac{N}{2}} \notag\\
&= \int_{\mathbb{R}^{N}} \frac{1}{|x|^{2N}} \left| (I_{\alpha} * (|\tilde{w}_{\mu}|^{2^{*}_{\alpha}} - |W_{1}|^{2^{*}_{\alpha}})) \left( \frac{x}{|x|^{2}} \right) \right|^{\frac{N}{2}} \left| |\tilde{w}_{\mu}|^{2^{*}_{\alpha}} \left( \frac{x}{|x|^{2}} \right) \right|^{\frac{N}{2}} dx \notag\\
&= \int_{\mathbb{R}^{N}} \left| (I_{\alpha} * (|\tilde{w}_{\mu}|^{2^{*}_{\alpha}} - |W_{1}|^{2^{*}})) (z) \right|^{\frac{N}{2}} \left| |\tilde{w}_{\mu}|^{2^{*}_{\alpha}} (z) \right|^{\frac{N}{2}} dz \notag\\
&\lesssim \left( \int_{\mathbb{R}^{N}} |\tilde{w}_{\mu}|^{2^{*}_{\alpha}} - W_{1}|^{2^{*}_{\alpha}} |^{\frac{N}{2}} \right)^{\frac{N}{2} - \frac{\alpha^{2}}{4(N-2)}} \left( \int_{\mathbb{R}^{N}} |\tilde{w}_{\mu}|^{2^{*}_{\alpha}} \right)^{\frac{\alpha - N + 4}{4}} \notag\\
&\to 0, \quad \text{as } \mu \to 0  \label{6.23}
\end{align}
and
\begin{align}
& \left\| \frac{1}{|x|^{4}} (I_{\alpha} * |W_{1}|^{2^{*}_{\alpha}}) \left( \frac{x}{|x|^{2}} \right) \left( |\tilde{w}_{\mu}|^{2^{*}_{\alpha}-2} \left( \frac{x}{|x|^{2}} \right) - |W_{1}|^{2^{*}_{\alpha}-2} \left( \frac{x}{|x|^{2}} \right) \right) \right\|_{L^{\frac{N}{2}}(\mathbb{R}^{N})}^{\frac{N}{2}} \notag\\
&= \int_{\mathbb{R}^{N}} \frac{1}{|x|^{2N}} \left| (I_{\alpha} * |W_{1}|^{2^{*}_{\alpha}-2}) \left( \frac{x}{|x|^{2}} \right) \right|^{\frac{N}{2}} \left| |\tilde{w}_{\mu}|^{2^{*}_{\alpha}-2} \left( \frac{x}{|x|^{2}} \right) - |W_{1}|^{2^{*}_{\alpha}-2} \left( \frac{x}{|x|^{2}} \right) \right|^{\frac{N}{2}} dx \notag\\
&= \int_{\mathbb{R}^{N}} \left| (I_{\alpha} * |W_{1}|^{2^{*}_{\alpha}-2})(z) \right|^{\frac{N}{2}} \left| |\tilde{w}_{\mu}|^{2^{*}_{\alpha}-2} (z) - |W_{1}|^{2^{*}_{\alpha}-2} (z) \right|^{\frac{N}{2}} dz \notag\\
&\lesssim \left( \int_{\mathbb{R}^{N}} |W_{1}|^{2^{*}_{\alpha}-2} \right)^{\frac{N}{2} - \frac{\alpha^{2}}{4(N-2)}} \left( \int_{\mathbb{R}^{N}} |\tilde{w}_{\mu}|^{2^{*}_{\alpha}-2} (z) - |W_{1}|^{2^{*}_{\alpha}-2} (z)|^{\frac{\alpha - N + 4}{4}} \right) \notag\\
&\to 0, \quad \text{as } \mu \to 0.\label{6.24}
\end{align}
It follows from $(\ref{6.23})$ and $(\ref{6.24})$ that
\begin{align*}
& \left\| \frac{1}{|x|^{4}} (I_{\alpha} * |\tilde{w}_{\mu}|^{2_{\alpha}^{*}}) \left( \frac{x}{|x|^{2}} \right) |\tilde{w}_{\mu}|^{2_{\alpha}^{*}-2} \left( \frac{x}{|x|^{2}} \right) - \frac{1}{|x|^{4}} (I_{\alpha} * |W_{1}|^{2_{\alpha}^{*}}) \left( \frac{x}{|x|^{2}} \right) |W_{1}|^{2_{\alpha}^{*}-2} \left( \frac{x}{|x|^{2}} \right) \right\|_{L^{\frac{N}{2}}(\mathbb{R}^{N})} \\
&\leq \left\| \frac{1}{|x|^{4}} (I_{\alpha} * |W_{1}|^{2_{\alpha}^{*}}) \left( \frac{x}{|x|^{2}} \right) \left[ |\tilde{w}_{\mu}|^{2_{\alpha}^{*}-2} \left( \frac{x}{|x|^{2}} \right) - |W_{1}|^{2_{\alpha}^{*}-2} \left( \frac{x}{|x|^{2}} \right) \right] \right\|_{L^{\frac{N}{2}}(\mathbb{R}^{N})} \\
&\quad + \left\| \frac{1}{|x|^{4}} (I_{\alpha} * (|\tilde{w}_{\mu}|^{2_{\alpha}^{*}} - |W_{1}|^{2_{\alpha}^{*}})) \left( \frac{x}{|x|^{2}} \right) |\tilde{w}_{\mu}|^{2_{\alpha}^{*}-2} \left( \frac{x}{|x|^{2}} \right) \right\|_{L^{\frac{N}{2}}(\mathbb{R}^{N})} \\
&\to 0, \quad \text{as } \mu \to 0.
\end{align*}
Therefore, we obtain
\begin{align}
J_{\mu}(\tfrac{N}{2}) &:= \int_{|x| \leq 4} \left| \frac{1}{|x|^{4}} (I_{\alpha} * |\tilde{w}_{\mu}|^{2_{\alpha}^{*}}) \left( \frac{x}{|x|^{2}} \right) |\tilde{w}_{\mu}|^{2_{\alpha}^{*}-2} \left( \frac{x}{|x|^{2}} \right) \right|^{N/2} dx \notag\\
&= \int_{|x| \leq 4} \left| \frac{1}{|x|^{4}} (I_{\alpha} * |\tilde{w}_{\mu}|^{2_{\alpha}^{*}}) \left( \frac{x}{|x|^{2}} \right) |\tilde{w}_{\mu}|^{2_{\alpha}^{*}-2} \left( \frac{x}{|x|^{2}} \right) \right|^{N/2} dx \notag\\
&\lesssim \int_{\mathbb{R}^{N}} \left| \frac{1}{|x|^{4}} (I_{\alpha} * |\tilde{w}_{\mu}|^{2_{\alpha}^{*}}) \left( \frac{x}{|x|^{2}} \right) |\tilde{w}_{\mu}|^{2_{\alpha}^{*}-2} \left( \frac{x}{|x|^{2}} \right) \right|^{N/2} dx \notag\\
&\lesssim 1.\label{6.25}
\end{align}

\begin{lemma}
Assume $N \geq 3$ and $\max\{2,1 + \frac{\alpha}{N-2}\} < q < 2_{\alpha}^{*}$. Then
\begin{equation}
\lim_{\mu \to 0} \int_{|x| \leq 4} \left| \frac{\mu^{\sigma} \xi_{\mu}^{\eta}}{|x|^{4}} (I_{\alpha} * |\tilde{w}_{\mu}|^{q}) \left( \frac{x}{|x|^{2}} \right) |\tilde{w}_{\mu}|^{q-2} \left( \frac{x}{|x|^{2}} \right) \right|^{N/2} dx = 0. 
\end{equation}
\end{lemma}

\begin{proof}
To prove this lemma, we split into two cases:  \\
Case 1: $q > \frac{2\alpha}{N-2}$. In this case, it follows from the H\"older inequality, the Hardy-Littlewood-Sobolev inequality and the boundedness of $\{w_{\mu}\}_{\mu>0}$ in $H^{1}(\mathbb{R}^{N})$ that  
\begin{align*}
I_{\mu} (\tfrac{N}{2}) &:= \int_{|x| \leq 4} \left| \frac{\mu^{\sigma} \xi_{\mu}^{\eta}}{|x|^{4}} (I_{\alpha} * |\tilde{w}_{\mu}|^{q}) \left( \frac{x}{|x|^{2}} \right) |\tilde{w}_{\mu}|^{q-2} \left( \frac{x}{|x|^{2}} \right) \right|^{N/2} dx \\
&= \int_{\frac{1}{4} \leq |z| < +\infty} \left| \mu^{\sigma} \xi_{\mu}^{\eta} (I_{\alpha} * |\tilde{w}_{\mu}|^{q})(z) |\tilde{w}_{\mu}|^{q-2}(z) \right|^{N/2} dz \\
&\leq \mu^{\frac{N\sigma}{2}} \xi_{\mu}^{\frac{\eta N}{2}} \left( \int_{\frac{1}{4} \leq |z| < +\infty} |\tilde{w}_{\mu}|^{2^{*}} dz \right)^{\frac{(N-2)(q-2)}{4}} \\
&\quad \cdot \left( \int_{\frac{1}{4} \leq |z| < +\infty} |(I_{\alpha} * |\tilde{w}_{\mu}|^{q})(z)|^{\frac{2N}{2N-(N-2)q}} dz \right)^{\frac{2N-(N-2)q}{4}} \\
&\lesssim \mu^{\frac{N\sigma}{2}} \xi_{\mu}^{\frac{\eta N}{2}}\left( \int_{\frac{1}{4} \leq |z| < +\infty} |\tilde{w}_{\mu}|^{2^{*}} dz \right)^{\frac{(N-2)(q-2)}{4}}  \left( \int_{\mathbb{R}^{N}} |\tilde{w}_{\mu}|^{\frac{2Nq}{2N-(N-2)q+2\alpha}} \right)^{\frac{2N-(N-2)q+2\alpha}{4}} \\
&\lesssim \mu^{\frac{N\sigma}{2}} \xi_{\mu}^{\frac{\eta N}{2} + \frac{N(N-2)(q-2)}{4} - \frac{N(2N-(N-2)q+2\alpha)}{4}} 
\left( \int_{\mathbb{R}^{N}} |w_{\mu}|^{\frac{2Nq}{2N-(N-2)q+2\alpha}} \right)^{\frac{2N-(N-2)q+2\alpha}{4}} \\
&\lesssim \mu^{\frac{N\sigma}{2}} \to 0,
\end{align*}
as $\mu \to 0$, here we have used the facts that	
\begin{equation*}
2 \leq \frac{2Nq}{2N - (N-2)q + 2\alpha} \leq 2^{*},
\end{equation*}
which follows from $\frac{N+\alpha}{N-2} > q \geq \max\{2, \frac{2\alpha}{N-2}\} \geq \frac{N+\alpha}{N-1}$ and
\begin{equation*}
\frac{\eta N}{2} + \frac{N(N-2)q}{4} - \frac{N[2N-(N-2)q+2\alpha]}{4} = 0.
\end{equation*}
Case 2: $\max\{2, 1 + \frac{\alpha}{N-2}\} < q \leq \frac{2\alpha}{N-2}$. In this case, $2 + \alpha > N$. For any $\tau > \frac{2+\alpha-N}{N-\alpha}$, let
\begin{equation*}
s_{1} = \frac{2\tau}{2\tau - 2 - \alpha + N}, \quad s_{2} = \frac{2\tau}{2 + \alpha - N}.
\end{equation*}
Then
\begin{equation*}
\frac{1}{s_{1}} + \frac{1}{s_{2}} = 1.
\end{equation*}
Put
\begin{equation*}
s = \frac{N\tau}{2 + \alpha + \tau \alpha - N}.
\end{equation*}
Then $1 < s < \frac{N}{\alpha}$. Since $\tau > \frac{2+\alpha-N}{N-\alpha} > \frac{4+2\alpha-2N}{Nq-2\alpha}$, it follows that
\begin{equation*}
qs = \frac{qN\tau}{2 + \alpha + \tau \alpha - N} \geq 2.
\end{equation*}
Since $q \leq \frac{2\alpha}{N-2}$, it follows that
\begin{equation*}
qs = \frac{qN\tau}{2 + \alpha + \tau \alpha - N} \leq \frac{2N}{N-2}.
\end{equation*}
It follows from the H\"older inequality, the Hardy-Littlewood-Sobolev inequality and the boundedness of $u_{\mu}$ in $H^{1}(\mathbb{R}^{N})$ that
\begin{align*}
I_{\mu}(\tfrac{N}{2}) &:= \int_{|x|\leq 4} \left| \frac{\mu^{\sigma} \xi_{\mu}^{\eta}}{|x|^{4}} (I_{\alpha} * |\tilde{w}_{\mu}|^{q}) \left( \frac{x}{|x|^{2}} \right) |\tilde{w}_{\mu}|^{q-2} \left( \frac{x}{|x|^{2}} \right) \right|^{N/2} dx \\
&= \int_{\frac{1}{4}\leq|z|<+\infty} \left|\mu^{\sigma} \xi_{\mu}^{\eta} (I_{\alpha} * |\tilde{w}_{\mu}|^{q})(z) |\tilde{w}_{\mu}|^{q-2}(z) \right|^{N/2} dz \\
&\leq \mu^{\frac{N\sigma}{2}} \xi_{\mu}^{\frac{\eta N}{2}} \left( \int_{\frac{1}{4}\leq|z|<+\infty} |\tilde{w}_{\mu}|^{\frac{N}{2}(q-2)s_{1}}dz \right)^{\frac{1}{s_{1}}} \\
&\quad \cdot \left( \int_{\frac{1}{4}\leq|z|<+\infty} |(I_{\alpha} * |\tilde{w}_{\mu}|^{q})(z)|^{\frac{N}{2}s_{2}}dz \right)^{\frac{1}{s_{2}}} \\
&\leq \mu^{\frac{N\sigma}{2}} \xi_{\mu}^{\frac{\eta N}{2}} \left( \int_{\frac{1}{4}\leq|z|<+\infty} |\tilde{w}_{\mu}|^{\frac{N}{2}(q-2)s_{1}}dz \right)^{\frac{1}{s_{1}}} \cdot \left( \int_{\mathbb{R}^{N}} |\tilde{w}_{\mu}|^{qs}dz \right)^{\frac{N}{2s}} \\
&\lesssim \mu^{\frac{N\sigma}{2}} \xi_{\mu}^{T_{1}(\tau)} \left( \int_{\mathbb{R}^{N}} |u_{\mu}|^{\frac{N}{2}(q-2)s_{1}}dz \right)^{\frac{1}{s_{1}}} \left( \int_{\mathbb{R}^{N}} |u_{\mu}|^{qs} \right)^{\frac{N}{2s}} \\
&\lesssim \mu^{\frac{N\sigma}{2}} \xi_{\mu}^{T_{1}(\tau)} = \nu^{N/2} \to 0,
\end{align*}
as $\mu \to 0$, where we have used the following fact
\begin{equation*}
T_{1}(\tau) := \frac{\eta N}{2} + \frac{1}{4}N(N-2)(q-2) - \frac{N}{s_{1}} + \frac{1}{4}N(N-2)q - \frac{N^{2}}{2s} = \frac{N}{2}[2+\alpha - \frac{2}{s_{1}} - \frac{N}{s}] = 0.
\end{equation*}
The proof is complete. 
\end{proof}

\begin{lemma}
\label{L6.10}
Assume $N \ge 3$, $\max\{0,N-4\}<\alpha<N$ and
\begin{equation*}
\max\{2,1 + \frac{\alpha}{N-2}\} < q < 2_{\alpha}^{*}. 
\end{equation*}
Then there exists a constant $C > 0$ such that for small $\mu > 0$, there holds
\begin{equation}
\tilde{w}_{\mu}(x) \leq C(1 + |x|)^{-(N-2)}, \quad x \in \mathbb{R}^{N}. \label{6.28}
\end{equation}
\end{lemma}

\begin{proof}
We shall apply the Moser iteration to prove $(\ref{6.28})$. It follows from $(\ref{6.22})$, $(\ref{6.25})$ and Lemma \ref{L2.7} $(i)$ that for any $r > 1$, there exists $\mu_{r} > 0$ such that
\begin{equation}
\sup_{\mu \in (0,\mu_{r})} \| K[\tilde{w}_{\mu}]^{r} \|_{H^{1}(B_{1})} \leq C_{r}. \label{6.280}
\end{equation}

Since \(\alpha > N - 4\), for any \(r_0 \in \left( \frac{N}{2}, \frac{2N}{N-\alpha} \right)\), we have
\[
s_1 = \frac{2N}{2N - (N - \alpha)r_0} > 1, \quad s_2 = \frac{2N}{(N - \alpha)r_0} > 1,
\]
and
\[
\frac{1}{s_1} + \frac{1}{s_2} = 1.
\]
Note that \((N - \alpha)r_0s_2 = 2N\), by the Hardy-Littlewood-Sobolev inequality, we get
\begin{align}
	&\int_{\mathbb{R}^N} \frac{1}{|x|^{(N-\alpha)r_0s_2}} \left| (I_\alpha * |\tilde{w}_\mu|^{2^*_\alpha})\Bigl(\frac{x}{|x|^2}\Bigr) \right|^{r_0s_2} dx \notag\\
	&=  \int_{\mathbb{R}^N} \left| (I_\alpha * |\tilde{w}_\mu|^{2^*_\alpha})(z) \right|^{r_0s_2} dz \notag\\
	&\lesssim \left( \int_{\mathbb{R}^N} |\tilde{w}_\mu|^{2^*_\alpha}\right)^{\frac{(N-2)2^*_\alpha}{(N-2)2^{*}_{\alpha} - 2\alpha}}.\label{6.281}
\end{align}
By (\ref{6.280}), (\ref{6.281}) and the H\"older inequality, we have
\begin{align*}
	J_\mu(r_0) &:= \int_{|x| \leq 4} \left| \frac{1}{|x|^{N-\alpha}}(I_\alpha * |\tilde{w}_\mu|^{2^*_\alpha})\Bigl(\frac{x}{|x|^2}\Bigr) K[\tilde{w}_\mu]^{2^*_\alpha - 2}(x) \right|^{r_0} dx \\
	&\lesssim \left( \int_{|x| \leq 4} K[\tilde{w}_\mu]^{(2^*_\alpha - 2)r_0s_1}\right)^{\frac{1}{s_1}} \\
	&\quad \cdot \left( \int_{\mathbb{R}^N} |x|^{-(N-\alpha)r_0s_2} \left| (I_\alpha * |\tilde{w}_\mu|^{2^*_\alpha})\Bigl(\frac{x}{|x|^2}\Bigr) \right|^{r_0s_2} dx \right)^{\frac{1}{s_2}} \\
	&\lesssim 1
\end{align*}

To verify the condition in Lemma \ref{L2.7} $(ii)$, it remains to show that there exists $r_{0} > \frac{N}{2}$ such that
\begin{equation}
\lim_{\mu \to 0} \int_{|x| \leq 4} \left| \frac{\mu^{\sigma} \xi_{\mu}^{\eta}}{|x|^{4}} (I_{\alpha} * |\tilde{w}_{\mu}|^{q}) \left( \frac{x}{|x|^{2}} \right) |\tilde{w}_{\mu}|^{q-2} \left( \frac{x}{|x|^{2}} \right) \right|^{r_{0}} dx = 0. \label{6.29}
\end{equation}
Since $2N - q(N - 2) < 4$, we can choose $r_{0} > \frac{N}{2}$ such that $(2N - q(N - 2))r_{0} < 2N$. Put
\begin{equation*}
s_{1} = \frac{2N}{2N - (2N - q(N - 2))r_{0}}, \quad s_{2} = \frac{2N}{(2N - q(N - 2))r_{0}}.
\end{equation*}
To prove $(\ref{6.29})$, we split into two cases:\\
Case 1: $q > \max\{2, \frac{2\alpha}{N-2}\}$. In this case, since $\gamma r_{0} s_{2} = 2N$, it follows from the H\"older inequality, the Hardy-Littlewood-Sobolev inequality and the boundedness of $\{w_{\mu}\}_{\mu>0}$ in $H^{1}(\mathbb{R}^{N})$ that
\begin{align}
I_{\mu}(r_{0}) &:= \int_{|x| \leq 4} \left| \frac{\mu^{\sigma}  \xi_{\mu}^{\eta}}{|x|^{4}} (I_{\alpha} * |\tilde{w}_{\mu}|^{q}) \left( \frac{x}{|x|^{2}} \right) K[\tilde{w}_{\mu}]^{q-2} (x) \right|^{r_{0}} dx \notag\\
&\leq \mu^{r_{0}\sigma} \xi_{\mu}^{\eta r_{0}} \left( \int_{|x| \leq 4} |K[\tilde{w}_{\mu}]|^{(q-2)r_{0} s_{1}} dx \right)^{\frac{1}{s_{1}}} \notag\\
&\quad \cdot \left( \int_{|x| \leq 4} |x|^{-r_{0} s_{2}} |(I_{\alpha} * |\tilde{w}_{\mu}|^{q}) \left( \frac{x}{|x|^{2}} \right)|^{r_{0} s_{2}} dx \right)^{\frac{1}{s_{2}}} \notag\\
&\leq \mu^{r_{0}\sigma} \xi_{\mu}^{\eta r_{0}} \cdot \left( \int_{\frac{1}{4} \leq |z| < +\infty} |(I_{\alpha} * |\tilde{w}_{\mu}|^{q}) (z)|^{r_{0} s_{2}} dz \right)^{\frac{1}{s_{2}}} \notag\\
&\lesssim \mu^{r_{0}\sigma} \xi_{\mu}^{\eta r_{0}} \cdot \left( \int_{\mathbb{R}^{N}} |\tilde{w}_{\mu}|^{\frac{2Nq}{2N - (N-2)q + 2\alpha}} \right)^{\frac{2N - (N-2)q + 2\alpha}{2N} r_{0}} \notag\\
&\lesssim \mu^{r_{0}\sigma}\xi_{\mu}^{\eta r_{0} + \frac{N-2}{2} q r_{0} - \frac{2N - (N-2)q + 2\alpha}{2} r_{0}} \notag\\
&\quad \cdot \left( \int_{\mathbb{R}^{N}} |w_{\mu}|^{\frac{2Nq}{2N - (N-2)q + 2\alpha}} \right)^{\frac{2N - (N-2)q + 2\alpha}{2N} r_{0}} \notag\\
&\lesssim \nu^{r_{0}} \xi_{\mu}^{\frac{1}{2}(N-2)(q-2) r_{0}} \to 0~ \text{ as } \mu \to 0, \label{6.30}
\end{align}
here we have used the facts that
\begin{equation*}
2 \leq \frac{2Nq}{2N - (N-2)q + 2\alpha} \leq 2^{*},
\end{equation*}
which follows from $\frac{N+\alpha}{N-2} > q \geq \max\{2, \frac{2\alpha}{N-2}\} \geq \frac{N+\alpha}{N-1}$ and
\begin{equation*}
\eta + \frac{1}{2}(N-2)q - \frac{2N - (N-2)q + 2\alpha}{2} = 0.
\end{equation*}
Case 2: $\max\{2, 1 + \frac{\alpha}{N-2}\} < q \leq \frac{2\alpha}{N-2}$. In this case, $2 + \alpha > N$. For any $\epsilon > 0$ sufficiently small, we set $\tau = \frac{2 + \alpha - N}{N-\alpha} (1 + \epsilon)$, and
\begin{equation*}
s_{1} = \frac{2(1 + \epsilon)}{2 + \alpha - N}, \quad s_{2} = \frac{2(1 + \epsilon)}{N - \alpha}, \quad s_{3} = \frac{1 + \epsilon}{\epsilon}.
\end{equation*}
Then
\begin{equation*}
\frac{1}{s_{1}} + \frac{1}{s_{2}} + \frac{1}{s_{3}} = 1.
\end{equation*}
Put
\begin{equation*}
		s = \frac{N(1 + \epsilon)}{N - \alpha + (1 + \epsilon)\alpha}.
\end{equation*}
Then $1 < s < \frac{N}{\alpha}$ and $2 \leq qs \leq 2^{*}$. Set
\begin{equation*}
\gamma_{1} = \frac{N(N - \alpha)}{(1 + \epsilon)r_{0}}, \quad \gamma_{2} = \gamma - \gamma_{1}.
\end{equation*}
Let $T(r_{0}, \epsilon) := -\gamma_{2} r_{0} s_{1} + N$. Then $T(\frac{N}{2}, 0) = \frac{N}{2+\alpha-N}[(N-2)(q-1)-\alpha] > 0$. We choose $r_{0} > \frac{N}{2}$ and $\epsilon > 0$ such that
\begin{equation*}
T(r_{0}, \epsilon) = -\gamma_{2} r_{0} s_{1} + N > 0.
\end{equation*}
Note that $\gamma_{1} r_{0} s_{2} = 2N$, it follows from H\"older inequality, the Hardy-Littlewood-Sobolev inequality and the boundedness of $\{u_{\mu}\}_{\mu>0}$ in $H^{1}(\mathbb{R}^{N})$ that	
\begin{align}
I_{\mu}(r_{0}) &:= \int_{|x|\leq 4} \left| \frac{\mu^{\sigma} \xi_{\mu}^{\eta}}{|x|^{\gamma}} (I_{\alpha} * |\tilde{w}_{\mu}|^{q}) \left( \frac{x}{|x|^{2}} \right) K[\tilde{w}_{\mu}]^{q-2}(x) \right|^{r_{0}} dx \notag\\
&\leq \mu^{r_{0}\sigma} \xi_{\mu}^{\eta r_{0}} \left( \int_{|x|\leq 4} |x|^{-\gamma_{2} r_{0} s_{1}} dx \right)^{\frac{1}{s_{1}}} \left( \int_{|x|\leq 4} |K[\tilde{w}_{\mu}]|^{(q-2)r_{0} s_{3}} dx \right)^{\frac{1}{s_{3}}} \notag\\
&\quad \cdot \left( \int_{|x|\leq 4} |x|^{-\gamma_{1} r_{0} s_{2}} |(I_{\alpha} * |\tilde{w}_{\mu}|^{q}) \left( \frac{x}{|x|^{2}} \right)|^{r_{0} s_{2}} dx \right)^{\frac{1}{s_{2}}} \notag\\
&\leq \mu^{r_{0}\sigma} \xi_{\mu}^{\eta r_{0}} \left( \int_{0}^{4} r^{-\gamma_{2} r_{0} s_{1} + N-1} dr \right)^{\frac{1}{s_{1}}} \notag\\
&\quad \cdot \left( \int_{\frac{1}{4}\leq |z|<+\infty} |(I_{\alpha} * |\tilde{w}_{\mu}|^{q})(z)|^{r_{0} s_{2}} dz \right)^{\frac{1}{s_{2}}} \notag\\
&\lesssim \mu^{r_{0}\sigma} \xi_{\mu}^{\eta r_{0}} \cdot \left( \int_{\mathbb{R}^{N}} |\tilde{w}_{\mu}|^{qs} \right)^{\frac{r_{0}}{s}} \notag\\
&\lesssim \mu^{r_{0}\sigma} \xi_{\mu}^{\eta r_{0} + \frac{N-2}{2} q r_{0} - \frac{N r_{0}}{s}} \cdot \left( \int_{\mathbb{R}^{N}} |u_{\mu}|^{qs} \right)^{\frac{r_{0}}{s}} \notag\\
&\lesssim \mu^{r_{0}\sigma} \xi_{\mu}^{[N - \frac{1}{2}q(N-2) - \frac{N-\alpha}{1+\epsilon}] r_{0}}\notag \\
&\lesssim \mu^{r_{0}\sigma} \xi_{\mu}^{\frac{1}{2}(2\alpha - q(N-2)) r_{0}} \to 0. \label{6.31}
\end{align}
Finally, $(\ref{6.29})$ follows from $(\ref{6.30})$ and $(\ref{6.31})$. Therefore, by virtue of Lemma \ref{L2.7} $(ii)$, $(\ref{6.22})$, $(\ref{6.25})$ and $(\ref{6.29})$, we obtain that there exists $\mu_{0} > 0$ such that
\begin{equation}
	\sup_{\mu \in (0,\mu_{0})} \| K[\tilde{w}_{\mu}] \|_{L^{\infty}(B_{1})} < \infty. \label{6.19}
\end{equation}
which implies that
\begin{equation}
\sup_{|x|\geq 1} \tilde{w}_{\mu}(x) \lesssim |x|^{-(N-2)}.\label{6.32}
\end{equation}
Let $\hat{a}(x) = \mu^{\sigma} \xi_{\mu}^{2}$ and
\begin{equation*}
\hat{b}(x) = \mu^{\sigma} \xi_{\mu}^{\eta} (I_{\alpha} * |\tilde{w}_{\mu}|^{q}) |\tilde{w}_{\mu}|^{q-2} + |\tilde{w}_{\mu}|^{2^{*}_{\alpha}-2}.
\end{equation*}
Then
\begin{equation*}
-\Delta \tilde{w}_{\mu} + \hat{a}(x)\tilde{w}_{\mu} = \hat{b}(x)\tilde{w}_{\mu}, \quad x \in \mathbb{R}^{N}.
\end{equation*}
Applying the Moser iteration again and arguing as before, we obtain some $\mu_{0} > 0$ such that
\begin{equation*}
\sup_{\mu \in (0,\mu_{0})} \|\tilde{w}_{\mu}\|_{L^{\infty}(B_{1})} < \infty,
\end{equation*}
which together with $(\ref{6.32})$ completes the proof.
\end{proof}\\
\textbf{Proof of Theorem \ref{th1.3} (Nonexistence result):} Suppose for the contrary that problem $(P)$ admits a ground state $u_{\lambda}$ for $\lambda>0$ small.
Since $u_{\lambda}$ satisfies the corresponding Nehari and Poho\v{z}aev identities
\begin{equation*}
	\int_{\mathbb{R}^{N}}|\nabla u_{\lambda}|^{2}+\int_{\mathbb{R}^{N}}|u_{\lambda}|^{2} =\lambda\int_{\mathbb{R}^{N}}(I_{\alpha}*|u_{\lambda}|^{p})|u_{\lambda}|^{p}+\int_{\mathbb{R}^{N}}(I_{\alpha}*|u_{\lambda}|^{2_{\alpha}})|u_{\lambda}|^{2_{\alpha}}, 
\end{equation*}
\begin{eqnarray*}
	\frac{N-2}{2}\int_{\mathbb{R}^{N}}|\nabla u_{\lambda}|^{2}+\frac{N}{2}\int_{\mathbb{R}^{N}}|u_{\lambda}|^{2} &=&\frac{N+\alpha}{2p}\lambda\int_{\mathbb{R}^{N}}(I_{\alpha}*|u_{\lambda}|^{p})|u_{\lambda}|^{p}\\
	&\quad&+\frac{N}{2}\int_{\mathbb{R}^{N}}(I_{\alpha}*|u_{\lambda}|^{2_{\alpha}})|u_{\lambda}|^{2_{\alpha}},
\end{eqnarray*}
it follows that
\begin{equation}
	\|\nabla u_{\lambda}\|_{2}^{2}=\frac{Np-(N+\alpha)}{2p}\lambda\int_{\mathbb{R}^{N}}(I_{\alpha}*|u_{\lambda}|^{p})|u_{\lambda}|^{p}. \label{6.1}
\end{equation}
which, together with $(\ref{2.03})$, shows that
\begin{equation}
	1 \leq C \frac{Np - (N+\alpha)}{2p} \lambda \| u_{\lambda} \|_{2}^{\frac{2(2^{*} - \tilde{p})}{2^{*} - 2} \cdot \frac{N + \alpha}{N}} \left( \frac{1}{S} \int_{\mathbb{R}^N} |\nabla u_{\lambda}|^2 \right)^{\frac{2^{*}(\tilde{p} - 2)}{2(2^{*} - 2)} \cdot \frac{N + \alpha}{N}-1},\label{6.2}
\end{equation}
where $\tilde{p}=\frac{2Np}{N+\alpha}$.
Since $p\in\left[1+ \frac{\alpha+2}{N},2_{\alpha}^{*}\right)$, we have  $\tilde{p}<2^{*}$ and  $\frac{2^{*}(\tilde{p} - 2)}{2(2^{*} - 2)} \cdot \frac{N + \alpha}{N}-1 \geq 0$. It follows from Lemma \ref{L6.1} that $\{u_{\lambda}\}$ is bounded in $H^{1}(\mathbb{R}^{N})$, then (\ref{6.2})  is in contradiction with  $\lambda>0$ small. Therefore, problem $(P)$ has no ground state solution for small $\lambda> 0$.
\hfill $\Box$\\
\textbf{Proof of Theorem \ref{th1.2} (Nonexistence result):}
Analogously to the proof of the nonexistence result in Theorem 1.2, we can show that problem $(P)$ admits no ground state solution for sufficiently small $\mu > 0$ in the case where $q \in \left(2_{\alpha}, 1 + \frac{\alpha}{N-2}\right)$ with $N \ge 3$.
Thus, we only need to prove the case of $N = 3$ and $\max\{2,1+\alpha\} < q < 2 + \alpha$. Suppose for the contrary that problem $(P)$ has a ground state $u_{\mu}$ for all small $\mu > 0$. We define $w_{\mu}$ and $\tilde{w}_{\mu}$ in $(\ref{6.4})$ and $(\ref{6.12})$, respectively.   Since $\max\{2, 1 + \alpha\} < q < 3 + \alpha$, we have $q > \frac{3}{2} + \frac{\alpha}{2}$. Therefore, it follows from Lemma \ref{L6.10} that $\int_{\mathbb{R}^{N}}(I_{\alpha} * |\tilde{w}_{\mu}|^{q})|\tilde{w}_{\mu}|^{q} \lesssim 1$. On the other hand, by $(\ref{6.14})$ and Lemma \ref{L6.5}, we have
\begin{equation*}
\int_{\mathbb{R}^{N}}(I_{\alpha} * |\tilde{w}_{\mu}|^{q})|\tilde{w}_{\mu}|^{q} \gtrsim \xi_{\mu}^{q-1-\alpha} \|\tilde{w}_{\mu}\|_{2}^{2} \gtrsim \mu^{-\sigma/2} \xi_{\mu}^{q-2-\alpha}.
\end{equation*}	
Thus, we get
\begin{equation*}
1 \gtrsim \mu^{-\sigma/2} \xi_{\mu}^{q-2-\alpha},
\end{equation*}
which together with the fact $1 + \alpha < q \leq 2 + \alpha$ yields a contradiction. This proves that problem $(P)$ has no ground state solution for small $\mu > 0$. 
 \hfill $\Box$
\vskip2mm

\noindent\textbf{Funding}
H.R. Sun was partially supported by the NSFC (Grant No. 11671181) and NSF of Gansu Province of China (Grant No. 21JR7RA535, 24JRRA414). 
\\[-0.1cm]

\noindent \textbf{Author Contributions}
All authors have contributed equally.
\\[-0.1cm]

\noindent \textbf{Data Availability}
The authors declare that data sharing is not applicable to this article as no data sets were generated or analyzed during the current study.
\\[-0.1cm]

\noindent \textbf{Conflict of interest}
On behalf of all authors, the corresponding author states that there is no conflict of interest.

\end{document}